\documentclass[12pt,reqno]{amsart}%
\usepackage{amsmath}%
\usepackage{mathtools}
\usepackage{amssymb}%
\usepackage{amscd}%
\usepackage{color}%
\usepackage{enumitem}%
\usepackage{graphicx}%
\usepackage{mathrsfs}%
\usepackage[all]{xy}%
\usepackage{stmaryrd}
\usepackage{newtxtext,newtxmath}%
\usepackage[all, warning]{onlyamsmath}
\usepackage{amsrefs}
\usepackage{bbm}
\usepackage{tikz}
\usepackage{longtable}
\usepackage{array}
\usepackage[capitalise]{cleveref}
\def\ul#1{\underline{#1}}
\theoremstyle{plain}
    
    \newtheorem{theorem}{Theorem}[section]
    \newtheorem{proposition}[theorem]{Proposition}
    \newtheorem{lemma}[theorem]{Lemma}
    \newtheorem{corollary}[theorem]{Corollary}

     \newtheorem*{question}{Question}
\theoremstyle{definition}
    \newtheorem{definition}[theorem]{Definition}
    
    \newtheorem{example}[theorem]{Example}
    \newtheorem{remark}[theorem]{Remark}
\def\Alphabet{A,B,C,D,E,F,G,H,I,J,K,L,M,N,O,P,Q,R,S,T,U,V,W,X,Y,Z}
\def\grabet{a,b,c,d,e,f,g,h,i,j,k,l,m,n,o,p,q,r,s,t,u,v,w,x,y,z}
\def\endpiece{xxx}
\def\makeAlphabet[#1]{\expandafter\makeA#1,xxx,}
\def\makealphabet[#1]{\expandafter\makea#1,xxx,}
\def\makeA#1,{\def\temp{#1}\ifx\temp\endpiece\else%
\mkbb{#1}\mkfrak{#1}\mkbf{#1}\mkcal{#1}\mkscr{#1}\mkbs{#1}\expandafter\makeA\fi}%
\def\makea#1,{\def\temp{#1}\ifx\temp\endpiece\else\mkfrak{#1}\mkbf{#1}\mkbs{#1}\expandafter\makea\fi}%
\def\mkbb#1{\expandafter\def\csname bb#1\endcsname{\mathbb{#1}}}
\def\mkfrak#1{\expandafter\def\csname fr#1\endcsname{\mathfrak{#1}}}
\def\mkbf#1{\expandafter\def\csname b#1\endcsname{\mathbf{#1}}}
\def\mkcal#1{\expandafter\def\csname c#1\endcsname{\mathcal{#1}}}
\def\mkscr#1{\expandafter\def\csname s#1\endcsname{\mathscr{#1}}}
\def\mkbs#1{\expandafter\def\csname bs#1\endcsname{{\boldsymbol{#1}}}}
\def\makeop[#1]{\xmakeop#1,xxx,}
\def\mkop#1{\expandafter\def\csname #1\endcsname{{\mathrm{#1}}}} %
\def\xmakeop#1,{\def\temp{#1}\ifx\temp\endpiece\else\mkop{#1}\expandafter\xmakeop\fi}%
\def\makeup[#1]{\xmakeup#1,xxx,}
\def\mkup#1{\expandafter\def\csname #1\endcsname{{\mathrm{#1}\,}}} %
\def\xmakeup#1,{\def\temp{#1}\ifx\temp\endpiece\else\mkup{#1}\expandafter\xmakeup\fi}%
\makeAlphabet[\Alphabet]
\makealphabet[\grabet]
\makeop[Map,Hom,id,Fun,cont,Avg,Var,Ob,unif,loc,pr,CK,ev,Funct,End,stoch,Ran,Lan,Nat,pre,res]
\makeup[Im,Ker,Coker]
\DeclareMathOperator*{\colim}{colim}
\def\Stoch{\mathbf{Stoch}}
\def\Func{\mathbf{Func}}

\def\catA{\mathbf{A}}
\def\catB{\mathbf{B}}
\def\catC{\mathbf{C}}
\def\catD{\mathbf{D}}
\def\SBorel{\mathbf{SBorel}}
\def\QBorel{\mathbf{QBorel}}
\def\Meas{\mathbf{Meas}}

\def\Set{\mathbf{Set}}

\def\bsone{\boldsymbol{1}}

\def\R{\bbR}

\def\Z{\bbZ}
\def\N{\bbN}
\def\la{\lambda}

\def\abs#1{|#1|}
\def\Abs#1{\bigl|#1\bigr|}
\def\AAbs#1{\Bigl|#1\Bigr|}

\def\bssim{{\boldsymbol\sim}}
\def\bsw{{\boldsymbol\wedge}}

\begin{document}

\setcounter{tocdepth}{1}
\newpage
\title[Continuous Time Stochastic Processes]{Continuous Time Stochastic Processes via the Borel Topos}
\author[K. Bannai]{Kenichi Bannai}\email{bannai@math.keio.ac.jp}
\author[K. Hagihara]{Kei Hagihara}
\thanks{This work is supported by RIKEN AIP and JST CREST Grant Number JPMJCR2112 (The Bayes-Duality Project FY2021--2026, led by Emtiyaz Khan).}
\address[Bannai, Hagihara]{Department of Mathematics, Faculty of Science and Technology, Keio University, 3-14-1 Hiyoshi, Kouhoku-ku, Yokohama 223-8522, Japan.}
\address[Bannai]{Mathematical Science Team, RIKEN Center for Advanced Intelligence Project (AIP), 1-4-1 Nihonbashi, Chuo-ku, Tokyo 103-0027, Japan.}

\date{December 21, 2026}

\begin{abstract}
	We generalize the notion of measurable spaces to the Borel topos, 
	which is the category of sheaves on the category of standard Borel spaces
	for the topology generated by countable Borel partitions.
	Using the Borel topos, we distinguish a continuous time stochastic process from its law.
	For a standard Borel space $X$, an observed law is a probability measure on the 
	product $X^{[0,\infty)}=\prod_{t\in[0,\infty)}X$,
	which describes what is observed at each time.
	We extend the notion of probability measures to the Borel topos via the left Kan extension, 
	and define a stochastic process to be a left-probability measure on $X^{[0,\infty)}$.
	The law of such process is the probability measure on $X^{[0,\infty)}$ determined by the corresponding
	right-probability measure.
	The classical construction of a stochastic process is interpreted 
	not as a modification of a law, but as the choice of a left-probability measure with the given law.
	We prove that any right-continuous law is the law of a stochastic process with measurable paths,
	and that a stochastic process with paths in a given space of paths, such as the space of continuous paths,
	is determined by its law.
\end{abstract}

\maketitle

%
%
%
\section{Introduction}\label{sec: intro}
%
%
%

Continuous time stochastic processes are fundamental tools in interpreting a wide range of phenomena,
 the first example being the Wiener process also known as Brownian motion. 
The state space of such processes is taken to be a standard Borel space $X$,
a class of well-behaved measurable spaces including the finite and countable sets,
and any measurable space underlying a complete separable metric space such as the Euclidean space.

Let $X$ be a standard Borel space, and let
$X^{I}\coloneqq\prod_{t\in I}X=\Set(I,X)$, where $I\coloneqq[0,\infty)$ and $\Set(I,X)$ is the set of maps from $I$ to $X$.  We view $X^I$ as a measurable space for the product $\sigma$-algebra.  
An observed law is defined as follows.

\begin{definition}\label{def: OL}
	We define an \emph{observed law $\pi$ on $X$} to be a probability measure 
	\[
		\pi\in\sP(X^{I})
	\]
	on $X^{I}$.
	Given an observed law $\pi$, the push-forward $\pi_t\coloneqq\pr_t(\pi)$ for the projection
	$\pr_t\colon X^{I}\rightarrow X$ gives the observation of the process at time $t\in I$.
\end{definition}

An observed law is a probability measure, and we do not regard the law itself as a stochastic process.
It only describes what is observed at each time, and no probability space or random path is given.
Even if $X$ is a standard Borel space, $X^I$ is typically not a standard Borel space, and 
events such as continuity of paths are not measurable in $X^I$.
Classically, the observed law is ``modified'' to obtain processes defined on paths.
In this article, we construct a framework in terms of the \emph{Borel topos} to interpret 
the construction of stochastic processes associated to an observed law $\pi$.

The Borel topos $\SBorel^\bssim$ is the category of sheaves, which we call the Borel sheaves,
on the category of standard Borel spaces $\SBorel$ 
for the topology generated by countable Borel partitions.
 The category of
standard Borel spaces as well as the category of quasi-Borel spaces $\QBorel$ defined by
Heunen--Kammar--Staton--Yang \cite{HKSY17} are full subcategories of the Borel topos.
The space $X^{I}=\Set(I,X)$ as well as the space $[I,X]=\Meas(I,X)$ of measurable paths on $X$
are not in general standard Borel spaces, but have interpretations as quasi-Borel spaces, hence Borel sheaves.

The functor $\sP\colon\SBorel\rightarrow\SBorel$ associating to any standard Borel space $X$
the space of probability measures $\sP(X)$ has a structure of a monad, called the Giry monad.  
The left Kan extension $\sL\colon\SBorel^\bssim\rightarrow\SBorel^\bssim$ of $\sP$ to the Borel topos $\SBorel^\bssim$ is again a monad, which we call the left Giry monad.
We will use this monad to define
an alternative notion of probability measures.
For any Borel sheaf $Y$, we call $\sL(Y)$ the space of \emph{left-probability measures} on $Y$,
and we have $\sL(X)\cong\sP(X)$ if $X$ is a standard Borel space.
Moreover, we prove that there exists a natural morphism 
$\theta\colon\sL(X^{I})\rightarrow\sP(X^{I})$, which is in general neither injective nor surjective.
The Giry monad also admits a right Kan extension $\sR$ to the Borel topos,
which gives the notion of right-probability measures,
and $\theta$ is induced from a natural transformation $\sL\rightarrow\sR$ of monads.

We view 
standard Borel spaces as spaces which are sufficiently accessible to a human observer.
A left-probability measure is \emph{generated} by a probability measure on a standard Borel space,
whereas a right-probability measure is determined by what is \emph{observed} on standard Borel spaces.
The clear distinction between a stochastic process and its law, which is the theme of this article,
is realized via the distinction between the left- and the right-probability measures.

\begin{definition}\label{def: SP}
	We define a \emph{continuous time stochastic process $\la$ on $X$}, or simply a \emph{stochastic process},
	to be a left-probability measure 
	\[
		\lambda\in\sL(X^{I}).
	\]
	We define the law of $\la$ to be the probability measure $\theta(\la)\in\sP(X^{I})$.
\end{definition}

A left-probability measure is represented by a random variable on a standard Borel space
with values in $X^{I}$ (see \cref{rem: RV0}), hence the above definition corresponds to the
usual notion of a stochastic process.  The importance of having $\sL(X^I)$
is that we can say that two random variables define
the same process on $X$, if their classes in $\sL(X^I)$ coincide.
The classical problem of constructing a
stochastic process for an observed law can now be formulated as follows.

\begin{question}
	Given an observed law $\pi\in\sP(X^{I})$, can we construct a stochastic process 
	$
		\la\in\sL(X^{I})
	$
	such that 
	\[
		\theta(\la)=\pi?
	\]
\end{question}
The answer is not always positive, since $\theta$ is not surjective.
There exist observed laws which are not the law of any stochastic process in our sense.
In the classical construction of the stochastic process, one takes ``modifications'' of the law $\pi$.
Our interpretation is that we are not making modifications of $\pi$, but simply choosing a 
left-probability measure which gives the original law.

Similarly, we call any $\la\in\sL([I,X])$ for the space of measurable paths $[I,X]$
a \emph{stochastic process with measurable paths}, 
or simply a \emph{measurable process}.
Such a process gives a stochastic process 
 $i(\la)\in\sL(X^I)$ via the 
push-forward with respect to the morphism $i\colon[I,X]\rightarrow X^I$.

Suppose now that $X$ is a Polish space, in other words, a separable completely metrizable topological space.
A Polish space with its Borel $\sigma$-algebra is a standard Borel space.
We say that an observed law $\pi$ on $X$ is \emph{right-continuous}, if for any $t\in I$, the limit
\[
	\lim_{h\downarrow 0}(\pr_{t+h},\pr_t)(\pi)=(\pr_t,\pr_t)(\pi)
\]
 for the weak topology of $\sP(X\times X)$, where $(\pr_{t+h},\pr_t)\colon X^I\rightarrow X\times X$
is the projection to the $t+h$ and $t$ components.
Our main theorem is as follows.

\begin{theorem}[\cref{thm: main}]
	Let $\pi\in\sP(X^{I})$ be an observed law which is right-continuous.
	Then there exists a measurable process $\la_\pi\in\sL([I,X])$
	such that 
	\[
		\theta(i(\la_\pi))=\pi\in\sP(X^I).
	\]
\end{theorem}

In fact, we prove a parameterized version of this theorem.
The spaces $\sP(X^I)$ and $\sL([I,X])$ are Borel sheaves, and their sections over a standard Borel space $S$
are the observed laws and the measurable processes depending measurably on a parameter $s\in S$.
For example, for the observed law of a semi-group on $X$ parameterized by the initial point,
we obtain measurable processes depending measurably on the initial point.

A measurable process with law $\pi$ is not in general unique.
There can be different stochastic processes giving the same law on $X^I$.
Denote by $\cC(I,X)$ the set of continuous paths, i.e.\ continuous maps from $I$ to $X$.
Since a continuous path is a measurable path, 
there exists a morphism of Borel sheaves $\alpha\colon\cC(I,X)\rightarrow [I,X]$.
The space $\cC(I,X)$ is a standard Borel space, hence we have $\sL(\cC(I,X))=\sP(\cC(I,X))$.
We call any $\la_\cC\in\sP(\cC(I,X))$ a \emph{stochastic process with continuous paths}.
Then $\alpha(\la_\cC)$ gives a measurable process.

The classical Kolmogorov--Chentsov continuity criterion gives the following result.

\begin{proposition}[\cref{prop: KC}]
	Consider a complete metric $d_X\leq 1$ on $X$ inducing the Polish topology.
	Let $\pi\in\sP(X^I)$ be an observed law on $X$.
	Assume that for any $n\geq1$, there exist constants $a,b,C>0$ such that
	\begin{equation}\label{eq: intro moment}
		\int_{X\times X}d_X(x,y)^a\,(\pr_t,\pr_u)(\pi)(dx,dy)\leq C\abs{t-u}^{1+b}
	\end{equation}
	for any $t,u\in[0,n]$.
	Then $\pi$ is right-continuous, and there exists a unique stochastic process
	with continuous paths
	\[
		\lambda_\cC\in\sP(\cC(I,X))
	\]
	such that $\theta((i\circ\alpha)(\lambda_\cC))=\pi$.
\end{proposition}

Note that $\alpha(\la_\cC)$ gives
a choice of a measurable process with law $\pi$, the unique choice with continuous paths.
The measurable process $\la_\pi$ constructed in the proof of the above theorem coincides with $\alpha(\la_\cC)$
(see \cref{thm: regularity}).
The same holds for the space $\cD(I,X)$ of right-continuous paths with left limits (\cref{cor: cadlag}).
As examples, we obtain the Wiener process on $\R^d$ as a stochastic process with continuous paths
(\cref{ex: Wiener}), and the Poisson process as a stochastic process with paths in $\cD(I,\N)$ (\cref{ex: Poisson}).
In general, a space of paths singles out at most one stochastic process with a given law (\cref{cor: mono}).

A general stochastic process is not determined by its law, and the measurable process $\la_\pi$ 
of our main theorem depends on choices made in its construction.
We do not know the structure of the set of stochastic processes with a given law,
nor whether there is a canonical choice when the law is not carried by a space of paths.
We hope to return to these questions in future work.

We mention some earlier work related to our construction.
The category of sheaves on standard Borel spaces for countable Borel partitions
appears in the work of Staton, Yang, Wood, Heunen and Kammar \cite[\S 8]{SYWHK16}
as the category of countable-product-preserving presheaves on 
an essentially small category of measurable spaces, for instance standard Borel spaces,
where the Giry monad is extended by a left Kan extension. This extension 
for the case of standard Borel spaces is our left Giry monad $\sL$.
The quasi-Borel spaces of \cite{HKSY17} are the concrete sheaves in the Borel topos.
Forr\'e \cite{For21b} develops probability theory in a related category of
quasi-measurable spaces, including a Kolmogorov extension theorem for countable products.
From a different standpoint, Simpson \cites{Sim17,Sim24} considers sheaves on a different site,
that of standard probability spaces and measure preserving maps,
where the sheaf condition expresses the invariance of a random variable
under extension of the sample space.
The same invariance underlies the equivalence relation defining the sections of $\sL$.
We currently do not know the precise relation between the two topoi.

\tableofcontents

The content of this article is as follows.
In \S\ref{sec: Borel topos}, we review the stochastic category of Lawvere, and define the Borel topos
and the Borel sheaves $X^I$ and $[I,X]$.
In \S\ref{sec: left}, we give the definitions of monads and Kan extensions, and
construct the left Giry monad $\sL$ as the left Kan extension of the Giry monad.
We then define left stochastic morphisms.
In \S\ref{sec: right}, we construct the right Giry monad $\sR$ and the natural transformation 
$\theta\colon\sL\rightarrow\sR$, and define stochastic processes and their laws.
In \S\ref{sec: processes}, we give the definition of a measurable process and prove our main theorem,
\cref{thm: main}.
In \S\ref{sec: path spaces}, we consider stochastic processes generated on spaces of paths.
As examples, we consider the Wiener and Poisson processes.
In \cref{app: Kolmogorov},  we prove that a morphism of Borel sheaves from $X^I$
to a standard Borel space depends on countably many coordinates if $\abs{I}\leq\aleph_1$
(\cref{thm: A2}), and deduce the Kolmogorov extension theorem for the right Giry monad.
In \cref{app: KC}, we give a proof of the Kolmogorov--Chentsov continuity criterion.

%
%
%
\section{The Borel Topos}\label{sec: Borel topos}
%
%
%

In a pioneering article \cite{La62}, Lawvere defined the stochastic category,
with morphisms which naturally extend the notion of maps between sets to \emph{probabilistic maps},
also known as Markov kernels.
These morphisms,  which we call \emph{stochastic morphisms}, 
are certain morphisms between measurable spaces
mapping points to probability measures.
In this section, we review the category $\Meas_\sP$ constructed by Lawvere,
and then give the definition of the Borel topos.
See \cite{L14} for basic notions of category theory.

%
\subsection{The Stochastic Category}\label{subsec: SC}
%

Let $(X,\sF_X)$ be a measurable space, which is a set $X$ with a fixed $\sigma$-algebra $\sF_X$
fixing the measurable subsets of $X$.  In what follows, we will simply denote $(X,\sF_X)$ as $X$.
We denote by $\sP(X)$ the space of probability measures on $X$.
Then $\sP(X)$ is a measurable space equipped with the coarsest $\sigma$-algebra 
such that for any bounded measurable function $g$ on $X$,
the map $\bar g\colon\sP(X)\rightarrow\bbR$ 
\[
	\bar g(\nu)\coloneqq\bbE_\nu[g]=\int_X g(x)\nu(dx),\qquad \nu\in\sP(X)
\]
is a measurable map.
We denote by $\Meas$ the category whose objects are measurable spaces 
and whose morphisms are measurable maps.

\begin{definition}\label{def: SM}
	For measurable spaces $X$ and $Y$, we define a \emph{stochastic morphism}
	\[
		p\colon X\rightarrow Y
	\]
	to be a measurable map $p\colon X\rightarrow\sP(Y)$ mapping any
	$x\in X$ to a probability measure $p(x)\in\sP(Y)$.
\end{definition}
Given stochastic morphisms $p\colon X\rightarrow Y$ and $q\colon Y\rightarrow Z$,
we define the composition $q\circ p$ by the Chapman--Kolmogorov formula
\[
	(q\circ p)(x)(C)\coloneqq\int_Y q(y)(C)p(x)(dy)
\]
for any measurable $C\subset Z$.  Then this defines a stochastic morphism $q\circ p\colon X\rightarrow Z$.

\begin{definition}
	We denote by $\Meas_\sP$ the \emph{stochastic category},  whose objects are measurable spaces 
	and whose morphisms are stochastic morphisms.
\end{definition}

The category $\Meas_\sP$ is the category originally defined by Lawvere \cite{La62},
and is denoted $\Stoch$ by Fritz in \cite{F20}.
The stochastic category is the archetypical example of a Markov category.
In what follows, for any category $\bC$ and objects $X$ and $Y$ in $\bC$, we denote by $\bC(X,Y)$ 
the set of morphisms from $X$ to $Y$.
Thus if $X$ and $Y$ are measurable spaces,  $\Meas(X,Y)$ denotes the set of measurable maps
and $\Meas_\sP(X,Y)$ denotes the set of stochastic morphisms from $X$ to $Y$.
By definition, we have 
\[
	\Meas_\sP(X,Y)=\Meas(X,\sP(Y)).
\]
A measurable map $u\colon X\rightarrow Y$ defines a stochastic morphism given by 
$x\mapsto \delta_{u(x)}(\cdot)$ for any $x\in X$, which we again denote as $u\colon X\rightarrow Y$.
We call any such stochastic morphism a deterministic morphism.
By taking the associated deterministic morphism, we have a map $\Meas(X,Y)\rightarrow\Meas_\sP(X,Y)$.  

In what follows, we will use letters such as $u,v,f,g$ for maps and deterministic morphisms,
and $p,q,\mu,\nu,\pi$ for stochastic morphisms.
Later, we will use $\lambda$ for left stochastic morphisms, and $\alpha$ and $\beta$ for 
morphisms into and out of a Borel sheaf (see \S\ref{subsec: monads}).

We next consider the full subcategory of $\Meas$ and $\Meas_\sP$ whose objects consist 
of standard Borel spaces.
The standard Borel spaces are the measurable spaces associated with topological spaces which are Polish, in other words, whose 
topology is induced by a complete metric and which are separable, i.e.\ possessing a countable dense subset.
See for example \cite[Chapter 3]{Sri98} for the properties of standard Borel spaces.  We have the following theorem.

\begin{theorem}[Kuratowski]\label{thm: Kuratowski}
	Any uncountable standard Borel space is isomorphic as a measurable space to $\R$
	with the Borel $\sigma$-algebra for the Euclidean topology.
\end{theorem}

\begin{proof}
	See for example \cite[Theorem 3.3.13]{Sri98}.
	The proof is formalized for Isabelle/HOL (see \cite{Hir23}, \cite[Theorem 1]{HMS23}).
\end{proof}

\cref{thm: Kuratowski} implies that any standard Borel space is isomorphic
as a measurable space to a finite or countable
discrete set, or $\bbR$.  Any countable standard Borel space is discrete, since points are measurable.
Note that if $X$ is a standard Borel space, then $\sP(X)$ is also a standard Borel space
(\cite[Theorem 1.5]{Kal17}, see also \cite[Ch.\ II, Theorem 6.2 and Theorem 6.5]{P67}).
Denote by $\SBorel$
and $\SBorel_\sP$
the full subcategories of $\Meas$ and $\Meas_\sP$
whose objects consist of standard Borel spaces.
Since standard Borel spaces separate points, if $Y$ is a standard
Borel space, then the map taking the associated deterministic morphism
\[
	\SBorel(X,Y)\hookrightarrow\SBorel_\sP(X,Y)
\]
is injective, thus we have a faithful functor $j\colon\SBorel\rightarrow\SBorel_\sP$ 
which is the identity on the objects.

Let $\bsone=\{*\}$ be the final object in $\Meas$, which is simply the measurable space with a single element.
Any $x\in\SBorel(\bsone,X)$ defines an element $x(*)\in X$
and any $\mu\in\SBorel_\sP(\bsone,X)$
gives a probability measure $\mu(*)(\cdot)\in\sP(X)$.
This gives canonical bijections 
\begin{align*}
	\SBorel(\bsone,X)&\cong X, &
	\SBorel_\sP(\bsone,X)&\cong\sP(X).
\end{align*}
For a stochastic morphism $p\colon X\rightarrow Y$, we have a measurable map
\begin{equation}\label{eq: induced}
	p\colon\sP(X)\rightarrow\sP(Y)
\end{equation}
given by mapping any $\mu\in\sP(X)$ to $p(\mu)\coloneqq p\circ\mu\in\SBorel_\sP(\bsone,Y)\cong\sP(Y)$, where we view 
$\mu$ as a stochastic morphism $\mu\colon\bsone\rightarrow X$.

One important property of the standard Borel spaces is the existence of the 
conditional law.  
For any measurable spaces $X$ and $Y$, let $X\times Y$ be the product measurable space.
We denote by $\pr_X\colon X\times Y\rightarrow X$ and 
 $\pr_Y\colon X\times Y\rightarrow Y$ the deterministic morphisms
 induced by the projections.
Given stochastic morphisms $p\colon S\rightarrow X$ and $q\colon S\rightarrow Y$,
we define the product
\[
	(p,q)\colon S\rightarrow X\times Y
\]
via the product measure, characterized by the property
$(p,q)(s)(A\times B)= p(s)(A)q(s)(B)$ for any $s\in S$ and measurable 
subsets $A\subset X$ and $B\subset Y$.

\begin{definition}\label{def: CL}
	Let $S,X,Y$ be measurable spaces, and let $\pi\colon S\rightarrow X\times Y$ 
	be a stochastic morphism.
	We say that a stochastic morphism
	\[
		\pi(X\mid Y) \colon S\times Y\rightarrow X
	\]
	is a \emph{conditional law of $X$ given $Y$ for $\pi$},
	if it fits into the commutative diagram
	\begin{equation}\label{eq: conditional}
		\xymatrix{
					 S \ar[dd]_\pi \ar[dr]^{(\id_S,\pi_Y)} &\\
					 &  S\times Y\ar[dl]^{\kern2mm(\pi(X\mid Y),\pr_Y)}\\
					X\times Y.&
		}
	\end{equation}
	Here, $\pi_Y\coloneqq\pr_Y\circ \pi\colon S\rightarrow Y$ is the composition of $\pi$ with the projection $\pr_Y\colon X\times Y\rightarrow Y$.
	
\end{definition}

\begin{theorem}\label{thm: CL}
	Let $S,X,Y$ be measurable spaces, and let $\pi\colon S\rightarrow X\times Y$ be a stochastic morphism.
	If $X$ is standard Borel and $Y$ is countably generated, then a
	 conditional law of $X$ given $Y$ for $\pi$ exists.
	The conditional law $\pi(X\mid Y)$ is characterized by the diagram \eqref{eq: conditional}, and is
	determined uniquely for $\pi_Y(s)$-almost every $y\in Y$ for any $s\in S$.
\end{theorem}

\begin{proof}
	This is a classical theorem in measure theory.
	See for example Kallenberg \cite[Theorem 1.25]{Kal17}
	for the case when both $X$ and $Y$ are standard Borel spaces, 
	and \cite[Lemma 2.28, Theorem 2.29]{For21}
	for full generality including our case in the categorical setting.
	See also \cite[Appendix A]{BKu26} for a self-contained proof using our language.
\end{proof}

A standard Borel space is countably generated,
hence the condition of the theorem is satisfied if $X,Y\in\SBorel$.
The existence of the conditional law allows for the following gluing lemma
for stochastic morphisms.
Note that for any standard Borel spaces $X$, $X'$, $Y$ and morphisms $w\colon X\rightarrow Y$, $w'\colon X'\rightarrow Y$ in $\SBorel$, the fiber product 
$X\times_Y X'\coloneqq\{  (x,x') \in X\times X'\mid w(x)=w'(x')\}$
is again a standard Borel space, since it is a measurable subset of $X\times X'$.

\begin{lemma}[Gluing]\label{lem: glue}
	Let $S$ be a measurable space, $X,X',Y$ be standard Borel spaces, $w\colon X\to Y$, $w'\colon X'\to Y$ be measurable maps, 
	and consider stochastic morphisms $\mu\colon S\rightarrow X$ and $\mu'\colon S\rightarrow X'$ 
	such that $w\circ\mu=w'\circ\mu'\colon S\rightarrow Y$. 
	Then there exists a stochastic morphism
	\[
		\mu''\colon S\rightarrow X\times_Y X'
	\] 
	satisfying $\pr_X\circ\mu''=\mu$ and $\pr_{X'}\circ\mu''=\mu'$.
	In other words, we have a commutative diagram
	\[
		\xymatrix@C=40pt@R=10pt{
			&S\ar@/_3ex/[dddl]_{\mu}\ar@/^3ex/[rddd]^{\mu'}\ar@{..>}[dd]_{\exists \mu''}  &\\
			&  &  \\
			& X\times_Y X' \ar[dl]_{\pr_X}\ar[dr]^{\pr_{X'}} & \\
			 X\ar[dr]_w &  &  X'. \ar[dl]^{w'}\\
			  &	Y  &		
		}
	\]
\end{lemma}

\begin{proof} 
	Let  $\pi:=(\mathrm{id}_X,w)\circ\mu$ and $\pi':=(\mathrm{id}_{X'},w')\circ\mu'$, 
	so that $\pi_{Y}=\pi'_{Y}=w\circ\mu$. By \cref{thm: CL}, there exist conditional laws 
	\begin{align*}
		\pi(X\mid Y)&\colon S\times Y\rightarrow X,&
		\pi'(X'\mid Y)&\colon S\times Y\rightarrow X'
	\end{align*}
	of $X$ given $Y$ for $\pi$ and of $X'$ given $Y$ for $\pi'$.
	Let
	\begin{align*}
		\nu&\coloneqq(\pi(X\mid Y),\pi'(X'\mid Y),\mathrm{pr}_{Y})\circ(\mathrm{id}_S,w\circ \mu)
		\colon S\rightarrow X\times X'\times Y.
	\end{align*}
	By construction and the definition of the conditional law, we have
	$\mathrm{pr}_{X\times Y}\circ\nu=\pi$ and $\mathrm{pr}_{X'\times Y}\circ\nu=\pi'$. 
	Since $\pi(s)$ is the image of $\mu(s)$ with respect to the measurable map $x\mapsto(x,w(x))$, it is supported on the graph of $w$, and similarly $\pi'(s)$ is supported on the graph of $w'$.
	Hence $\nu(s)$ is supported on 
	\[
		E\coloneqq\{(x,x',y)\in X\times X'\times Y\mid w(x)=w'(x')\}.
	\] 
	Then $\mu'':=\mathrm{pr}_{X\times X'}\circ\nu$ satisfies 
	$\mu''(s)(X\times_{Y}X')=\nu(s)(E)=1$, so that it defines a stochastic morphism
	\[
		\mu''\colon S\rightarrow X\times_{Y}X'\subset X\times X',
	\] 
	and we have $\pr_X\circ\mu''=\pr_X\circ\pi=\mu$ and $\pr_{X'}\circ\mu''=\pr_{X'}\circ\pi'=\mu'$ 
	as desired.
\end{proof}

%
\subsection{Borel Sheaves}
%

In this subsection, 
we equip $\SBorel$ with a certain Grothendieck topology,
and  define the Borel topos $\SBorel^\bssim$ to be
the category of sheaves of sets on $\SBorel$.
We first define a presheaf on $\SBorel$.

\begin{definition}
	\begin{enumerate}
	\item We define a \emph{presheaf of sets} on $\SBorel$, or simply a \emph{presheaf} on $\SBorel$, 
	to be a contravariant functor
	\[
		\cF\colon\SBorel^\circ\rightarrow\Set.
	\]
	In other words, for any $S\in\SBorel$,
	there exists a set $\cF(S)$ 
	such that for any morphism $v\colon S'\rightarrow S$ in $\SBorel$,
	there exists a map $v^*\colon\cF(S)\rightarrow\cF(S')$
	which is compatible with compositions of morphisms in $\SBorel$
	and maps the identity $\id_S\colon S\rightarrow S$ to the identity
	map $\id_S^*=\id_{\cF(S)}$.
	\item We denote by $\SBorel^\bsw$ the category of presheaves on $\SBorel$.
	The objects are presheaves of sets on $\SBorel$, and the morphisms are natural 
	transformations.
	\end{enumerate}
\end{definition}

For any presheaf $\cF$ and $S\in\SBorel$,
we call $\cF(S)$ the \emph{set of sections} of $\cF$ over $S$, and any element $f\in\cF(S)$ a \emph{section}.
We consider the Grothendieck topology on $\SBorel$
generated from the pre-topology given as follows.

\begin{lemma}\label{lem: GT}
	Let $S$ be a standard Borel space.
	We define a countable Borel partition of $S$  to be a system of measurable subsets $(S_k)_{k\in K}$ of $S$ 
	whose index set $K$ is countable
	and such that
	\[
		S=\coprod_{k\in K} S_k.
	\]
	Then this gives a Grothendieck pre-topology on $\SBorel$.
	In other words, it satisfies the following conditions.
	\begin{enumerate}
		\item[$\mathrm{PT\,1)}$] If $(S_k)_{k\in K}$ is a countable Borel partition of $S$, and if $V\rightarrow S$ is a morphism in $\SBorel$,
		then $(V\times_S S_k)_{k\in K}$ is a countable Borel partition of $V$.
		\item[$\mathrm{PT\,2)}$] For any countable Borel partition $(S_k)_{k\in K}$ of $S$, and any countable Borel partition $(S_{kk'})_{k'\in K_k}$ of $S_k$,
		the total $(S_{kk'})_{k\in K, k'\in K_k}$ is a countable Borel partition of $S$.
		\item[$\mathrm{PT\,3)}$] $S$ is a countable Borel partition of itself.
	\end{enumerate}
\end{lemma}

See \cite[Exp.~II, D\'ef.~1.3]{SGA4} for the definition of a pre-topology, 
or \cite[\S III.2, Definition~2]{MM94}, where it is called a basis.

\begin{proof}
	\textrm{PT\,1)}, \textrm{PT\,2)} and \textrm{PT\,3)} follow immediately from the definition of countable Borel partitions.
\end{proof}

\begin{definition}\label{def: sheaf}
	\begin{enumerate}
	\item We define a \emph{Borel sheaf} to be a sheaf of sets
	\[
		\cF\colon\SBorel^\circ\rightarrow\Set
	\]
	 for the Grothendieck site generated by 
	  the countable Borel partitions given in
	 \cref{lem: GT}.
	\item We denote by $\SBorel^\bssim$ the \emph{Borel topos}, the category of Borel sheaves.
	The objects consist of Borel sheaves, and the morphisms are natural transformations.
	By construction, $\SBorel^\bssim$ is a Grothendieck topos (see \cite[\S III.4, Definition~3]{MM94}).
	We note that $\SBorel$ is essentially small, since by \cref{thm: Kuratowski}
	any standard Borel space is isomorphic to a finite or countable discrete set, or $\bbR$.
	\end{enumerate}
\end{definition}

By construction the Borel topos $\SBorel^\bssim$ is a full subcategory of the category of
presheaves $\SBorel^\bsw$ on $\SBorel$.

\begin{remark}\label{rem: sheaf}
	 For our notion of coverings, the sheaf condition (see \cite[\S III.4, Proposition~1]{MM94}) is equivalent to the condition that for any
	 countable Borel partition $(S_k)_{k\in K}$ of $S$ in $\SBorel$, we have a bijection
	 \[
	 	\cF(S)\cong\prod_{k\in K}\cF(S_k), \qquad f\mapsto(f|_{S_k})_{k\in K}.
	 \]
	 Indeed, since $S_k\times_S S_{k'}=S_k\cap S_{k'}=\emptyset$ for $k\neq k'$, and since the empty family
	is a countable Borel partition of $\emptyset$ so that $\cF(\emptyset)$ is a single point,
	the equalizer in the sheaf condition is the whole product $\prod_{k\in K}\cF(S_k)$.
\end{remark}

A measurable space gives a Borel sheaf, as follows.

\begin{proposition}\label{prop: sheaf}
	\begin{enumerate}
		\item Let $M$ be a measurable space.   
		The contravariant functor
		\[
			\ul M\colon\SBorel^\circ\rightarrow\Set,\qquad S\mapsto M(S)\coloneqq\Meas(S,M)
		\]
		defines a Borel sheaf associated to the measurable space $M$.
		The correspondence
		\[
			\Meas\rightarrow\SBorel^\bssim,\qquad M\mapsto\ul M
		\]
		gives a faithful functor.
		\item The correspondence from a standard Borel space to its associated 
		Borel sheaf
		\[
			\iota\colon\SBorel\rightarrow\SBorel^\bssim,\qquad X\mapsto\ul X
		\]
		gives a fully faithful functor.
	\end{enumerate}
\end{proposition}

\begin{proof}
	\emph{(1)} For a morphism $v\colon S\rightarrow S'$ in $\SBorel$, composition with $v$ gives a map
	\[
		\ul M(v)\colon M(S')\rightarrow M(S),\qquad x\mapsto x\circ v,
	\]
	which implies that $\ul M\colon\SBorel^\circ\rightarrow\Set$ is a presheaf.
	For any countable Borel partition  $(S_k)_{k\in K}$ of $S$,
	a map $m\colon S\to M$ is measurable if and only if each $m|_{S_k}$ is measurable,
	since $m^{-1}(B)=\coprod_k (m|_{S_k})^{-1}(B)$ is a countable union of measurable sets.
	Hence the map
	\begin{equation}\label{eq: sheaf}
		M(S)\rightarrow\prod_{k\in K}M(S_k),  \qquad m\mapsto (m|_{S_k})_{k\in K}
	\end{equation}
	is bijective.  By \cref{rem: sheaf}, this proves that $\ul M$ is a Borel sheaf.
	A measurable map $u\colon M\rightarrow N$ induces a morphism of Borel sheaves
	$\ul u\colon\ul M\rightarrow\ul N$ given by $\ul u_S(\alpha)\coloneqq u\circ\alpha$ for $\alpha\in M(S)$,
	which makes $M\mapsto\ul M$ a functor.
	Since $M(\bsone)=\Meas(\bsone,M)$ is identified with the underlying set of $M$,
	we see that the functor is faithful since $u=\ul u_{\bsone}$.
	\emph{(2)} By construction, $\ul X(-)=\SBorel(-,X)$ is the presheaf represented by $X$.
	By the Yoneda lemma, for $X,Y\in\SBorel$, the map $u\mapsto\ul u$ gives a bijection
	\[
		\SBorel(X,Y)\cong\Nat(\ul X,\ul Y).
	\]
	Since $\SBorel^\bssim$ is a full subcategory of the category of presheaves on $\SBorel$,
	and $\ul X$, $\ul Y$ are Borel sheaves by (1), we have
	$\Nat(\ul X,\ul Y)=\SBorel^\bssim(\ul X,\ul Y)$.
	This proves that
	$\SBorel(X,Y)=\SBorel^\bssim(X,Y)$, hence that the functor
	 $X\mapsto\ul X$ is fully faithful.
\end{proof}

For measurable spaces $M$ and $N$, a map $u\colon M\rightarrow N$ may not be measurable but 
could still induce a morphism of Borel sheaves $\ul u\colon\ul M\rightarrow\ul N$.

\begin{lemma}\label{lem: probe}
	Let $M$ and $N$ be measurable spaces.
	 A morphism of Borel sheaves $\ul u\colon\ul M\rightarrow\ul N$
	 corresponds bijectively to
	a map 
	\[
		u\colon M\rightarrow N
	\] 
	such that $u\circ\alpha\colon S\rightarrow N$ is measurable for 
	any standard Borel space $S$ and any measurable map $\alpha\colon S\rightarrow M$.
	We call such a map $u\colon M\rightarrow N$  a quasi-measurable map.
\end{lemma}

\begin{proof}
	Given a morphism of Borel sheaves
	$\ul u\colon\ul M\rightarrow\ul N$, we take $u\colon M\rightarrow N$
	to be the section at $\bsone$, noting that $M=M(\bsone)$ and $N=N(\bsone)$.
	Then by definition of a morphism of Borel sheaves, we see that 
	 for any $S\in\SBorel$ and $\alpha\in M(S)=\Meas(S,M)$, we have
	$\ul u_S(\alpha)=u\circ\alpha\in N(S)=\Meas(S,N)$.
	Conversely, suppose $u\colon M\rightarrow N$ satisfies $u\circ\alpha\in\Meas(S,N)$ for any 
	standard Borel space $S$ and $\alpha\in\Meas(S,M)=M(S)$.
	Then the map $\ul u_S(\alpha)\coloneqq u\circ\alpha$ induces a map $M(S)\rightarrow N(S)$,
	which defines a morphism of Borel sheaves $\ul u\colon\ul M\rightarrow\ul N$.
\end{proof}

Any measurable map is quasi-measurable.
Conversely, if $M$ is a standard Borel space, then any quasi-measurable map $u\colon M\rightarrow N$ is measurable,
as we see by taking $S=M$ and $\alpha=\id_M$.
The terminology is modeled on that of quasi-Borel spaces \cite{HKSY17}.
See also the quasi-measurable spaces of Forr\'e \cite{For21b}.

Since the functor $\iota\colon\SBorel\rightarrow\SBorel^\bssim$ is fully faithful,
in what follows for simplicity, we will denote the Borel sheaf $\ul X=\iota(X)$ 
associated to the standard Borel space $X$ simply as $X$.
Similarly, $\sP(X)$ will denote the Borel sheaf $\iota(\sP(X))$
satisfying 
\[
	\sP(X)(S)=\SBorel_\sP(S,X)=\SBorel(S,\sP(X)),\qquad S\in\SBorel.
\]
Moreover, since we view Borel sheaves as a generalization of standard Borel
spaces, we will denote Borel sheaves via the letters $X$, $Y$, $Z$, etc.
instead of $\cF$, $\cG$, etc.
We will reserve the script $\cF$, $\cG$, $\cX$, $\cY$ for presheaves which are not necessarily Borel sheaves.
Importantly, for any Borel sheaf $X$ in $\SBorel^\bssim$, 
we have
\begin{equation}\label{eq: represent}
	X(S)=\SBorel^\bssim(S, X),\qquad S\in\SBorel
\end{equation}
by Yoneda's lemma.
In other words, any section $\alpha\in X(S)$ corresponds bijectively to a morphism of Borel
sheaves $\alpha\colon S\rightarrow X$.

We can define the notion of a random variable on a Borel sheaf.

\begin{definition}\label{def: RV}
	Let $S$ be a measurable space, and let $X$ be a Borel sheaf.
	We define a \emph{random variable on $X$ parameterized by $S$}
	to be the triple $((V,\mu),\alpha)$, where $V$ is a standard Borel space,
	$\mu\colon S\rightarrow V$
	is a stochastic morphism,
	and $\alpha\colon V\rightarrow X$
	is a morphism of Borel sheaves.
\end{definition}

%
\subsection{Examples of Borel Sheaves}
%

One motivation for considering Borel sheaves is that
uncountable infinite products of standard Borel spaces can be regarded as a Borel sheaf.
For any set $I$ and a standard Borel space $X$,
let $X^I\coloneqq\prod_{t\in I} X$ be the infinite product.  Note that 
$X^I=\Set(I,X)$, the set of maps from $I$ to $X$.
We equip $X^I$ with the $\sigma$-algebra
generated by the coordinates $\pr_t\colon X^I\rightarrow X$, $\pr_t((m_i)_{i\in I})=m_t$ for
$(m_i)_{i\in I}\in X^I$ and
 $t\in I$.
Then $X^I$ is a measurable space, and 
$\underline{X^I}$ defines a Borel sheaf by \cref{prop: sheaf}.

\begin{lemma}\label{lem: product}
	Let $X$ be a standard Borel space, and
	consider the measurable space $X^I=\prod_{t\in I} X$ equipped with the product $\sigma$-algebra.
	Then we have a canonical isomorphism
	\[
		\underline{X^I}\cong\prod_{t\in I}\ul X.
	\]
	In other words, $\underline{X^I}$ is a product of $\ul X$ in the Borel topos.
\end{lemma}

\begin{proof}
	We prove the universal property of the product for Borel sheaves.
	For any $S\in\SBorel$, we have an isomorphism
	\[
		\underline{X^I}(S)=\Meas\Bigl(S,\prod_{t\in I} X\Bigr)\cong\prod_{t\in I}\SBorel(S,X)=\prod_{t\in I}\ul X(S),
	\]
	where the middle isomorphism follows from the universal property of the product for measurable spaces
	and that $\SBorel$ is a full subcategory of $\Meas$.
	This isomorphism is functorial with respect to $S$, hence defines an isomorphism of Borel sheaves as desired.
\end{proof}

In what follows, we will simply denote $\underline{X^I}$ by $X^I$.
Borel sheaves allow for a natural definition of the space of measurable paths.  
For a set $I$ and a standard Borel space $X$, we call a map $\gamma\colon I\rightarrow X$ a \emph{path},
so that $X^I=\Set(I,X)$ is the set of paths.
If $I$ is a standard Borel space, then we call a measurable map $\gamma\colon I\rightarrow X$ a \emph{measurable path}.
Regarding $I$ as a set, we have an inclusion $\SBorel(I,X)\subset\Set(I,X)=\prod_{t\in I}X$, 
and $\SBorel(I,X)$ has the induced $\sigma$-algebra structure.
However, in general, the evaluation map
\begin{equation}\label{eq: joint}
	\SBorel(I,X)\times I\rightarrow X,\qquad (\gamma,t)\mapsto \gamma(t)
\end{equation}
is not measurable for the product $\sigma$-algebra structure on $\SBorel(I,X)\times I$.
In fact, Aumann \cite{Aum61} showed that for $I=X=[0,1]$, there is no 
$\sigma$-algebra on $\SBorel(I,X)$ for which \eqref{eq: joint} is measurable.
However, we can prove that this map is induced from a morphism of Borel sheaves.

\begin{lemma}\label{lem: MP}
	Let $I$ and $X$ be standard Borel spaces.
	We define the sheaf of measurable paths $[I,X]$ by
	\[
		[I,X](S)\coloneqq\SBorel(S\times I,X),\qquad S\in\SBorel.
	\]
	Then $[I,X]$ is a Borel sheaf, and the natural morphism $[I,X]\times I\rightarrow X$
	given by associating to $\gamma\in [I,X](S)$ and $t\in I(S)$ the measurable map
	\[
		\gamma\circ (\id_S, t)\colon S\rightarrow X
	\]
	in $X(S)=\SBorel(S,X)$ is a morphism of Borel sheaves.   
	In particular, the section at $S=\bsone$ induces the map \eqref{eq: joint}.
\end{lemma}

\begin{proof}
	For a measurable map $v\colon S'\rightarrow S$, we have 
	a map $[I,X](S)\rightarrow [I,X](S')$ given by mapping $\gamma\in [I,X](S)=\SBorel(S\times I,X)$
	to $\gamma'=\gamma\circ (v\times \id_I)\in [I,X](S')=\SBorel(S'\times I,X)$,
	which shows that
	$S\mapsto [I,X](S)$ gives a contravariant functor on $\SBorel$,
	hence a presheaf.  
	Again by \cref{rem: sheaf}, in order to prove that $[I,X]$ is a sheaf,
	it is sufficient to prove that for any countable 
	Borel partition  $(S_k)_{k\in K}$ of $S$, the map
	\begin{equation}\label{eq: E}
		[I,X](S)\rightarrow \prod_{k\in K} [I,X](S_k), \qquad \gamma\mapsto (\gamma|_{S_k\times I})_{k\in K}
	\end{equation}
	is bijective, where $\gamma\in [I,X](S)=\SBorel(S\times I,X)$
	and  $\gamma|_{S_k\times I}\in [I,X](S_k)=\SBorel(S_k\times I,X)$
	is the restriction of $\gamma$ to $S_k\times I$
	for any $k\in K$.  Note that \eqref{eq: E} is the map
	 \eqref{eq: sheaf} for $M=X$ and the Borel partition $(S_k\times I)_{k\in K}$ of $S\times I$.  
	 Since $X$ is a Borel sheaf, \eqref{eq: sheaf} is an isomorphism,
	 which proves that $[I,X]$ is a Borel sheaf.
	For any measurable map $v\colon S'\rightarrow S$ and $t\in I(S)$, we have a commutative diagram
	\[
		\xymatrix@C=40pt{
			S'  \ar[r]^-{(\id,t')} \ar[d]^v&  S'\times I \ar[d]^{v\times\id_I} \ar[r]^-{\gamma'} &  X\ar@{=}[d]\\
			S  \ar[r]^-{(\id,t)} &  S\times I  \ar[r]^\gamma &  X,
		}
	\]	
	where $t'=t\circ v$ and $\gamma'=\gamma\circ(v\times\id_I)$.
	This shows that $[I,X]\times I\rightarrow X$ is functorial, hence
	defines a morphism of Borel sheaves.
	The assertion for $S=\bsone$ follows from the fact that
	$[I,X](\bsone)=\SBorel(I,X)$, $I(\bsone)=I$, and $X(\bsone)=X$
	as sets.
\end{proof}

Our view is that although \eqref{eq: joint} is not a measurable map in any classical sense,
it is nevertheless a well-behaved map since it is induced from a morphism of Borel sheaves.
This is one of the reasons we introduce Borel sheaves.
Note that for any standard Borel spaces $S,X,I$, we have
\[
	\SBorel^\bssim(S,[I,X])=[I,X](S)=\SBorel(S\times I,X).
\]
Note that $[I,X]$ is the exponential of $X$ by $I$ in the Borel topos,
and it is different from the product $X^I=\prod_{t\in I}X$ of \cref{lem: product}, 
which uses $I$ only as a set.
Restricting to each $t\in I$ gives a morphism of Borel sheaves
\begin{equation}\label{eq: inclusion}
	i\colon [I,X]\rightarrow X^I,
\end{equation}
whose section on $S$ is given by the inclusion $\SBorel(S\times I,X)\subset\Meas(S,X^I)$ 
mapping a measurable map $\gamma\colon S\times I\rightarrow X$ to the measurable map $s\mapsto\gamma(s,-)$.

The examples of Borel sheaves given above are in fact quasi-Borel spaces.

\begin{remark}\label{rem: QB}
	We consider $\R$ to be a standard Borel space with the $\sigma$-algebra structure induced
	from the Euclidean metric.
	As noted in Heunen--Kammar--Staton--Yang \cite[Proposition 34]{HKSY17},
	quasi-Borel spaces correspond to concrete Borel sheaves, i.e.\
	a Borel sheaf $X$ such that the map
	\[
		X(\bbR)\rightarrow\Set(\bbR, X(\bsone)),\qquad \alpha\mapsto (r\mapsto r^*\alpha)
	\]
	is injective.  Here, for any $r\in\bbR$,
	we let $r^*\colon X(\bbR)\rightarrow X(\bsone)$ be the pull-back with respect to the 
	map $r\colon\bsone\rightarrow\bbR$ given by $*\mapsto r$.
	
	For a concrete Borel sheaf $X$,
	let $X_0\coloneqq X(\bsone)$ and $M_{X_0}\coloneqq  X(\bbR)\subset\Set(\bbR,X(\bsone))$, 
	which we view as a set of maps $\alpha\colon\bbR\rightarrow X_0$.
	Then the pair $(X_0, M_{X_0})$ defines a quasi-Borel space in the sense of 
	\cite[Definition 7]{HKSY17}.  One can prove that the category of quasi-Borel spaces $\QBorel$
	is equivalent to the full subcategory of the Borel topos $\SBorel^\bssim$ consisting of concrete
	Borel sheaves (see \cite[IX.\ A.]{HKSY17}).
\end{remark}

The Borel sheaves $X^I$ and $[I,X]$ defined above are in fact 
concrete, and correspond to quasi-Borel spaces through the equivalence of \cref{rem: QB}.

%
%
%
\section{The Left Giry Monad}\label{sec: left}
%
%
%

Any measurable map $u\colon X\rightarrow Y$ of standard Borel spaces induces 
the push-forward map $u\colon\sP(X)\rightarrow\sP(Y)$ on the space of probability measures.
This correspondence maps the identity to the identity and is compatible with compositions 
of measurable maps.  Hence $\sP$ defines a functor
\[
	\sP\colon\SBorel\rightarrow\SBorel.
\]
Using this functor, Giry \cite{G82} constructed a monad, which is now known as the Giry monad.
In this section, we extend the monad $\sP$ to the Borel topos, via the left Kan extension,
to construct the left Giry monad $\sL$.

%
\subsection{Monads and Kan Extensions}\label{subsec: monads}
%

In this subsection, we review the definition of a monad,
and then introduce the left and right Kan extensions. 
We recall that an endofunctor is a functor from a category to itself.

\begin{definition}\label{def: monad}
	A \emph{monad} on a category $\catC$ is a triple $(\sT,\delta,m)$, consisting of a covariant functor 
	$\sT\colon\catC\rightarrow\catC$ and two natural transformations
	in the category of endofunctors of $\catC$,
	\begin{enumerate}
		\item a \emph{unit} $\delta\colon\id_\catC\rightarrow \sT$, and	
		\item a \emph{multiplication} $m\colon \sT\circ \sT\rightarrow \sT$,
	\end{enumerate}
	 satisfying 
	\begin{align}\label{eq: monad_axioms}
		m\circ (\id_\sT\odot\delta) &= \id_\sT = m\circ (\delta\odot\id_\sT),&
		m\circ (\id_\sT\odot m)&= m\circ (m\odot\id_\sT).
	\end{align}
\end{definition}

Condition \eqref{eq: monad_axioms} corresponds to the commutative diagrams of natural transformations
\begin{align*}
	\xymatrix@C=40pt{\sT  \ar[r]^-{\id_\sT\odot \delta}\ar[d]_-{\delta\odot \id_\sT} \ar[dr]^-{\id_\sT}&\sT\circ \sT \ar[d]^-m\\  
	\sT\circ \sT\ar[r]^-m & \sT,
	 } &
	&\xymatrix@C=40pt{\sT\circ \sT\circ \sT  \ar[r]^-{m\odot \id_\sT}\ar[d]_{\id_\sT\odot m} & \sT\circ \sT\ar[d]^-{m}\\  
	 \sT\circ \sT\ar[r]^-{m} & \sT.
	 } 
\end{align*}
The symbol
$\circ$ denotes the composition of natural transformations,
also known as the vertical composition,
whereas $\odot $ denotes horizontal compositions, so that
$\id_\sT\odot  \delta$ and $\delta\odot \id_\sT$ 
are natural transformations given by
\begin{align*}
	(\id_\sT\odot  \delta)_X&=\sT(\delta_X)\colon \sT(X) \rightarrow \sT(\sT(X)),&
	(\delta\odot \id_\sT)_X&=\delta_{\sT(X)}\colon \sT(X) \rightarrow \sT(\sT(X))
\end{align*}
for any $X\in\catC$.

We consider the monad structure on $\sP$.
Let $j\colon\SBorel\rightarrow\SBorel_\sP$ be the faithful embedding
given by the identity on objects.
We let $j^*\colon\SBorel_\sP\rightarrow\SBorel$ be the functor given by $j^*(X)\coloneqq\sP(X)$
on objects, and mapping any stochastic morphism $p\colon X\rightarrow Y$
to the corresponding measurable map $p\colon\sP(X)\rightarrow\sP(Y)$ 
of \eqref{eq: induced} given by mapping $\mu\in\sP(X)$ to the push-forward $p(\mu)\in\sP(Y)$.
For any standard Borel space $X$,
we define the unit to be the measurable map 
\[
	\delta_X\colon X\rightarrow\sP(X)
\]
defined as the deterministic morphism 
associated to the identity $\id_X\colon X\rightarrow X$.
Then $\delta_X$ is explicitly given by $\delta_X(x)\coloneqq\delta_x(\cdot)$, 
where $\delta_x(\cdot)$ is the Dirac delta measure on $X$.
Moreover, let
\[
	\varepsilon_{\sP(X)}\colon\sP(X)\rightarrow X
\]
be the stochastic morphism corresponding to the identity map $\id_{\sP(X)}\colon\sP(X)\rightarrow\sP(X)$,
and we define the multiplication
\[
	m_X\coloneqq j^*(\varepsilon_{\sP(X)})\colon\sP(\sP(X))\rightarrow\sP(X)
\]
to be the corresponding measurable map in $\SBorel$.
The maps $\delta$ and $m$ are functorial with respect to $X$, hence give natural transformations
\begin{align*}
	\delta&\colon\id\rightarrow\sP,&
	m&\colon\sP\circ\sP\rightarrow\sP
\end{align*}
between endofunctors of $\SBorel$, where $\id$ is the identity functor on $\SBorel$.

\begin{theorem}\label{thm: classical}
	The triple $(\sP,\delta,m)$ forms a monad on $\SBorel$.
\end{theorem}

\begin{proof}
	This is proved in Giry \cite[Theorem 1]{G82}.
	An alternative proof is given as follows.
	We have
	\[
		\SBorel_\sP(j(X),Y)=\SBorel(X,j^*(Y)),
	\]
	hence $j$ is a left adjoint of $j^*$.
	We have natural transformations $\eta\colon\id\rightarrow j^*\circ j$
	and $\varepsilon\colon j\circ j^*\rightarrow\id$ of endofunctors 
	giving the above adjunction. 
	Noting that $\sP=j^*\circ j$ and $\sP\circ\sP=j^*\circ( j\circ j^*)\circ j$,
	we have $\delta=\eta\colon\id\rightarrow\sP$, and
	\[
		m=\id_{j^*}\odot\varepsilon\odot\id_j\colon\sP\circ\sP\rightarrow\sP.
	\]
	Then $(\sP,\delta,m)$ is a monad, since it is the 
	monad associated to the adjunction $(j,j^*)$.
	 See \cite[VI.\S1]{M98} for details.
\end{proof}

We next introduce the left and right Kan extension of functors.
A standard reference is \cite[Chapter X]{M98}.  See also \cite[Chapter 6]{R16}.
Suppose we have a functor $\iota\colon\catB\rightarrow\catC$.
For any functor $H\colon \catC\rightarrow\catD$, the composition with $\iota$
gives a functor $H\circ \iota\colon\catB\rightarrow\catD$.
\[
	\xymatrix@C=40pt{
		\catC \ar[r]^H &\catD \\
		\catB \ar[u]^\iota \ar[ur]_{H\circ \iota}& 
	}
\]
This defines a functor
\[
	\iota^*\colon\Func(\catC,\catD)\rightarrow\Func(\catB,\catD),\qquad H\mapsto \iota^*H =H\circ \iota.
\]
The Kan extensions are the left and right adjoints of this functor.

\begin{definition}
	Consider a functor $T\in\Func(\catB,\catD)$.
	\begin{enumerate}
	\item A \emph{left Kan extension} of $T$ along $\iota$ is a pair consisting of a functor
	$
		LT\in\Func(\catC,\catD)
	$
	and a unit $\eta\in\Nat(T,\iota^*LT)$
	such that for any $G\in\Func(\catC,\catD)$,
	the map $\Nat(LT,G)\rightarrow\Nat(T,\iota^*G)$ given by $w\mapsto \iota^*w\circ\eta$
	gives a bijection
	\begin{equation}\label{eq: LKan}
		\Nat(LT,G)=\Nat(T,\iota^*G).
	\end{equation}
	\item A \emph{right Kan extension} of $T$ along $\iota$ is a pair consisting of a functor 
	$
		RT\in\Func(\catC,\catD)
	$
	and a counit $\varepsilon\in\Nat(\iota^* RT,T)$
	such that for any $F\in\Func(\catC,\catD)$,
	the morphism $\Nat(F, RT)\rightarrow 
	\Nat(\iota^* F,T)$ given by $v\mapsto \varepsilon\circ \iota^* v$ gives a bijection
	\begin{equation}\label{eq: R}
		\Nat(F,RT)=\Nat(\iota^*F, T).
	\end{equation}
	\end{enumerate}
\end{definition}

We next show that if the categories $\catB$ and $\catC$ are sufficiently small and
$\catD$ has small colimits (resp.\ small limits), then the left (resp.\ right) Kan extension
of a functor exists.

\begin{definition}\label{def: comma}
	Let $X$ be an object of $\catC$.
	\begin{enumerate}
		\item We define $(\iota\downarrow X)$ to be the category whose objects are pairs $(V,\alpha)$,
		where $V$ is an object of $\catB$ and $\alpha\colon \iota(V)\rightarrow X$ is a morphism in $\catC$,
		and whose morphisms $(V,\alpha)\rightarrow(V',\alpha')$ are morphisms $u\colon V\rightarrow V'$
		in $\catB$ such that $\alpha'\circ \iota(u)=\alpha$.
		\item We define $(X\downarrow\iota)$ to be the category whose objects are pairs $(W,\beta)$,
		where $W$ is an object of $\catB$ and $\beta\colon X\rightarrow \iota(W)$ is a morphism in $\catC$,
		and whose morphisms $(W,\beta)\rightarrow(W',\beta')$ are morphisms $u\colon W\rightarrow W'$
		in $\catB$ such that $\iota(u)\circ \beta=\beta'$.
		\end{enumerate}
\end{definition}

In what follows, we denote the structure morphisms of the objects of $(\iota\downarrow X)$ by $\alpha$
and those of $(X\downarrow\iota)$ by $\beta$, so that $\alpha$ is a morphism into $X$ and $\beta$ is a morphism out of $X$.

Given $T\colon\catB\rightarrow\catD$, 
 mapping $(W,\beta)\mapsto T(W)$ and
$u\mapsto T(u)$ defines a functor $(X\downarrow\iota)\rightarrow\catD$, 
and similarly, mapping $(V,\alpha)\mapsto T(V)$ and $u\mapsto T(u)$ defines a
functor $(\iota\downarrow X)\rightarrow\catD$.

\begin{theorem}\label{thm: Kan}
	Suppose that the category $\catB$ is essentially small and that $\catC$ is locally small, and let
	$T\colon\catB\rightarrow\catD$ be a functor.
	\begin{enumerate}
	\item If $\catD$ has small colimits, then the left Kan extension $LT$ exists and is given by
		\[
			LT(X)\coloneqq\colim_{(V,\alpha)\in(\iota\downarrow X)}T(V).
		\]
		This defines a functor
		$
			L\colon\Func(\catB,\catD)\rightarrow\Func(\catC,\catD)
		$
		which is left adjoint to $\iota^*$.
	\item If $\catD$ has small limits, then the right Kan extension $RT$ exists and is given by
		\[
			RT(X)\coloneqq\lim_{(W,\beta)\in(X\downarrow\iota)}T(W).
		\]
		This defines a functor
		$
			R\colon\Func(\catB,\catD)\rightarrow\Func(\catC,\catD)
		$
		which is right adjoint to $\iota^*$.
	\end{enumerate}
\end{theorem}

\begin{proof}
	Our conditions on $\catB$ and $\catC$ guarantee that for any object $X$ of $\catC$,
	the categories $(\iota\downarrow X)$ and $(X\downarrow\iota)$ are essentially small,
	i.e.\ equivalent to the small categories obtained by restricting to a small skeleton of $\catB$.
	Hence the colimit and the limit above exist in $\catD$, and may be computed over these small categories.
	A morphism $z\colon X\rightarrow Y$ in $\catC$ induces functors
	$(\iota\downarrow X)\rightarrow(\iota\downarrow Y)$ given by $(V,\alpha)\mapsto(V,z\circ \alpha)$ and
	$(Y\downarrow\iota)\rightarrow(X\downarrow\iota)$ given by $(W,\beta)\mapsto(W,\beta\circ z)$
	which give the maps $LT(X)\rightarrow LT(Y)$ and $RT(X)\rightarrow RT(Y)$.
	Hence $LT$ and $RT$ are functors $\catC\rightarrow\catD$.
	The unit
	$\eta_V\colon T(V)\rightarrow LT(\iota(V))$ is the colimit injection at
	$(V,\id_{\iota(V)})$, and the counit $\varepsilon_W\colon RT(\iota(W))\rightarrow T(W)$ is the
	limit projection at $(W,\id_{\iota(W)})$.
	These give the left and right Kan extensions (\cite[Chapter X, \S4, Theorem 1]{M98} and its dual,
	see also
	\cite[Theorem 6.2.1]{R16}).
	The fact that $L$ and $R$ define functors follows from the functoriality of the construction.
\end{proof}

\begin{corollary}\label{cor: K}
	In the setting of \cref{thm: Kan}, if the functor $\iota\colon\catB\rightarrow\catC$ is fully faithful,
	then the unit and the counit give isomorphisms
	\begin{align*}
		\eta&\colon T\cong \iota^*LT,&\varepsilon&\colon \iota^*RT\cong T.
	\end{align*}
\end{corollary}

\begin{proof}
	If $\iota$ is fully faithful, then $(X,\id_{\iota(X)})$ is a terminal object of $(\iota\downarrow \iota(X))$
	and an initial object of $(\iota(X)\downarrow\iota)$, so the colimit and the limit are attained
	there (see \cite[Corollary 6.2.3]{R16}).
\end{proof}

We proceed to define the left Giry monad on the Borel topos
using the left Kan extension. 
The category $\SBorel$ is an essentially small category.  Since the Borel topos
$\SBorel^\bssim$ is a Grothendieck topos, 
it is cocomplete (see \cite[Exp.~II, Th\'eor\`eme~4.1]{SGA4}) and locally small.
Hence by \cref{thm: Kan}, the left Kan extension
\begin{equation}\label{eq: LKE}
	L(\iota\circ\sP)\colon\SBorel^\bssim\rightarrow\SBorel^\bssim
\end{equation}
exists  and is given as the colimit
$L(\iota\circ\sP)(X)=\colim_{(V,\alpha)\in(\iota\downarrow X)}\sP(V)$ in the Borel topos.

The colimit in $\SBorel^\bssim$ is the sheafification of the colimit in the category of presheaves on $\SBorel$
(see \cite[Exp.~II, Th\'eor\`eme~4.1]{SGA4}).
In \S\ref{subsec: left Giry}, we first consider the colimit in the category of presheaves,
and prove that this gives a monad $\sL$ on the category of presheaves on $\SBorel$.
We then prove in \S\ref{subsec: spans}, using specific properties of the Borel topos, 
that this colimit is a Borel sheaf for any Borel sheaf $Y$, so that the monad structure 
of $\sL$
restricts to that of $L(\iota\circ\sP)$ on $\SBorel^\bssim$.

%
\subsection{The Left Giry Monad on Presheaves}\label{subsec: left Giry}
%

In this subsection, we extend the Giry monad first to a monad on the category of presheaves on 
$\SBorel$.  We will use the construction of a monad associated to an adjunction, given in
\cite[VI.\S1]{M98}.  
Denote by
\[
	j\colon\SBorel\rightarrow\SBorel_\sP
\]
 the faithful functor from the category of standard Borel spaces to the stochastic category
 consisting of standard Borel spaces,
 mapping any measurable map to the associated deterministic morphism.
A presheaf on $\SBorel_\sP$ is a contravariant functor 
\[
	\cG\colon \SBorel^\circ_\sP\rightarrow\Set,
\]
and the morphisms of presheaves are again given by the natural transformations.
If we denote by $\SBorel_\sP^\bsw$ the category of presheaves on  $\SBorel_\sP$,
the composition with the functor $j$ gives a functor
\[
	j^*\colon\SBorel_\sP^\bsw\rightarrow\SBorel^\bsw, \qquad \cG\mapsto j^*\cG\coloneqq \cG\circ j.
\]
We first prove the existence of a left adjoint functor $j_!$ of $j^*$.
In what follows,
for any standard Borel space $S$, we define $ (j^\circ \downarrow S)$
to be the category defined as in \cref{def: comma} (1), whose objects are pairs $(V,\mu)$, where
$V$ is a standard Borel space and $\mu\colon S\rightarrow V$ is a stochastic morphism,
i.e.\ a morphism in $\SBorel_\sP$.
Note that $\mu^\circ\colon V\rightarrow S$ is a morphism in $\SBorel_\sP^\circ$.

\begin{lemma}\label{lem: adjoint}
	For any presheaf $\cX$ on $\SBorel$, we let $j_! \cX$ be the presheaf on $\SBorel_\sP$
	given by
	\begin{equation}\label{eq: j!}
		j_!\cX(S)\coloneqq\colim_{(V,\mu)\in (j^\circ \downarrow S)}\cX(V)
	\end{equation}
	for any standard Borel space $S$.	
	This defines a functor 
	$
		j_!\colon\SBorel^\bsw\rightarrow\SBorel_\sP^\bsw
	$
	which gives the left adjoint functor of $j^*$.  In other words, 
	we have a functorial bijection
	\begin{equation}\label{eq: adjoint}
		\SBorel^\bsw_\sP(j_! \cX,\cG)\cong \SBorel^\bsw(\cX,j^* \cG)
	\end{equation}
	for any presheaf $\cX$ on $\SBorel$ and presheaf $\cG$ on $\SBorel_\sP$.
\end{lemma}

\begin{proof}
	Since the category $\SBorel$ is essentially small, $\SBorel_\sP$ is locally small, and $\Set$ has 
	small colimits, by \cref{thm: Kan} (1), there exists a left Kan extension 
	\[
		j_!\cX\colon \SBorel_\sP^\circ\rightarrow\Set
	\]
	given by the formula \eqref{eq: j!},
	which defines a presheaf on $\SBorel_\sP$.
	Again by \cref{thm: Kan} (1),
	this construction defines the functor $j_!\colon\SBorel^\bsw\rightarrow\SBorel_\sP^\bsw$
	satisfying \eqref{eq: adjoint}.
\end{proof}

The functor $j_!$ is the extension to presheaves of the faithful
functor $j\colon\SBorel\rightarrow\SBorel_\sP$.
The adjunction isomorphism \eqref{eq: adjoint} is induced by natural transformations
\begin{align}\label{eq: NT}
	\delta&\colon\id\rightarrow j^*\circ j_!,  &
	\varepsilon&\colon j_!\circ j^*\rightarrow\id,
\end{align}
which are given as follows.
For any presheaf $\cX$ on $\SBorel$, the natural transformation $\delta$ induces
the morphism
\[
	\delta_{\cX}\colon\cX\rightarrow j^*( j_!\cX),
\]
corresponding to $\id_{j_!\cX}$ for $\cG=j_! \cX$ in the left hand side of \eqref{eq: adjoint},
and  for any presheaf $\cG$ on $\SBorel_\sP$,  the natural transformation $\varepsilon$ induces
the morphism
\[
	\varepsilon_\cG\colon j_!( j^*\cG)\rightarrow \cG
\]
corresponding to 
$\id_{j^* \cG}$ for $\cX=j^*\cG$ in the right hand side of \eqref{eq: adjoint}.

We use the functors $j^*$ and $j_!$ to construct the monad $\sL$ defined by the adjunction.
We will prove in \S\ref{subsec: spans} that the restriction of $\sL$
to the Borel topos coincides with the left Kan extension $L(\iota\circ\sP)$ defined in \eqref{eq: LKE}.

\begin{lemma}\label{lem: monad}
	Let $j_!$ be the functor defined in \cref{lem: adjoint},
	and consider the functor
	\[
		\sL\coloneqq j^*\circ j_!\colon \SBorel^\bsw \rightarrow \SBorel^\bsw.
	\]
	Let $\delta_\sL\colon\id\rightarrow\sL$ be the natural transformation $\delta$ given in
	\eqref{eq: NT}, and let
	\[
		m_\sL\colon \sL\circ\sL\rightarrow\sL
	\]
	 be the natural transformation given by 
	 \[
	 	m_\sL\coloneqq \id_{j^*}\odot\varepsilon\odot\id_{j_!}
		\colon j^*\circ(j_!\circ j^*)\circ j_!\rightarrow j^*\circ j_!.
	\]
	Then the triple $(\sL,\delta_\sL,m_\sL)$ defines a monad in the sense of \cref{def: monad}.
\end{lemma}

\begin{proof}
	As in the case of \cref{thm: classical},
	the monad $(\sL,\delta_\sL,m_\sL)$ is the standard construction of a 
	monad associated to the adjunction $(j_!,j^*)$.
	See \cite[VI \S1]{M98} for details.
\end{proof}

We denote by $\hat\iota\colon\SBorel\rightarrow\SBorel^\bsw$ and
$\hat\iota_\sP\colon\SBorel_\sP\rightarrow\SBorel_\sP^\bsw$ the Yoneda embeddings,
mapping any standard Borel space to its associated presheaves.
We simply write $X$ for $\hat\iota(X)$ and $\hat\iota_\sP(X)$ in $\SBorel^\bsw$
and $\SBorel^\bsw_\sP$ for any standard Borel space $X$.
Note that by Yoneda's lemma, we have
\begin{align*}
	\SBorel^\bsw(X,\cF)&=\cF(X),  &
	\SBorel^\bsw_\sP(X,\cG)&=\cG(X)
\end{align*}
for any presheaves $\cF$ on $\SBorel$ and $\cG$ on $\SBorel_\sP$.
The monad $(\sL,\delta_\sL,m_\sL)$ extends the Giry monad $(\sP,\delta,m)$
with respect to the embedding $\hat\iota$.

\begin{proposition}\label{prop: L extends}
	The monad $(\sL,\delta_\sL,m_\sL)$ extends the Giry monad $(\sP,\delta,m)$.
	In other words, for any standard Borel space $X$, we have a canonical isomorphism
	\[
		\sL(X)\cong\sP(X)
	\]
	functorial in $X$, through which $\delta_{\sL,\hat\iota(X)}$ and $m_{\sL,\hat\iota(X)}$ are identified with
	$\hat\iota(\delta_X)$ and $\hat\iota(m_X)$.
\end{proposition}

\begin{proof}
	For any presheaf $\cG$ on $\SBorel_\sP$, 
	noting that $j^*\cG(X)=\cG(j(X))=\cG(X)$ for any standard Borel space $X$
	since $j$ is the identity on objects,
	by \eqref{eq: adjoint} and Yoneda's lemma, we have
	\[
		\SBorel_\sP^\bsw(j_!(X),\cG)\cong\SBorel^\bsw(X,j^*\cG)=
		\cG(j (X))=
		\cG(X)
		=\SBorel_\sP^\bsw(X,\cG),
	\]
	which implies that $j_!(X)\cong X$ in $\SBorel_\sP^\bsw$.
	Moreover, for any standard Borel space $S$, we have
	\[
		j^*(X)(S)=\SBorel_\sP(S,X)=\SBorel(S,\sP(X)),
	\]
	hence $j^*(X)=\sP(X)$.  This gives
	$\sL(X)=j^*(j_!(X))\cong\sP(X)$.
	Through this isomorphism, the morphism of presheaves
	given as the section of $\delta_\sL$ on the presheaf $X=\hat\iota(X)$
	\[
		\delta_{\sL,\hat\iota(X)}\colon X\rightarrow j^*(j_!(X))
	\]
	is the map $\SBorel(S,X)\rightarrow\SBorel_\sP(S,X)$ induced by $j$,
	which maps $u$ to $\delta_X\circ u$.  Hence $\delta_{\sL,\hat\iota(X)}=\hat\iota(\delta_X)$.
	For the multiplication, let $\cG=X$ as presheaves on $\SBorel_\sP$, so that $j^*\cG=\sP(X)$ 
	as presheaves on
	$\SBorel$, and
	$j_!(j^*\cG)\cong j_!(\sP(X))\cong\sP(X)$ as presheaves on $\SBorel_\sP$.
	The morphism of presheaves
	\[
		\varepsilon_\cG\colon\sP(X)\rightarrow X
	\] 
	on $\SBorel_\sP$ corresponds to the identity
	of $\sP(X)$ as presheaves on $\SBorel$
	through \eqref{eq: adjoint}, hence by Yoneda's lemma, it is induced by the
	stochastic morphism $\varepsilon_{\sP(X)}\colon\sP(X)\rightarrow X$ given by the measurable map $\id_{\sP(X)}$.
	Then $m_{\hat\iota(X)}=j^*(\varepsilon_\cG)$ is the map
	\[
		\SBorel(S,\sP(\sP(X)))\rightarrow\SBorel(S,\sP(X)),\qquad\nu\mapsto m_X\circ\nu,
	\]
	hence $m_{\hat\iota(X)}=\hat\iota(m_X)$.
\end{proof}

We next express the functor $\sL$ as a left Kan extension
of $\hat\iota\circ\sP$ along $\hat\iota$.
Let $\cX$ be a presheaf on $\SBorel$, and let $S$ be a standard Borel space.  
Since $j$ is the identity on objects, we have $\sL(\cX)(S)=(j_!\cX)(S)$.
By \cref{lem: adjoint}, we have
\[
 	j_! \cX(S)=\colim_{(V,\mu)\in (j^\circ \downarrow S)} \cX(V),
\]
where the colimit is over the category $(j^\circ\downarrow S)$, whose objects are pairs 
$(V,\mu)$ consisting of a standard
Borel space $V$ and a stochastic morphism $\mu\colon S\rightarrow V$, and whose morphisms
$(V,\mu)\rightarrow(V',\mu')$ are measurable maps $u\colon V'\rightarrow V$ 
such that $u\circ\mu'=\mu$,
which induce the maps $\cX(V)\rightarrow\cX(V')$ given by $\alpha\mapsto\alpha\circ u$.
Note that by Yoneda's lemma, $\alpha\in\cX(V)=\SBorel^\bsw(V,\cX)$,
hence corresponds to a morphism of presheaves $\alpha\colon V\rightarrow\cX$.
Hence by definition of the colimit, $(j_!\cX)(S)$ is the set of triples $(\mu,(V,\alpha))$ 
consisting of a standard Borel space $V$,
a stochastic morphism $\mu\colon S\rightarrow V$ and a morphism of presheaves $\alpha\colon V\rightarrow\cX$,
modulo the equivalence relation generated by
\begin{equation}\label{eq: gen}
	(u\circ\mu',(V,\alpha))\sim(\mu',(V',\alpha\circ u))
\end{equation}
for measurable maps $u\colon V'\rightarrow V$.
We let $(\hat\iota\downarrow\cX)$ be the category
 whose objects are pairs 
$(V,\alpha)$ consisting of a standard
Borel space $V$ and a morphism of presheaves $\alpha\colon V\rightarrow\cX$, and whose morphisms
$(V',\alpha')\rightarrow(V,\alpha)$ are measurable maps $u\colon V'\rightarrow V$ 
such that $\alpha\circ u=\alpha'$. Then noting that any 
stochastic morphism $\mu\colon S\rightarrow V$
corresponds to a section $\mu\in\sP(V)(S)=\SBorel_\sP(S,V)$, we see again from the definition 
of the colimit that
\begin{equation}\label{eq: explicit}
	j_!\cX(S)=\colim_{(V,\alpha)\in (\hat\iota \downarrow\cX)}\sP(V)(S).
\end{equation}
This gives the following result.

\begin{proposition}\label{prop: L explicit}
	Let $\cX$ be a presheaf on $\SBorel$.  Then we have
	\begin{equation}\label{eq: L}
		\sL(\cX)=\colim_{(V,\alpha)\in(\hat\iota\downarrow\cX)}\sP(V),
	\end{equation}
	functorially in $\cX$, so that $\sL$ coincides with
	the left Kan extension 
	\[
		\sL=L(\hat\iota\circ\sP)\colon\SBorel^\bsw\rightarrow\SBorel^\bsw
	\]
	of $\hat\iota\circ\sP$ along $\hat\iota\colon\SBorel\rightarrow\SBorel^\bsw$.
	Moreover, for any standard Borel space $S$, the sections of $\sL(\cX)(S)$
	are given by classes
	\[
		[\mu,(V,\alpha)]\in\sL(\cX)(S)
		\qquad\text{also sometimes written}\qquad
		S\xrightarrow\mu V\xrightarrow\alpha\cX
	\]
	represented by triples $(\mu,(V,\alpha))$ 
	consisting of a standard Borel space $V$,
	a stochastic morphism $\mu\colon S\rightarrow V$ and a morphism of presheaves 
	$\alpha\colon V\rightarrow\cX$,
	modulo the equivalence relation generated by \eqref{eq: gen}
	for measurable maps $u\colon V'\rightarrow V$.
\end{proposition}

\begin{proof}
	For any presheaf $\cX$ on $\SBorel$ and standard Borel space $S$, by \eqref{eq: explicit}, we have
	\[
		\sL(\cX)(S)=(j^*(j_!\cX))(S)=j_!\cX(S)=\colim_{(V,\alpha)\in(\hat\iota\downarrow\cX)}\sP(V)(S).
	\]
	Our assertion follows from the definition of the left Kan extension
	of $\hat\iota\circ\sP$ along $\hat\iota$ and the definition of the colimit.
\end{proof}

%
\subsection{The Sheaf Property and Left Stochastic Morphisms}\label{subsec: spans}
%

In this subsection, we first prove that for a Borel sheaf $X$, the presheaf $\sL(X)$ 
on $\SBorel$
defined in \cref{lem: monad} is in fact a Borel sheaf, hence $\sL$ 
coincides with the left Kan extension defined in \eqref{eq: LKE}.
We then define the notion of left stochastic morphisms in the Borel topos.

\begin{proposition}\label{prop: L sheaf}
	For any Borel sheaf $X$,
	the presheaf $\sL(X)$ defined in \eqref{eq: L} 
	is in fact a Borel sheaf.  In other words, $\sL$ defines a functor
	\[
		\sL\colon\SBorel^\bssim\rightarrow\SBorel^\bssim
	\]
	which coincides with the left Kan extension $L(\iota\circ\sP)$
	of $\iota\circ\sP$ along $\iota$ given in \eqref{eq: LKE}.
\end{proposition}

The functor $\sL$ appears in \cite[Lemma 8.2]{SYWHK16}, in the setting of
countable-product-preserving presheaves on a category of measurable spaces.
In our case of standard Borel spaces, the fact that $\sL(X)$ is a Borel sheaf
is proved using the conditional law.
In order to prove \cref{prop: L sheaf},
we first give an alternative description for Borel sheaves 
of the equivalence relation \eqref{eq: gen} in terms of spans, 
proved using the conditional law.

For a Borel sheaf $X$ and a standard Borel space $S$,
consider the set of sections $\sL(X)(S)$.
By \cref{prop: L explicit}, a section of  $\sL(X)(S)$ is represented by a triple
$(\mu,(V,\alpha))$.
We say that a representative $(\mu'',(V'',\alpha''))$ of $\sL(X)(S)$ is a \emph{span between
$(\mu, (V,\alpha))$ and $(\mu', (V',\alpha'))$},
if there exist morphisms 
\[
	u\colon (V'',\alpha'')\rightarrow (V,\alpha),\qquad u'\colon (V'',\alpha'')\rightarrow (V',\alpha')
\]
in $(\iota\downarrow X)$ such that $\mu=u\circ\mu''$ and $\mu'=u'\circ\mu''$.
In other words, the following diagram is commutative.
\begin{equation}\label{eq: RV}
	\xymatrix@C=50pt@R=5pt{
		&  S\ar@/_2ex/[dddl]_\mu  \ar@/^2ex/[dddr]^{\mu'}\ar[dd]_{\mu''}&  \\
		&  &\\
		  & V'' \ar[dl]_u\ar[dr]^{u'}
		\ar[dd]^{\alpha''}&  &\\
		 V\ar[dr]_\alpha & & V' \ar[dl]^{\alpha'} &\\
		& X&
	}
\end{equation}

\begin{lemma}\label{lem: span}
	Let $(\mu, (V,\alpha))$ and $(\mu', (V',\alpha'))$ be representatives of $\sL(X)(S)$.
	Then 
	\[
		[\mu, (V,\alpha)]=[\mu', (V',\alpha')]
	\]
	if and only if there exists a span between $(\mu, (V,\alpha))$ and $(\mu', (V',\alpha'))$.
\end{lemma}

\begin{proof}
	 If there exists a  span between $(\mu, (V,\alpha))$ and $(\mu', (V',\alpha'))$,
	 then by definition of the relation $\sim$,
	 we have $[\mu'',(V'',\alpha'')]=[\mu, (V,\alpha)]$ and $
	[\mu'',(V'',\alpha'')]=[\mu', (V',\alpha')]$, hence  $[\mu, (V,\alpha)]=[\mu', (V',\alpha')]$ as desired.
	For the converse, note first that the relation of being connected by a
	span is reflexive and symmetric. Moreover, for any
	$(V,\alpha)\in(\iota\downarrow X)$, stochastic morphism $\mu\colon S\rightarrow V$ and any morphism
	$u'\colon(V,\alpha)\rightarrow(V',\alpha')$ in $(\iota\downarrow X)$, the
	representative $(\mu,(V,\alpha))$ together with $\id_V$ and $u'$ is a span
	between $(\mu,(V,\alpha))$ and $(u'\circ\mu,(V',\alpha'))$. Hence every generating
	relation of $\sim$ is given by a span, and it suffices to prove that the
	span relation is transitive.

	Now suppose  $(\mu,(V,\alpha))$
	is a span between 
	 $(\mu_1,(V_1,\alpha_1))$ and $(\mu_2,(V_2,\alpha_2))$
	 for $u_1\colon (V,\alpha)\rightarrow (V_1,\alpha_1)$ and 
	 $u_2\colon (V,\alpha)\rightarrow (V_2,\alpha_2)$, 
	 and 
	  $(\mu',(V',\alpha'))$
	is a span between 
	 $(\mu_2,(V_2,\alpha_2))$ and $(\mu_3,(V_3,\alpha_3))$
	  for  $u'_2\colon (V',\alpha')\rightarrow (V_2,\alpha_2)$
	  and $u'_3\colon (V',\alpha')\rightarrow (V_3,\alpha_3)$.
	 Let 
	 \[
	 	V''\coloneqq V \times_{V_2} V' = \{  (x,x')\in V\times V'\mid u_2(x)=u'_2(x') \},
	\]
	which is a standard Borel space.  
	Denote by $\pr_V\colon V''\rightarrow V$ and
	$\pr_{V'}\colon V''\rightarrow V'$ the projections. 
	Since $\alpha=\alpha_2\circ u_2$ and $\alpha'=\alpha_2\circ u'_2$, we have $\alpha\circ\pr_V=\alpha'\circ\pr_{V'}$.
	If we let $\alpha''\coloneqq \alpha\circ\pr_V = \alpha'\circ\pr_{V'}\colon V''\rightarrow X$ be this
	morphism of Borel sheaves, then the projections
	induce morphisms
	$\pr_V\colon (V'',\alpha'')\rightarrow (V,\alpha)$ and $\pr_{V'}\colon (V'',\alpha'')\rightarrow (V',\alpha')$
	in $(\iota\downarrow X)$.
	We have a commutative diagram 
	\[
		\xymatrix@R=10pt@C=40pt{
				& &  &  S\ar@/_4ex/[ddddll]_{\mu_1}\ar@/_3ex/[dddd]^(0.7){\mu_2}
				\ar@/^4ex/[ddddrr]^{\mu_3}\ar@{.>}[dd]^{\exists\mu''}
				\ar@/_2ex/[dddl]_\mu \ar@/^2ex/[dddr]^{\mu'}&  &\\
				& & & & & &\\
				& &  &  V'' \ar[dl]_{\pr_V}\ar[dr]^{\pr_{V'}} &  &\\
				&&  V \ar[dl]_{u_1}\ar[dr]^{u_2} & &  V' \ar[dl]_{u'_2}\ar[dr]^{u'_3}&\\		
				&	V_1& &   V_2 &  & V_3,
		}	
	\]
	where the $u$'s are deterministic maps originating from $V$ or $V'$ and the 
	$\mu$'s are stochastic morphisms originating from $S$.
	Then by \cref{lem: glue}, there exists a stochastic morphism $\mu''\colon S\rightarrow V''$
	making the above diagram commutative.
	The above commutative diagram shows that 
	$(\mu'', (V'', \alpha''))$ is a span between $(\mu_1,(V_1,\alpha_1))$ and $(\mu_3,(V_3,\alpha_3))$,
	proving that the span relation is transitive.
	This shows that $[\mu_1,(V_1,\alpha_1)]=[\mu_3,(V_3,\alpha_3)]$.
\end{proof}

\begin{remark}\label{rem: RV0}
	For a Borel sheaf $X$ and a standard Borel space $S$,
	  \cref{prop: L explicit} implies  that a section of  $\sL(X)(S)$ is represented by a 
	  random variable $((V,\mu),\alpha)$ on $X$ parameterized by $S$ in the sense of \cref{def: RV}.	
	  Then \cref{lem: span} shows that random variables $((V,\mu),\alpha)$ 
	 and $((V',\mu'),\alpha')$ on $X$  parameterized by $S$ coincide in $\sL(X)(S)$
	 if and only if there exists a span, i.e. a random variable $((V'',\mu''),\alpha'')$
	 which fits into the commutative diagram \eqref{eq: RV}.
\end{remark}

Using \cref{lem: span}, the proof of \cref{prop: L sheaf} rests on the following lemma.

\begin{lemma}\label{lem: colimit product}
	Let $\catA$ be a small category, and let $(\cP_k)_{k\in K}$ be a system of
	functors $\cP_k\colon\catA\rightarrow\Set$ indexed by a countable set $K$.
	Suppose that the following conditions hold.
	\begin{enumerate}
		\item The category $\catA$ has countable coproducts.
		\item For any $k\in K$ and objects $\alpha, \alpha'$ of $\catA$, the elements $\mu\in\cP_k(\alpha)$
		and $\mu'\in\cP_k(\alpha')$ coincide in $\colim_\catA\cP_k$ if and only if there exist morphisms
		$u\colon \alpha''\rightarrow\alpha$ and $u'\colon\alpha''\rightarrow\alpha'$ in $\catA$ and an element
		$\mu''\in\cP_k(\alpha'')$ such that $\cP_k(u)(\mu'')=\mu$
		and  $\cP_k(u')(\mu'')=\mu'$.
	\end{enumerate}
	Then the natural map
	\begin{equation}\label{eq: colimit product}
		\colim_{\alpha\in\catA}\Bigl(\prod_{k\in K} \cP_k(\alpha)\Bigr)\rightarrow\prod_{k\in K}\colim_{\alpha\in\catA} \cP_k(\alpha)
	\end{equation}
	is bijective.
\end{lemma}

\begin{proof}
	For $\mu\in\cP_k(\alpha)$, we denote by $[\mu]$ the class of $\mu$ in $\colim_{\catA}\cP_k$.
	The map \eqref{eq: colimit product} is the canonical map of \cite[Chapter IX, \S2 (3)]{M98} 
	exchanging the colimit and the limit and
	maps the class of
	$(\mu_k)_{k\in K}\in\prod_{k\in K}\cP_k(\alpha)$ to $([\mu_k])_{k\in K}$.
	We first prove the surjectivity.
	Consider an element of the right-hand side of \eqref{eq: colimit product},
	and for each $k\in K$, choose a representative $\mu_k\in\cP_k(\alpha_k)$ of its $k$-th component.
	By (1), we have the coproduct $\alpha\coloneqq\coprod_{k\in K}\alpha_k$ in $\catA$,
	with the canonical morphisms $i_k\colon\alpha_k\rightarrow\alpha$.
	If we let $\nu_k\coloneqq\cP_k(i_k)(\mu_k)\in\cP_k(\alpha)$, then $[\nu_k]=[\mu_k]$ for any $k\in K$.
	Hence the class of $(\nu_k)_{k\in K}\in\prod_{k\in K}\cP_k(\alpha)$ maps to the given element.

	We next prove the injectivity.
	Suppose $(\mu_k)_{k\in K}\in\prod_{k\in K}\cP_k(\alpha)$ and
	$(\mu'_k)_{k\in K}\in\prod_{k\in K}\cP_k(\alpha')$
	satisfies $[\mu_k]=[\mu'_k]$ for any $k\in K$.
	By (2), for each $k\in K$, there exist morphisms $u_k\colon\alpha''_k\rightarrow\alpha$
	and $u'_k\colon\alpha''_k\rightarrow\alpha'$ in $\catA$ and an element $\mu''_k\in\cP_k(\alpha''_k)$ such that
	$\cP_k(u_k)(\mu''_k)=\mu_k$ and $\cP_k(u'_k)(\mu''_k)=\mu'_k$.
	Let $\alpha''\coloneqq\coprod_{k\in K}\alpha''_k$ with the canonical morphisms
	$i_k\colon\alpha''_k\rightarrow\alpha''$,
	and let $u\colon\alpha''\rightarrow\alpha$ and $u'\colon\alpha''\rightarrow\alpha'$ be the morphisms
	such that $u\circ i_k=u_k$ and $u'\circ i_k=u'_k$ for any $k\in K$.
	If we let $\nu_k\coloneqq\cP_k(i_k)(\mu''_k)\in\cP_k(\alpha'')$, then we have
	\[
		\cP_k(u)(\nu_k)=\cP_k(u_k)(\mu''_k)=\mu_k,\qquad \cP_k(u')(\nu_k)=\cP_k(u'_k)(\mu''_k)=\mu'_k
	\]
	for any $k\in K$.
	Hence the element $(\nu_k)_{k\in K}\in\prod_{k\in K}\cP_k(\alpha'')$ maps to $(\mu_k)_{k\in K}$ by $u$
	and to $(\mu'_k)_{k\in K}$ by $u'$.
	This shows that $(\mu_k)_{k\in K}$ and $(\mu'_k)_{k\in K}$ define the same element of the left-hand side
	of \eqref{eq: colimit product}.
\end{proof}

We now prove \cref{prop: L sheaf}.

\begin{proof}[Proof of \cref{prop: L sheaf}]
	Let $X$ be a Borel sheaf, and let $S=\coprod_{k\in K}S_k$ be a countable Borel partition
	of a standard Borel space $S$.
	We apply \cref{lem: colimit product} to the category $\catA=(\iota\downarrow X)$ and the functors
	\[
		\cP_k\colon(\iota\downarrow X)\rightarrow\Set,\qquad (V,\alpha)\mapsto\sP(V)(S_k)
	\]
	for $k\in K$, where a morphism $u\colon(V,\alpha)\rightarrow(V',\alpha')$ in $(\iota\downarrow X)$ is mapped to
	the map $\sP(V)(S_k)\rightarrow\sP(V')(S_k)$ given by $\mu\mapsto u\circ\mu$.
	Since $\SBorel$ is essentially small, the category $(\iota\downarrow X)$ is equivalent to a small category,
	and we may calculate the colimits over this small category.

	We first prove that $(\iota\downarrow X)$ has countable coproducts.
	Let $(V_l,\alpha_l)_{l\in L}$ be a family of objects of $(\iota\downarrow X)$ indexed by a countable set $L$,
	and let $V\coloneqq\coprod_{l\in L}V_l$.
	Since $X$ is a Borel sheaf, there exists a unique $\alpha\in X(V)$ such that
	$\alpha|_{V_l}=\alpha_l$ for any $l\in L$, and the inclusions $V_l\rightarrow V$ give
	morphisms $(V_l,\alpha_l)\rightarrow(V,\alpha)$ in $(\iota\downarrow X)$.
	We can see from the construction that $(V,\alpha)$ gives the coproduct of $(V_l,\alpha_l)_{l\in L}$
	in  $(\iota\downarrow X)$.
	This proves condition (1) of \cref{lem: colimit product}.
	Next, for any $k\in K$, we have $\colim_{(\iota\downarrow X)}\cP_k=\sL(X)(S_k)$ by \eqref{eq: L}.
	Hence condition (2) of \cref{lem: colimit product} is precisely the assertion of \cref{lem: span}
	for the standard Borel space $S_k$.

	For any standard Borel space $V$, the presheaf $\sP(V)$ is a Borel sheaf, hence the restriction maps give
	a bijection $\sP(V)(S)\cong\prod_{k\in K}\sP(V)(S_k)$, which is functorial in $V$.
	Thus by \eqref{eq: L} and \cref{lem: colimit product}, we have
	\begin{align*}
		\sL(X)(S)&=\colim_{(V,\alpha)}\sP(V)(S)\cong\colim_{(V,\alpha)}\Bigl(\prod_{k\in K}\sP(V)(S_k)\Bigr)
		\\
		&\cong\prod_{k\in K}\colim_{(V,\alpha)}\sP(V)(S_k)=\prod_{k\in K}\sL(X)(S_k),
	\end{align*}
	where the colimits are over $(V,\alpha)\in(\iota\downarrow X)$.
	By construction, this bijection is the map
	\[
		\sL(X)(S)\rightarrow\prod_{k\in K}\sL(X)(S_k),\qquad
		[\mu,(V,\alpha)]\mapsto([\mu|_{S_k},(V,\alpha)])_{k\in K}
	\]
	given by the restrictions to $S_k$.
	By \cref{rem: sheaf}, this proves that $\sL(X)$ is a Borel sheaf.
	The colimit in the Borel topos is the sheafification of the colimit in the category 
	of presheaves on $\SBorel$ (see \cite[Exp.~II, Th\'eor\`eme~4.1]{SGA4}),
	hence we have $\sL(X)=L(\iota\circ\sP)(X)$
	by \eqref{eq: LKE} and \cref{prop: L explicit},
	noting that $(\hat\iota\downarrow X)=(\iota\downarrow X)$
	if $X$ is a Borel sheaf.
\end{proof}

\begin{theorem}\label{thm: L monad}
	The monad $(\sL,\delta_{\sL},m_{\sL})$ of \cref{lem: monad} restricts to a monad on 
	the Borel topos, which we call the left Giry monad.
\end{theorem}

\begin{proof}
	By \cref{prop: L sheaf}, the presheaf $\sL(X)$ is a Borel sheaf for any Borel sheaf $X$.
	Since the Borel topos is a full subcategory of the category of presheaves on $\SBorel$,
	the functor $\sL$ and the natural transformations $\delta_\sL$ and $m_\sL$ restrict to 
	the Borel topos and satisfy the axioms of a monad by \cref{lem: monad}.
\end{proof}

The monad $\sL$ allows us to extend the notion of stochastic morphisms
given in \cref{def: SM} to Borel sheaves.

\begin{definition}\label{def: stochastic morphism}
	For Borel sheaves $X$ and $Y$, we define a \emph{left stochastic morphism} 
	\[
		p\colon X\rightarrow Y
	\]
	to be a morphism of Borel sheaves $p\colon X\rightarrow\sL(Y)$.
\end{definition}

Given left stochastic morphisms $p\colon X\rightarrow Y$ and
$q\colon Y\rightarrow Z$ between Borel sheaves, 
noting that we have morphisms $p\colon X\rightarrow\sL(Y)$
and $\sL(q)\colon \sL(Y)\rightarrow(\sL\circ\sL)(Z)$,
we define the composition
$q\circ p$ to be the left stochastic morphism given by
\[
	m_{\sL,Z}\circ\sL(q)\circ p\colon X\rightarrow\sL(Z).
\]
We let $\SBorel^\bssim_\sL$ be the category whose objects are Borel sheaves
and whose morphisms are left stochastic morphisms of \cref{def: stochastic morphism}.
Note that by definition, we have
\[
	\SBorel^\bssim_\sL(X,Y)=\SBorel^\bssim(X,\sL(Y))
\]
for any Borel sheaves $X$ and $Y$.
Then $\SBorel^\bssim_\sL$ is the Kleisli category of the monad $\sL$ (see \cite[VI. \S 5]{M98}),
which we call the \emph{left stochastic category of the Borel topos}.
For a Borel sheaf $Y$, we call an element of $\sL(Y)\coloneqq\sL(Y)(\bsone)$, 
that is, a left stochastic morphism $\bsone\rightarrow Y$, a \emph{left-probability measure} on $Y$.

A morphism of Borel sheaves $u\colon X\rightarrow Y$ gives the 
left stochastic morphism 
$\delta_{Y}\circ u\colon X\rightarrow\sL(Y)$,  which we call a deterministic morphism,
denoted again by $u$.
For standard Borel spaces $X$ and $Y$, by \cref{prop: L extends}, a left stochastic morphism
of Borel sheaves from $X$ to $Y$ is the same as a stochastic morphism in the sense of
\cref{def: SM}, and the composition coincides with the Chapman--Kolmogorov composition.
Hence $\SBorel^\bssim_\sL$ contains $\SBorel_\sP$ as a full subcategory.
We will often regard a section $\lambda\in\sL(X)(S)$ for a Borel sheaf $X$ over a standard Borel space $S$
as a left stochastic morphism $\lambda\colon S\rightarrow X$.
For a morphism of Borel sheaves $u\colon X\rightarrow Y$ viewed as a deterministic morphism,
the unit law of the monad $\sL$ and the functoriality of the left Kan extension
(see the proof of \cref{thm: Kan}) give
\begin{equation}\label{eq: composition det}
	u\circ\lambda=\sL(u)(\lambda)=[\mu,(V,u\circ\alpha)]\in\sL(Y)(S)
\end{equation}
for $\lambda=[\mu,(V,\alpha)]$.

The Borel topos with left stochastic morphisms forms a Markov category, as follows.

\begin{remark}\label{rem: Markov}
	For Borel sheaves $X$, $Y$ and sections $\lambda=[\mu,(V,\alpha)]\in\sL(X)(S)$ and $\lambda'=[\mu',(V',\alpha')]\in\sL(Y)(S)$ for $S\in\SBorel$, the product
	\[
		(\la,\la')\coloneqq[(\mu,\mu'),(V\times V',\alpha\times\alpha')]\in\sL(X\times Y)(S),
	\]
	represented by the product $(\mu,\mu')\colon S\rightarrow V\times V'$ of stochastic morphisms,
	is well-defined and is compatible with $\delta_\sL$ and $m_\sL$.
	Hence $\sL$ is an affine symmetric monoidal monad on 
	$\SBorel^\bssim$, and by \cite[Proposition 3.1, Corollary 3.2]{F20},
	the  category $\SBorel^\bssim_\sL$ is a Markov category with respect to the product of Borel sheaves,
	which contains $\SBorel_\sP$ as a full Markov subcategory.
\end{remark}

%
%
%
\section{The Right Giry Monad}\label{sec: right}
%
%
%

In this section, we extend the monad $\sP$ to the Borel topos, via the right Kan extension to
construct the right Giry monad $\sR$.  We then give a natural transformation $\theta$
from the left to the right Giry monad.

%
\subsection{The Monad Structure and the Kolmogorov Extension Theorem}
%

In this subsection,
we use the right Kan extension to construct the right Giry monad $\sR$
on the Borel topos $\SBorel^\bssim$ extending  the monad $\sP$ on $\SBorel$.
The construction is formal.
By composition with  $\iota\colon\SBorel\rightarrow\SBorel^\bssim$,
the multiplication $m$ and unit $\delta$ extend to
$\iota\circ\sP$, giving natural transformations
\begin{align*}
	(\id_\iota\odot\delta)&\colon \iota\rightarrow\iota\circ\sP,&
	(\id_\iota\odot m)&\colon\iota\circ \sP\circ\sP\rightarrow\iota\circ\sP.
\end{align*}

Since $\SBorel$ is an essentially small category and since $\SBorel^\bssim$
is complete (see \cite[Exp.~II, Th\'eor\`eme~4.1]{SGA4}) and is locally small, by \cref{thm: Kan},
the right Kan extension of $\iota\circ\sP$ along $\iota$ exists.

\begin{definition}
	We define the functor
	\[
		\sR\colon\SBorel^\bssim\rightarrow\SBorel^\bssim
	\]
	to be the right Kan extension $\sR\coloneqq R(\iota\circ\sP)$ of $\iota\circ\sP\colon\SBorel\rightarrow\SBorel^\bssim$
	along $\iota$
	with natural transformation $\varepsilon\colon \iota^*\sR\cong\iota\circ \sP$.
	By definition, for any functor $F\colon \SBorel^\bssim\rightarrow\SBorel^\bssim$,
	we have the equality
	\[
		\Nat(F,\sR)=\Nat(\iota^*F,\iota\circ\sP)
	\]
	induced by the map $v\mapsto \varepsilon\circ \iota^*v$.
\end{definition}

By \cref{cor: K}, since $\iota$ is fully faithful, we have 
\[
	\iota^*\sR=\sR\circ\iota\cong\iota\circ\sP.
\]
For $F=\id$, we have
\[
	\Nat(\id,\sR)=\Nat(\iota^*\id,\iota\circ\sP)=\Nat(\iota,\iota\circ\sP).
\]
Thus $(\id_\iota\odot\delta)\in \Nat(\iota,\iota\circ\sP)$ defines a natural transformation 
\[
	\delta_\sR\colon\id\rightarrow \sR,
\]
which gives the unit.
In addition,
for $F=\sR\circ \sR$, we have
\begin{align*}
	\Nat(\sR\circ \sR,\sR)&=\Nat(\iota^*(\sR\circ \sR),\iota\circ\sP)
	=\Nat(\sR\circ \sR\circ\iota,\iota\circ\sP)\\
	&=\Nat(\sR\circ\iota\circ\sP,\iota\circ\sP)=\Nat(\iota\circ\sP\circ\sP,\iota\circ\sP).
\end{align*}
Thus $(\id_\iota\odot m)\in \Nat(\iota\circ\sP\circ\sP,\iota\circ\sP)$ defines a multiplication
$m_\sR\in \Nat(\sR\circ \sR,\sR)$,
which is a natural transformation
\[
	m_\sR\colon \sR\circ \sR\rightarrow \sR.
\]
Here, the last two identifications are induced by the isomorphism $\varepsilon\colon\iota^*\sR\cong\iota\circ\sP$.
Explicitly, $m_\sR$ is the unique natural transformation such that 
\begin{equation}\label{eq: mR}
	\varepsilon_X\circ m_{\sR,X}=m_X\circ\varepsilon_{\sP(X)}\circ\sR(\varepsilon_X)
\end{equation}
for any $X\in\SBorel$.

\begin{theorem}
	The triple $(\sR,\delta_\sR,m_\sR)$ gives a monad on $\SBorel^\bssim$,
	which we call the right Giry monad.
\end{theorem}

\begin{proof}
	Our assertion follows from the fact that we have commutative diagrams
	\begin{align*}
	&\xymatrix@C=50pt{\iota\circ\sP  \ar[r]^-{\id_\iota\odot\id_\sP\odot\delta}\ar[d]_-{\id_\iota\odot\delta\odot\id_\sP} \ar[dr]^-{\id_\iota\odot\id_\sP}&\iota\circ\sP\circ \sP \ar[d]^-{\id_\iota\odot m}\\  
	\iota\circ\sP\circ \sP\ar[r]^-{\id_\iota\odot m} &\iota\circ\sP,
	 } &
	&\xymatrix@C=50pt{\iota\circ\sP\circ \sP\circ \sP  \ar[r]^-{\id_\iota\odot m\odot\id_\sP}\ar[d]_{\id_\iota\odot\id_\sP\odot m} &\iota\circ\sP\circ \sP\ar[d]^-{\id_\iota\odot m}\\  
	\iota\circ \sP\circ \sP\ar[r]^-{\id_\iota\odot m} &\iota\circ\sP,
	 } 
\end{align*}
which correspond to the commutative diagrams
	\begin{align*}
	&\xymatrix@C=40pt{\sR  \ar[r]^-{\id_{\sR}\odot\delta_\sR}\ar[d]_-{\delta_\sR\odot\id_{\sR}} \ar[dr]^-{\id_{\sR}}&\sR\circ \sR \ar[d]^-{m_\sR}\\  
	\sR\circ \sR\ar[r]^-{m_\sR} & \sR,
	 } &
	&\xymatrix@C=40pt{\sR\circ \sR\circ \sR  \ar[r]^-{m_\sR\odot\id_{\sR}}\ar[d]_{\id_{\sR}\odot m_\sR} & \sR\circ \sR\ar[d]^-{m_\sR}\\  
	\sR\circ \sR\ar[r]^-{m_\sR} & \sR,
	 } 
\end{align*}
proving our assertion.
Indeed, by \eqref{eq: R}, two natural transformations $\xi,\xi'\colon F\rightarrow\sR$ coincide if 
$\varepsilon_X\circ \xi_X=\varepsilon_X\circ \xi'_X$ for any $X\in\SBorel$,
and by the construction of $\delta_\sR$ and $m_\sR$, the isomorphism 
$\varepsilon\colon\iota^*\sR\cong\iota\circ\sP$ identifies $\delta_\sR$ and $m_\sR$ on $\SBorel$ 
with $\delta$ and $m$.
\end{proof}
For a Borel sheaf $Y$, we call an element of $\sR(Y)\coloneqq\sR(Y)(\bsone)$ 
a \emph{right-probability measure} on $Y$.

\begin{remark}
	Since $\sR$ defines a monad on the Borel topos $\SBorel^\bssim$, similarly to the case for $\sL$,
	we can define the associated Kleisli category
	$\SBorel^\bssim_\sR$ of the monad $\sR$ by taking the morphisms to be
	\[
		\SBorel^\bssim_\sR(X,Y)=\SBorel^\bssim(X,\sR(Y))
	\]
	for any Borel sheaves $X$ and $Y$.  However, unlike for the case of $\sL$ (see \cref{rem: Markov}),
	we do not currently know if $\SBorel^\bssim_\sR$ has a structure of a Markov category.
\end{remark}

Let $X$ be a standard Borel space and let $I$ be a set.
By \cref{lem: product}, the measurable space $X^I=\prod_{t\in I}X$ gives the product of $X$ in the Borel topos.
We next compare the Borel sheaf $\sR(X^I)$ with the space $\sP(X^I)$ of probability
measures on the measurable space $X^I$.
By \cref{prop: sheaf}, the measurable space $\sP(X^I)$ defines a Borel sheaf, whose sections over $S\in\SBorel$
are the stochastic morphisms from $S$ to $X^I$, that is,
\[
	\sP(X^I)(S)=\Meas(S,\sP(X^I))=\Meas_\sP(S,X^I).
\]
For $J\subset I$, we denote by $\pr_J\colon X^I\rightarrow X^J$ the projection.
The following is the Kolmogorov extension theorem with a parameter.

\begin{theorem}\label{thm: KES}
	Let $S$ be a measurable space, and let $X$ be a standard Borel space.
	For any set $I$, the projections induce an isomorphism
	\[
		\Meas_\sP(S,X^I)\cong\lim_{\text{$F\subset I$: finite}}\Meas_\sP(S,X^F),\qquad\pi\mapsto(\pr_F\circ\pi)_F.
	\]
	In particular, we have an isomorphism of Borel sheaves
	\[
		\sP(X^I)\cong\lim_{\text{$F\subset I$: finite}}\sP(X^F).
	\]
\end{theorem}

\begin{proof}
	We check that for any measurable space $S$, the map
	$\pi\mapsto(\pr_F\circ\pi)_F$
	is bijective.
	If $\pi$ and $\pi'$ have the same image, then for any $s\in S$, the measures $\pi(s)$ and $\pi'(s)$ coincide on the cylinder sets.
	Since the cylinder sets generate the $\sigma$-algebra of $X^I$ and are closed under finite intersections, we have $\pi(s)=\pi'(s)$.
	Hence the map is injective.
	For the surjectivity, let $(\pi_F)_F$ be a compatible family.
	For any $s\in S$, the classical Kolmogorov extension theorem (see \cite[Chapter~V]{P67} for countable $I$ and
	\cite[Theorem~6.16]{Kal02} for an arbitrary index set $I$) gives a unique $\pi(s)\in\sP(X^I)$
	such that $\pr_F(\pi(s))=\pi_F(s)$ for any finite $F\subset I$.
	The measurable sets $B\subset X^I$ such that $s\mapsto\pi(s)(B)$ is measurable form a Dynkin system
	containing the cylinder sets, hence all measurable sets.
	Thus $\pi\colon S\rightarrow X^I$ is a stochastic morphism, which maps to $(\pi_F)_F$.
	The second statement follows since we have isomorphisms
	$\sP(X^I)(S)\cong\Meas_\sP(S,X^I)$ and $\sP(X^F)(S)\cong\SBorel_\sP(S,X^F)$
	which are functorial for $S\in\SBorel$.
\end{proof}

For any finite $F\subset I$, the projection $\pr_F\colon X^I\rightarrow X^F$ is a morphism of Borel sheaves to a standard Borel space,
hence gives an index $(X^F,\pr_F)\in(X^I\downarrow\iota)$, and for $F\subset F'$, the projection $X^{F'}\rightarrow X^F$
is a morphism $(X^{F'},\pr_{F'})\rightarrow(X^F,\pr_F)$ in $(X^I\downarrow\iota)$.
Since $\sR(X^I)=\lim_{(W,\beta)\in(X^I\downarrow\iota)}\sP(W)$ by \cref{thm: Kan},
the limit projections at the indices $(X^F,\pr_F)$ give a morphism of Borel sheaves
$\sR(X^I)\rightarrow\lim_F\sP(X^F)$.

\begin{definition}\label{def: epsilon}
	We define the morphism of Borel sheaves
	\[
		\varepsilon_{X^I}\colon\sR(X^I)\rightarrow\sP(X^I)
	\]
	to be the composition of $\sR(X^I)\rightarrow\lim_F\sP(X^F)$ with the inverse of the isomorphism of \cref{thm: KES}.
	In other words, $\varepsilon_{X^I}$ maps a section $\rho=(\rho_{(W,\beta)})\in\sR(X^I)(S)$ to the unique stochastic morphism
	$\varepsilon_{X^I}(\rho)\colon S\rightarrow X^I$ such that
	\[
		\pr_F\circ\varepsilon_{X^I}(\rho)=\rho_{(X^F,\pr_F)}
	\]
	for any finite $F\subset I$.
\end{definition}

If $I$ is countable, then $X^I$ is a standard Borel space, and $\varepsilon_{X^I}$ coincides with the counit
$\varepsilon_{X^I}\colon\sR(X^I)\cong\sP(X^I)$ of \cref{cor: K}, since the latter is the limit projection at the
initial object $(X^I,\id_{X^I})$ of $(X^I\downarrow\iota)$.
A section of $\sR(X^I)$ assigns a law to every morphism of Borel sheaves from $X^I$ to a standard Borel space,
and $\varepsilon_{X^I}$ retains the laws of finitely many coordinates.
The morphism $\varepsilon_{X^I}$ is defined for any set $I$.
For index sets of small cardinality, we have the following.

\begin{theorem}\label{thm: Kolmogorov}
	Let $X$ be a nonempty standard Borel space, and let $I$ be a set such that $\abs{I}\leq\aleph_1$.
	Then
	\[
		\varepsilon_{X^I}\colon\sR(X^I)\rightarrow\sP(X^I)
	\]
	is an isomorphism of Borel sheaves.
\end{theorem}

The proof of \cref{thm: Kolmogorov} will be given in \cref{app: Kolmogorov proof}.

\begin{remark}\label{rem: CH}
	Since $\abs{[0,\infty)}=2^{\aleph_0}$, \cref{thm: Kolmogorov} applies to $I=[0,\infty)$ under the continuum hypothesis.
	Without the continuum hypothesis, we do not know whether $\varepsilon_{X^I}$ is an isomorphism for $I=[0,\infty)$.
	In \S\ref{sec: processes} and \S\ref{sec: path spaces}, we use only the morphism $\varepsilon_{X^I}$, and
	the results of these sections do not depend on \cref{thm: Kolmogorov}.
\end{remark}

%
\subsection{The Natural Transformation $\theta$}\label{subsec: theta}
%

In this subsection, we construct a natural transformation from the left Giry monad $\sL$
to the right Giry monad $\sR$ on $\SBorel^\bssim$.
Recall that $\varepsilon\in\Nat(\iota^*\sR,\iota\circ\sP)$ is the counit of the right Kan extension of $\iota\circ\sP$.
By \cref{cor: K}, for any $X\in\SBorel$, we have an isomorphism $\varepsilon_X\colon\sR(X)\cong\sP(X)$.

\begin{proposition}\label{prop: theta}
	There exists a unique natural transformation $\theta\colon\sL\rightarrow\sR$ such that
	\[
		\varepsilon_X\circ\theta_X=\eta_X^{-1}\colon\sL(X)\rightarrow\sP(X)
	\]
	for any $X\in\SBorel$. 
	Moreover, for any Borel sheaf $Y$ and $S\in\SBorel$, the map 
	\[
		\theta_Y\colon\sL(Y)(S)\rightarrow\sR(Y)(S)=\lim_{(W,\beta)\in(Y\downarrow\iota)}\sP(W)(S)
	\] 
	is given by
	\[
		\theta_Y([\mu,(V,\alpha)])=(\beta\circ \alpha\circ\mu)_{(W,\beta)\in(Y\downarrow\iota)},
	\]
	where $\beta\circ \alpha\colon V\rightarrow W$ is regarded as a morphism in $\SBorel$.
\end{proposition}

\begin{proof}
	Since the unit $\eta$ of the left Kan extension is an isomorphism by \cref{cor: K}, 
	we have $\eta^{-1}\in\Nat(\iota^*\sL,\iota\circ\sP)$.
	Since the universal property \eqref{eq: R} of the right Kan extension for $F=\sL$ shows that
	\[
		\Nat(\sL,\sR)=\Nat(\iota^*\sL,\iota\circ\sP),
	\]
	there exists a unique $\theta\in\Nat(\sL,\sR)$ such that
	$\varepsilon\circ\iota^*\theta=\eta^{-1}$, which is the first assertion.

	For the explicit formula, let $[\mu,(V,\alpha)]\in\sL(Y)(S)$
	for $\mu\in\sP(V)(S)$ and $(V,\alpha)\in(\iota\downarrow Y)$. 
	Since 
	\[
		\sL(\alpha)(\eta_V(\mu))=\sL(\alpha)([\mu,(V,\id_V)])=[\mu,(V,\alpha)],
	\] 
	from the fact that $\theta$ is a natural transformation, we have
	\[
		\theta_Y([\mu,(V,\alpha)])=
		\theta_Y(\sL(\alpha)(\eta_V(\mu)))=
		\sR(\alpha)(\theta_V(\eta_V(\mu)))=\sR(\alpha)(\varepsilon_V^{-1}(\mu)).
	\]
		By the proof of \cref{thm: Kan}, the component of $\sR(\alpha)(\varepsilon_V^{-1}(\mu))$ at $(W,\beta)\in(Y\downarrow\iota)$ 
	is the component of $\varepsilon_V^{-1}(\mu)$ at $(W,\beta\circ \alpha)\in(V\downarrow\iota)$.
	Since $(V,\id_V)$ is an initial object of $(V\downarrow\iota)$ and $\varepsilon_V$ is the limit projection at 
	$(V,\id_V)$, the component of $\varepsilon_V^{-1}(\mu)$ at $(W,\beta')$ is $\beta'\circ\mu$.
	Hence the component of $\theta_Y([\mu,(V,\alpha)])$ at $(W,\beta)$ is $(\beta\circ \alpha\circ\mu)$ as desired.
\end{proof}

\begin{theorem}\label{thm: theta}
	The natural transformation $\theta\colon\sL\rightarrow\sR$ is a morphism of monads, 
	that is, the diagrams
	\begin{align*}
		&\xymatrix{
			& \id\ar[dl]_-{\delta_\sL}\ar[dr]^-{\delta_\sR} &\\
			\sL\ar[rr]^-{\theta} && \sR,
		}&
		\xymatrix{
			\sL\circ\sL \ar[r]^-{\theta\odot\theta}\ar[d]_-{m_\sL} & \sR\circ\sR\ar[d]^-{m_\sR}\\
			\sL\ar[r]^-{\theta} &\sR
		}
	\end{align*}
	are commutative.
\end{theorem}

\begin{proof}
	In this proof, we will write $\delta_X,\delta_{\sL,X}, \delta_{\sR,X}$
	for the sections  on a Borel sheaf $X$ of the units $\delta$, $\delta_\sL$, $\delta_\sR$
	of the Giry monad, the left Giry monad and the right Giry monad,
	and similarly for the multiplication.
	By \eqref{eq: R}, two natural transformations $\xi,\xi'\colon F\rightarrow\sR$ coincide if 
	$\varepsilon_X\circ \xi_X=\varepsilon_X\circ \xi'_X$ for any $X\in\SBorel$. 
	For the compatibility of the unit, the definition of $\delta_\sR$ and \cref{prop: L extends} give
	\[
		\eta_X\circ\varepsilon_X\circ\delta_{\sR,X}=\eta_X\circ\delta_X=\delta_{\sL,X}.
	\]
	By \cref{cor: K}, the morphisms $\varepsilon_X$ and $\eta_X$ are isomorphisms, 
	hence by \cref{prop: theta}, we have
	\[
		\delta_{\sR,X}=\varepsilon_X^{-1}\circ\eta_X^{-1}\circ\delta_{\sL,X}
		=\varepsilon_X^{-1}\circ\varepsilon_X\circ\theta_X\circ\delta_{\sL,X}=
		\theta_X\circ\delta_{\sL,X}.
	\]
	This proves the commutativity of the first diagram.
	
	For the multiplication, let 
	\begin{align*}
		\eta_X\odot\eta_X&\coloneqq\sL(\eta_X)\circ\eta_{\sP(X)}\colon\sP(\sP(X))\rightarrow\sL(\sL(X)),\\
		\varepsilon_X\odot\varepsilon_X&\coloneqq\varepsilon_{\sP(X)}\circ\sR(\varepsilon_X)\colon\sR(\sR(X))\rightarrow\sP(\sP(X)),
	\end{align*}
	which are isomorphisms by \cref{cor: K}.
	By \cref{prop: L extends} and \eqref{eq: mR}, we have
	\begin{align*}
		\eta_X\circ m_X&=m_{\sL,X}\circ(\eta_X\odot\eta_X),&
		\varepsilon_X\circ m_{\sR,X}&=m_X\circ(\varepsilon_X\odot\varepsilon_X).
	\end{align*}
	We first show that
	\[
		(\theta\odot\theta)_X=(\varepsilon_X\odot\varepsilon_X)^{-1}\circ(\eta_X\odot\eta_X)^{-1}.
	\]
	Note that $(\theta\odot\theta)_X=\sR(\theta_X)\circ\theta_{\sL(X)}$.
		Applying the natural transformation $\theta$ to the morphism 
		$\eta_X\colon\sP(X)\rightarrow\sL(X)$ of Borel sheaves, 
		we have a commutative diagram
		\[
		\xymatrix@C=40pt{
			\sP(\sP(X))\ar[r]^-{\eta_{\sP(X)}} & \sL(\sP(X))\ar[r]^-{\sL(\eta_X)}\ar[d]_-{\theta_{\sP(X)}} 
			& \sL(\sL(X))\ar[d]^-{\theta_{\sL(X)}} & \\
			& \sR(\sP(X))\ar[r]^-{\sR(\eta_X)} & \sR(\sL(X))\ar[r]^-{\sR(\theta_X)} & \sR(\sR(X)).
		}
	\]
	Since $\theta_X\circ\eta_X=\varepsilon_X^{-1}$ and $\theta_{\sP(X)}\circ\eta_{\sP(X)}=\varepsilon_{\sP(X)}^{-1}$
	by \cref{prop: theta}, we have
	\begin{align*}
		(\theta\odot\theta)_X\circ(\eta_X\odot\eta_X)
		&=\sR(\theta_X)\circ\theta_{\sL(X)}\circ\sL(\eta_X)\circ\eta_{\sP(X)}
		=\sR(\theta_X)\circ\sR(\eta_X)\circ\theta_{\sP(X)}\circ\eta_{\sP(X)}\\
		&=\sR(\varepsilon_X^{-1})\circ\varepsilon_{\sP(X)}^{-1}
		=(\varepsilon_X\odot\varepsilon_X)^{-1}
	\end{align*}
	as desired. Hence
	\begin{align*}
		m_{\sR,X}\circ(\theta\odot\theta)_X
		&=(\varepsilon_X^{-1}\circ m_X\circ(\varepsilon_X\odot\varepsilon_X))
		\circ((\varepsilon_X\odot\varepsilon_X)^{-1}\circ(\eta_X\odot\eta_X)^{-1})\\
		&=\varepsilon_X^{-1}\circ m_X\circ(\eta_X\odot\eta_X)^{-1}
		=\varepsilon_X^{-1}\circ\eta_X^{-1}\circ m_{\sL,X}
		=\theta_X\circ m_{\sL,X}.
	\end{align*}
	This proves the commutativity of the second diagram as desired.
\end{proof}

%
\subsection{The Continuous Time Stochastic Process}\label{subsec: SP}
%

In this subsection, we give our definition of a continuous time stochastic process.

\begin{definition}
	Let $S$ be a measurable space.  For a standard Borel space $X$ and
	$I=[0,\infty)$, we call any left stochastic morphism
	\[
		\lambda\colon S\rightarrow X^I
	\]
	a \emph{continuous time stochastic process}, or simply a \emph{stochastic process} on $X$.
\end{definition}

This is a parameterized version of \cref{def: SP} in \S\ref{sec: intro}.
The composition of $\theta_{X^I}$ with the morphism $\varepsilon_{X^I}$ of \cref{def: epsilon} gives a morphism of Borel sheaves
\[
	\theta\colon\sL(X^I)\xrightarrow{\theta_{X^I}}\sR(X^I)\xrightarrow{\varepsilon_{X^I}}\sP(X^I),
\]
which we again denote by $\theta$.
We use this morphism to define the law of a stochastic process.

\begin{definition}
	For any stochastic process $\la\colon S\rightarrow X^I$, 
	we define the \emph{law of $\la$} to be
	the quasi-measurable map
	\[
		\theta(\la)\colon S\rightarrow\sP(X^I)
	\]
	obtained as the composition of morphisms of Borel sheaves 
	$\la\colon S\rightarrow\sL(X^I)$ with $\theta\colon\sL(X^I)\rightarrow\sP(X^I)$.
	In particular, if $S$ is a standard Borel space, 
	then the law of $\la$ gives a stochastic morphism 
	\[
		\theta(\la)\colon S\rightarrow X^I.
	\]
\end{definition}

If $S$ is a standard Borel space, then a continuous time stochastic process 
 $\la\colon S\rightarrow X^I$
 corresponds to a section $\la=[\mu,(V,\alpha)]\in\sL(X^I)(S)$.
Then the triple $((V,\mu),\alpha)$ is a random variable
on $X^I$ parameterized by $S$
in the sense of \cref{def: RV} (see \cref{rem: RV0}), where $V$ is a standard Borel space,
$\mu\colon S\rightarrow V$ is a stochastic
morphism, and $\alpha\colon V\rightarrow X^I$ is a measurable map.
In particular, if $S=\bsone$, then $\mu$ simply gives a probability measure on $V$,
and $\alpha$ is a measurable map on the probability space $(V,\mu)$,
hence is a random variable with values in $X^I$ in the traditional sense.

The morphism $\theta$ can be written explicitly as follows.

\begin{lemma}\label{lem: theta P}
	For any $S\in\SBorel$ and $[\mu,(V,\alpha)]\in\sL(X^I)(S)$, we have
	\[
		\theta_S([\mu,(V,\alpha)])=\alpha\circ\mu,
	\]
	where $\alpha\colon V\rightarrow X^I$ is the measurable map corresponding to $\alpha\in X^I(V)=\Meas(V,X^I)$,
	and $\alpha\circ\mu\colon S\rightarrow X^I$ is the composition with the stochastic morphism $\mu\colon S\rightarrow V$.
\end{lemma}

\begin{proof}
	By \cref{prop: theta}, for any finite $F\subset I$, the component of $\theta_{X^I}([\mu,(V,\alpha)])$ at the index
	$(X^F,\pr_F)\in(X^I\downarrow\iota)$ is $(\pr_F\circ \alpha)\circ\mu=\pr_F\circ(\alpha\circ\mu)$.
	Hence our assertion follows from the characterization of $\varepsilon_{X^I}$ in \cref{def: epsilon}.
\end{proof}

The morphism $\theta$ is not surjective, even on sections over $\bsone$.
For example, for $X=\{0,1\}$, the product of the uniform measures on $X^I$ 
is not the law of any stochastic process $\la=[\mu,(V,\alpha)]$, 
since the coordinates $\pr_t\circ\alpha$ for $t\in I$ would give uncountably many 
functions at mutual distance $1/\sqrt2$ in the separable space $L^2(V,\mu)$.
Moreover, $\theta$ is not injective.
For example, again for $X=\{0,1\}$, the path which is $0$ except at a single time 
chosen uniformly in $[0,1]$, where it is $1$, defines a stochastic process 
with the same law as the zero path.
The two processes are different by \cref{lem: span}, 
since a span would give a point at which the zero path coincides with a nonzero path.

%
%
%
\section{Stochastic Processes}\label{sec: processes}
%
%
%

In this section, we will use the framework of \S \ref{sec: left} and \S \ref{sec: right}
to construct a measurable process from an observed law which is right-continuous.
Let $I\coloneqq[0,\infty)$, which we view as a Polish space
with respect to the Euclidean metric.

%
\subsection{Observed Laws and Right-Continuity}\label{subsec: 5-1}
%

In this subsection, we give the definition of an observed law on a standard Borel space, and right-continuity.

\begin{definition}
	Let $S$ be a measurable space and $X$ a standard Borel space.
	We define an \emph{observed law on $X$ for time $I=[0,\infty)$}, or simply an observed law on $X$, 
	to be a stochastic morphism
	\[
		\pi\colon S\rightarrow X^I\coloneqq\prod_{t\in I} X.
	\]
\end{definition}

Note that the above definition is a parameterized version of \cref{def: OL} in \S\ref{sec: intro}.
We next introduce the notion of right-continuity of an observed law.
In what follows, we fix a Polish topology on $X$ whose Borel sets form the given $\sigma$-algebra of $X$. Then $\sP(X)$ with the weak topology is a Polish space \cite[Ch.\ II, Thms 6.2 and 6.5]{P67},
where $\mu_n\to\mu$ if and only if $\int g\,d\mu_n\to\int g\,d\mu$ for every bounded continuous function
$g\colon X\to\mathbb R$, and its Borel $\sigma$-algebra coincides with the 
$\sigma$-algebra of $\sP(X)$ considered in
\S\ref{sec: Borel topos} (see \cite[Theorem 17.24]{Kec95}).
 
Fix an observed law $\pi\colon S\rightarrow X^I$ on $X$.
For any $t\in I$, we let $\pi_t\coloneqq\pr_t\circ\pi\colon S\rightarrow X$ be the component of $\pi$ at $t$.
For $h\geq 0$, we define the difference $\Delta_h\pi_t\colon S\rightarrow X\times X$ by 
\[
 	\Delta_h\pi_t\coloneqq(\pr_{t+h},\pr_{t})\circ\pi,
 \]
 where $(\pr_{t+h},\pr_{t})\colon X^I\rightarrow X\times X$ is the projection to the $t+h$ and 
 $t$ components.
 In particular, for $h=0$, we have 
 \[
 	\Delta_0\pi_t=(\pr_t,\pr_t)\circ\pi=(\id_X,\id_X)\circ\pr_t\circ \pi=\Delta\circ\pi_t, 
\]
where $\Delta\colon X\rightarrow X\times X$ is the diagonal.
Note that for any $s\in S$, the push-forward $\Delta_h\pi_t(s)$ and $\Delta_0\pi_t(s)$
give probability measures in $\sP(X\times X)$.
 
 \begin{definition}
 	We say that the observed law $\pi$ is \emph{right-continuous}, 
	if for any $s\in S$ and $t\in I$,  we have
	\[
		\lim_{h\downarrow 0}\Delta_h\pi_t(s) =\Delta_0\pi_t(s)
	\]
	for the weak topology on $\sP(X\times X)$.
 \end{definition}
 
We denote by $[I,X]$ the Borel 
sheaf of measurable paths given in \cref{lem: MP}.
As seen in \eqref{eq: inclusion}, 
we have a natural morphism $i\colon [I,X]\rightarrow X^I$ of Borel sheaves 
mapping any measurable path to a path from $I$ to $X$.
For a countable $D$, we have $[D,X]=X^D$.
For the projection $\pr_D\colon X^I\rightarrow X^D$,
we let $\pi_D\coloneqq\pr_D\circ\pi\colon S\rightarrow X^D$.

A typical example of an observed law is given by a semi-group.
We view $I\coloneqq[0,\infty)$ as a commutative monoid with respect to addition,
where $0$ is the unit element.  For any standard Borel space $X$, we let
\[
	\End_\sP(X)\coloneqq\SBorel_\sP(X,X)=\SBorel(X,\sP(X)),
\]
which we again view as a monoid with respect to compositions of endomorphisms.
Note that the identity morphism $\id_X$ gives the identity element of $\End_\sP(X)$.

\begin{definition}
	For a standard Borel space $X$,
	we define a \emph{semi-group on $X$} to be a homomorphism of monoids
	\[
		P\colon I\rightarrow\End_\sP(X).
	\]
	In other words, $P$ satisfies $P(0)=\id_X$ and $P(t+h)=P(t)\circ P(h)$ for any $t,h\geq0$.
\end{definition}

 Given a stochastic morphism $\mu\colon S\rightarrow X$ and 
 a semi-group $P$ on $X$, we define a joint law $\pi\colon S\rightarrow X^I\coloneqq\prod_{t\in I} X$
 generated by $P$ as follows.  Let $F\subset I$ be a finite subset, and denote $F=\{t_1,t_2,\ldots,t_n\}$ with $t_1<t_2<\cdots<t_n$.
 We first define a joint law 
 \[
 	\pi_F\colon S\rightarrow X^F\coloneqq\prod_{t\in F} X
\] 
inductively as follows.
We let $F_k\coloneqq\{t_1,\ldots,t_k\}$ for $1\leq k\leq n$, we let $\pi_{F_1}\coloneqq P(t_1)\circ\mu\colon S\rightarrow X$, and we define 
\[
	\pi_{F_{k+1}}\coloneqq(\id_{X^{k-1}}\times (\id_X, P(t_{k+1}-t_k)))\circ\pi_{F_k}
\]
for $1\leq k <n$. This defines $\pi_F=\pi_{F_n}$.  By the semi-group property of $P$, the joint laws are consistent, in other words, 
we have $\pi_F=\pr_{F}\circ\pi_{F'}$ for any inclusion $F\subset F'$ of finite sets, where $\pr_F$ denotes the projection to $X^F$.
Then by the Kolmogorov extension theorem (\cref{thm: KES}),
this gives a unique observed law
\begin{equation}\label{eq: observed law}
	\pi\colon S\rightarrow X^I
\end{equation}
such that $\pi_F= \pr_F\circ \pi$ for any finite $F\subset I$.
Note by construction, we see that 
\[
	\Delta_h\pi_t=(P(h),\id_X)\circ P(t)\circ\mu.
\]
Then $\pi$ is right-continuous if and only if for any $s\in S$ and $t\in I$, we have
\[
	\lim_{h\downarrow 0}((P(h),\id_X)\circ P(t)\circ\mu)(s)=(\Delta\circ P(t)\circ \mu)(s)
\]
in $\sP(X\times X)$.

%
\subsection{Factorization Through Measurable Paths}\label{subsec: 5-2}
%

In \cref{prop: modification}, we show that a right-continuous observed law has a conditional law, 
given the coordinates in a countable dense subset, 
which is deterministic and factors through the sheaf of measurable paths.
This is our interpretation of the classical construction of a measurable modification due to Doob.

We use the following notation, following \cite[\S 2.1]{BKu26}.
Let $\pi\colon S\rightarrow X^I$ be an observed law on $X$, and let $D\subset I$.
Note that $X^I=X^{I\setminus D}\times X^D$.
If a conditional law $\pi(X^{I\setminus D}\mid X^D)\colon S\times X^D\rightarrow X^{I\setminus D}$
of $X^{I\setminus D}$ given $X^D$ for $\pi$ in the sense of \cref{def: CL} exists, then we let
\[
	\pi(X^I\mid X^D)\coloneqq\bigl(\pi(X^{I\setminus D}\mid X^D),\pr_{X^D}\bigr)
	\colon S\times X^D\rightarrow X^{I\setminus D}\times X^D=X^I,
\]
which copies the coordinates in $D$.
With this notation, the diagram \eqref{eq: conditional} reads
\begin{equation}\label{eq: conditional I}
	\pi=\pi(X^I\mid X^D)\circ(\id_S,\pi_D).
\end{equation}
As in \cite{BKu26}, equalities between conditional laws are understood in the 
almost everywhere sense, that is, for $\pi_D(s)$-almost every $\bsx\in X^D$ for any $s\in S$.

\begin{proposition}\label{prop: modification}
	Let $\pi\colon S\rightarrow X^I$ be a right-continuous observed law on $X$.
	Then for any countable dense $D\subset I$, there exists a conditional law
	\[
		\pi(X^I \mid X^D)\colon S\times X^D\rightarrow X^I
	\]
	of $X^I$ given $X^D$ for $\pi$ which is deterministic,
	given by a measurable map.
	Moreover, this law factors through the sheaf of measurable paths $[I,X]$.
	In other words, there exists a morphism of Borel sheaves
	\[	
		\pr^\pi_D\colon S\times [D,X]\rightarrow [I,X]
	\]
	such that $\pi(X^I \mid X^D)=i\circ \pr^\pi_D$.  
\end{proposition}

The existence of a conditional law does not automatically follow from \cref{thm: CL}
since $X^I$ is not in general a standard Borel space.
For the same reason, such a conditional law is not unique, 
even up to equality almost everywhere.
We give a proof of \cref{prop: modification} at the end of this subsection.
We first fix a complete metric $d_X\colon X\times X\rightarrow\R$ on $X$ which gives the Polish topology of $X$.  Such a metric exists by definition 
of a Polish space. By replacing $d_X(x,y)$ by $\min\{d_X(x,y),1\}$ for any $x,y\in X$, we may assume that
$d_X\leq 1$, so that $d_X$ is a bounded measurable function on $X\times X$.

Let $\pi\colon S\rightarrow X^I$ be an observed law on $X$.
For $t,u\in I$, we define the map $d_\pi(t,u)\colon S\rightarrow [0,1]$
expressing the expectation with respect to $\pi$ of the distance between the 
$t$ and $u$-component
\begin{align*}
	d_\pi(t,u)(s)&\coloneqq\int_{X\times X} d_X(x,y)((\pr_t,\pr_u)\circ\pi)(s)(dx,dy)\\
	&=\int_{X^I} d_X(\pr_t(\bsx),\pr_u(\bsx))\pi(s)(d\bsx).
\end{align*}
 The map $d_X$ on $X\times X$ is by definition a bounded continuous function,
hence in particular is a bounded measurable function.
The composition $(\pr_t,\pr_u)\circ\pi\colon S\rightarrow X\times X$ is a stochastic morphism,
hence the induced map $S\rightarrow\sP(X\times X)$ is a measurable map.
Thus the map 
\[
	d_\pi(t,u)\colon S\rightarrow[0,1]
\]
given by $s\mapsto \int_{X\times X}d_X(x,y)((\pr_t,\pr_u)\circ\pi)(s)(dx,dy)$ is also a measurable
map by definition of the $\sigma$-algebra structure on $\sP(X\times X)$.
The map $d_\pi$ is symmetric since $d_X$ is symmetric.  Moreover,
for any $s\in S$ and $t,u,v\in I$, we have
\begin{equation}\label{eq: triangle}
		d_\pi(t,v)(s)\leq	d_\pi(t,u)(s)+d_\pi(u,v)(s),
\end{equation}
since
\[
	d_X(\pr_t(\bsx),\pr_v(\bsx))\leq d_X(\pr_t(\bsx),\pr_u(\bsx))+d_X(\pr_u(\bsx),\pr_v(\bsx))
\]
for any $\bsx\in X^I$.

By definition, $d_\pi(t+h,t)(s)=\int_{X\times X} d_X(x,y)\Delta_h\pi_t(s)(dx,dy)$.
  \begin{lemma}\label{lem: PD}
 	If $\pi$ is right-continuous, then for any $s\in S$ and $t\in I$, we have
		\[
			\lim_{h\downarrow 0}d_\pi(t+h,t)(s)=0.
		\]
		Furthermore, for a fixed $(s,u)\in S\times I$, the function
		$t\mapsto d_\pi(t,u)(s)$ is right-continuous on $I$,
		and for a fixed $u\in I$, the function $(s,t)\mapsto d_\pi(t,u)(s)$ 
		is measurable on $S\times I$.
 \end{lemma}
 
 \begin{proof}
	Since $\pi$ is right-continuous, we have $\Delta_h\pi_t(s)\rightarrow\Delta_0\pi_t(s)$ 
	in $\sP(X\times X)$ as $h\downarrow 0$. Noting that $\Delta_0\pi_t(s)=(\Delta\circ\pi_t)(s)$, we see that
	\begin{align*}
		\lim_{h\downarrow 0}d_\pi(t+h,t)(s)&=\lim_{h\downarrow 0}\int_{X\times X}d_X(x,y)\Delta_h\pi_t(s)(dx,dy)
		=\int_{X\times X}d_X(x,y)(\Delta\circ\pi_t)(s)(dx,dy)\\
		&=\int_{X^I}d_X(\pr_t(\bsx),\pr_t(\bsx))\pi(s)(d\bsx)=0.
	\end{align*}
	For a fixed $(s,u)\in S\times I$,
	the right-continuity of $t\mapsto d_\pi(t,u)(s)$ follows from the triangle inequality \eqref{eq: triangle}, which implies that
	\[
		\abs{d_\pi(t+h,u)(s)-d_\pi(t,u)(s)}\leq d_\pi(t+h,t)(s).
	\]
	For the measurability of the map $(s,t)\mapsto d_\pi(t,u)(s)$,
	we discretize $I$ by considering for any integer $N\geq 1$ the map $b_N\colon I\rightarrow I$ given by
	$b_N(t)\coloneqq\lceil Nt\rceil/N$, where $\lceil Nt\rceil$ is the smallest integer $\geq Nt$.
	Then $t\leq b_N(t)$ and $b_N(t)\rightarrow t$ as $N\rightarrow\infty$.
	The function $b_N$ satisfies $b_N(0)=0$ and
	equals $b_N(t)=k/N$ on each interval $((k-1)/N, k/N]$ for integers $k\geq 1$.
	The set $\{0\}\subset I$ and the intervals give a countable partition 
	\[
		I=\{0\}\amalg\coprod_{k\geq 1}((k-1)/N,k/N]
	\] 
	of $I$.
	Since $b_N$ is constant on the intervals $((k-1)/N, k/N]$,
	by the measurability of $s\mapsto d_\pi(t,u)(s)$ shown above, the map $(s,t)\mapsto d_\pi(b_N(t), u)(s)$ is measurable on 
	each $S\times ((k-1)/N, k/N]$, hence is measurable on $S\times I$.
	By right-continuity of the function $t\mapsto d_\pi(t,u)(s)$, we see that
	\[
		d_\pi(t,u)(s)=\lim_{N\rightarrow\infty} d_\pi(b_N(t), u)(s),
	\]
	which is again measurable on $S\times I$ since it is a point-wise limit of measurable functions. 
\end{proof}

The first assertion of \cref{lem: PD} has the following converse.

\begin{lemma}\label{lem: RC}
	An observed law $\pi\colon S\rightarrow X^I$ is right-continuous if and only if
	\[
		\lim_{h\downarrow0}d_\pi(t+h,t)(s)=0
	\]
	for any $s\in S$ and $t\in I$.
\end{lemma}

\begin{proof}
	One direction is \cref{lem: PD}.  For the converse,
	let $f\colon X\times X\rightarrow\R$ be a bounded function 
	which is Lipschitz for the metric $d_{X\times X}((x,y),(x',y'))\coloneqq d_X(x,x')+d_X(y,y')$ on $X\times X$ with
	Lipschitz constant $C>0$.
	Then by definition
	$\abs{f(x,y)-f(x',y)}\leq C\,d_X(x,x')$, and
	\begin{align*}
		\AAbs{\int f\,d(\Delta_h\pi_t(s))-\int f\,&d(\Delta_0\pi_t(s))}\\
		&\leq\int_{X^I}\Abs{f(\pr_{t+h}(\bsx),\pr_t(\bsx))-f(\pr_t(\bsx),\pr_t(\bsx))}\,\pi(s)(d\bsx)\\
		&\leq C\,d_\pi(t+h,t)(s),
	\end{align*}
	which converges to $0$ as $h\downarrow0$.
	Since weak convergence in $\sP(X\times X)$ may be tested on 
	bounded Lipschitz functions \cite[Theorem~11.3.3]{Dud02},
	we have $\Delta_h\pi_t(s)\rightarrow\Delta_0\pi_t(s)$.
\end{proof}
 
We fix a countable and dense subset $D\subset I$, and a bijection $a\colon\bbN\rightarrow D$,
and we denote $a_k\coloneqq a(k)$ for any $k\in\bbN$.
For a sample $\bsx\in X^D$, we wish to recover the value of the path 
at an arbitrary $t\in I$ as the limit of the values $\bsx_r$ for times $r\in D$.
For $N\geq 1$, we first construct a measurable map $r_N\colon S\times I\to D$ which assigns to $(s,t)$ a time $r_N(s,t)\ge t$ in $D$ at which the coordinate is close in expectation to the coordinate at $t$, with the bound $4^{-N}$ for all $(s,t)$.

 \begin{lemma}\label{lem: selection}
 	Let $\pi\colon S\rightarrow X^I$ be a right-continuous observed law on $X$.
	For any $N\geq1$, there exists a measurable map
	\[
		r_N\colon S\times I\rightarrow D
	\]
	such that 
	\begin{align*}
		t\leq r_N(s,t)&<t+1/N, & d_\pi(t,r_N(s,t))(s)&<4^{-N}
	\end{align*}
	for any $(s,t)\in S\times I$.
 \end{lemma}
 
 \begin{proof}
 	Fix $N\geq 1$ and consider $(s,t)\in S\times I$.
	By \cref{lem: PD}, we have $\lim_{h\downarrow 0}d_\pi(t,t+h)(s)=0$,
	hence there exists $h_0>0$ such that $d_\pi(t,t+h)(s)<4^{-N}$ for $0\leq h<h_0$.
	Since $D$ is dense in $I$,
	there exists an integer $k\geq 0$ such that 
	$t\leq a_k<t+1/N$ and $d_\pi(t,a_k)(s)<4^{-N}$.
	We take $k_N(s,t)$ to be the smallest such integer, and we let $r_N(s,t)\coloneqq a_{k_N(s,t)}$.
	For any $k\geq 0$, the set
	\[
		A_k\coloneqq\{(s,t)\in S\times I \mid t\leq a_k<t+1/N, d_\pi(t,a_k)(s)<4^{-N} \}
	\]
	is a measurable subset of $S\times I$, since by \cref{lem: PD},
	the map $(s,t)\mapsto d_\pi(t,a_k)(s)$ is a measurable map.
	Hence $B_k\coloneqq \{(s,t)\in S\times I \mid k_N(s,t)=k\}=A_k\setminus(A_0\cup\cdots\cup A_{k-1})$
	is a measurable subset of $S\times I$.  
	Since $S\times I=\amalg_{k\geq 0}B_k$ and
	the map $r_N$ is the constant map $\equiv a_k$ on $B_k$,
	we see that $r_N$ is a measurable map on $S\times I$.
 \end{proof}
  
We now prove \cref{prop: modification}.
 
\begin{proof}[Proof of \cref{prop: modification}]
	Since $[D,X]=X^D$, the product $S\times [D,X]$ is the Borel sheaf
	associated to the measurable space $S\times X^D$.
	We proceed to construct a measurable map $g\colon S\times X^D\times I\rightarrow X$.
	Such a map gives a morphism $\pr^\pi_D\colon S\times [D,X]\rightarrow[I,X]$
	of Borel sheaves, mapping any section $\beta\in\Meas(T,S\times X^D)$ 
	for $T\in\SBorel$ to $g\circ(\beta\times\id_I)\in\Meas(T\times I,X)$.
	For $N\geq1$, let $r_N\colon S\times I\rightarrow D$  be the maps of \cref{lem: selection}, and let
	\[
		g_N\colon S\times X^D\times I\rightarrow X,\qquad g_N(s,\bsx,t)\coloneqq\bsx_{r_N(s,t)},
	\]
	the value of the path $\bsx$ at the time $r_N(s,t)$.
	Then $g_N$ is measurable, since it is the composition of the measurable map $(s,\bsx,t)\mapsto(r_N(s,t),\bsx)$
	with the evaluation $D\times X^D\rightarrow X$, $(r,\bsx)\mapsto\bsx_r$, which is measurable since $D$ is countable.
	Let $A\subset S\times X^D\times I$ be the set of $(s,\bsx,t)$ 
	such that the sequence $(g_N(s,\bsx,t))_{N\geq1}$ converges in $X$.
	Since $d_X$ is complete, $A$ corresponds to the set 
	such that $(g_N(s,\bsx,t))_{N\geq1}$ is a Cauchy sequence, hence we see that
	\[
		A=\bigcap_{m\geq1}\bigcup_{M\geq1}\bigcap_{N,N'\geq M}\bigl\{(s,\bsx,t)\bigm| d_X(g_N(s,\bsx,t),g_{N'}(s,\bsx,t))<1/m\bigr\},
	\]
	which is measurable.
	We fix a point $x_0\in X$, and we let
	\[
		g(s,\bsx,t)\coloneqq
		\begin{cases}
			\displaystyle\lim_{N\rightarrow\infty}\bsx_{r_N(s,t)}& (s,\bsx,t)\in A,\\ 		
			x_0&\text{otherwise.}
		\end{cases}
	\]
	Then $g\colon S\times X^D\times I\rightarrow X$ is a measurable map, 
	being a pointwise limit of measurable maps on the measurable set $A$ 
	and constant on its complement.
	The map $g$ defines a morphism of Borel sheaves
	\[
		\pr_D^\pi\colon S\times[D,X]\rightarrow[I,X],
	\]
	and by construction, $i\circ\pr_D^\pi\colon S\times X^D\rightarrow X^I$
	is the measurable map $(s,\bsx)\mapsto(g(s,\bsx,t))_{t\in I}$.
	For $(s,t)\in S\times I$, we have $g_N(s,\pr_D(\bsx),t)=\pr_{r_N(s,t)}(\bsx)$ for $\bsx\in X^I$.
	Since $d_\pi(t,r_N(s,t))(s)<4^{-N}$ by \cref{lem: selection}, Markov's inequality gives
	\[
		\pi(s)\bigl(\{\bsx\in X^I\mid d_X(\pr_{r_N(s,t)}(\bsx),\pr_t(\bsx))
		\geq2^{-N}\}\bigr)\leq2^N\,d_\pi(t,r_N(s,t))(s)<2^{-N}.
	\]
	Since $\sum_N2^{-N}<\infty$, the Borel--Cantelli lemma shows that for 
	$\pi(s)$-almost every $\bsx\in X^I$, 
	we have $d_X(\pr_{r_N(s,t)}(\bsx),\pr_t(\bsx))<2^{-N}$ for all sufficiently large $N$, 
	hence $\pr_{r_N(s,t)}(\bsx)\rightarrow\pr_t(\bsx)$.
	For such $\bsx$, we have $(s,\pr_D(\bsx),t)\in A$ and
	\begin{equation}\label{eq: version}
		g(s,\pr_D(\bsx),t)=\pr_t(\bsx).
	\end{equation}
	
	We now prove that $i\circ\pr_D^\pi$ is a conditional law $\pi(X^I\mid X^D)$.
	Since $D$ is countable, by \eqref{eq: version} for $t\in D$, 
	we have $g(s,\bsx,t)=\bsx_t$ for any $t\in D$ for $\pi_D(s)$-almost every $\bsx\in X^D$.
	In other words, $i\circ\pr_D^\pi$ copies the coordinates in $D$ almost everywhere.
	Hence it is sufficient to prove \eqref{eq: conditional I}, that is,
	\begin{equation}\label{eq: goal}
		\pi=(i\circ\pr_D^\pi)\circ(\id_S,\pi_D)
	\end{equation}
	as stochastic morphisms $S\rightarrow X^I$.
	For $s\in S$, the right-hand side at $s$ is the image of the measure $\pi(s)$ 
	under the measurable map $X^I\rightarrow X^I$ given by
	\[
		\bsx\mapsto(g(s,\pr_D(\bsx),t))_{t\in I}.
	\]
	By \eqref{eq: version}, for any finite $F\subset I$, the $X^F$-component 
	of this map coincides with $\pr_F(\bsx)$ for $\pi(s)$-almost every $\bsx\in X^I$.
	Hence the image measure and $\pi(s)$ have the same marginals at $X^F$ 
	for every finite $F\subset I$, and therefore coincide, since a probability 
	measure on a product is determined by its finite dimensional marginals.
\end{proof}

\begin{remark}\label{rem: extension}
	The construction of $\pr^\pi_D$ depends on the choice of
	the Polish topology on $X$, the metric $d_X$ on $X$ inducing this topology, 
	the countable dense subset $D\subset I$, the map $a\colon \bbN\rightarrow D$, and the fixed point $x_0\in X$.
	For any such choice, the morphism $\pr^\pi_D$ constructed in the proof of \cref{prop: modification}
	recovers right-continuous paths from their restriction to $D$.  More precisely, 
	for any $s\in S$ and any right-continuous map $\gamma\colon I\rightarrow X$, we have
	\begin{equation}\label{eq: extension}
		(i\circ\pr^\pi_D)(s,\pr_D(\gamma))=\gamma
	\end{equation}
	in $X^I$.  Indeed, in the notation of the proof, we have 
	$g_N(s,\pr_D(\gamma),t)=\gamma(r_N(s,t))$ for any $t\in I$, 
	and $t\leq r_N(s,t)<t+1/N$ by \cref{lem: selection}.
	Since $\gamma$ is right-continuous at $t$, we have $\gamma(r_N(s,t))\rightarrow\gamma(t)$
	as $N\rightarrow\infty$,
	hence $g(s,\pr_D(\gamma),t)=\gamma(t)$.
\end{remark}

%
\subsection{Measurable Process}\label{subsec: 5-3}
%

In this subsection, we define the notion of a measurable process,
and show that any right-continuous observed law on a standard Borel space $X$ is induced from
a measurable process.

\begin{definition}
	Let $S$ be a measurable space and $X$ a standard Borel space.  We call any left stochastic morphism
	\[
		\lambda\colon S\rightarrow [I,X]
	\]
	a \emph{measurable process} on $X$.
\end{definition}

For the rest of this section, we assume for simplicity that $S$ is a standard Borel space.
By definition of a left stochastic morphism, a measurable process defines an element in
\[
	\SBorel_\sL^\bssim(S,[I,X])=\SBorel^\bssim(S,\sL([I,X]))=\sL([I,X])(S).
\]
By \cref{prop: L explicit}, any
\[
	\lambda\in\sL([I,X])(S)
\]
is of the form
$
	\lambda=[\mu, (V,\alpha)],
$
where $V$ is a standard Borel space, $\mu\colon S\rightarrow V$ is a stochastic morphism,
and $\alpha\colon V\rightarrow [I,X]$ is a morphism of Borel sheaves, that is, a measurable map $\alpha\colon V\times I\rightarrow X$.  Given such data, any $s\in S$ determines a probability space $(V, \mu(s))$,
and for any $t\in I$, we have a random variable $\alpha_t\colon V\rightarrow X$ defined by $\alpha_t(v)\coloneqq \alpha(v,t)$ for any $v\in V$, hence a continuous time process $(\alpha_t)_{t\in I}$.
Thus a measurable process on $X$ gives a continuous time process on $X$
defined by a jointly measurable map $\alpha$.

The composition of a measurable process $\lambda\colon S\rightarrow [I,X]$ with the deterministic morphism
$i\colon[I,X]\rightarrow X^I$ of \eqref{eq: inclusion} gives a stochastic process $i\circ\lambda\colon S\rightarrow X^I$.
A left stochastic morphism $\lambda\colon S\rightarrow [I,X]$ induces
a stochastic morphism $\theta(i\circ\lambda)\colon S\rightarrow X^I$,
mapping any $\lambda=[\mu,(V,\alpha)]$ represented by a stochastic morphism $\mu\colon S\rightarrow V$
and a morphism of Borel sheaves $\alpha\colon V\rightarrow [I,X]$
to the stochastic morphism $i\circ \alpha\circ\mu\colon S\rightarrow X^I$
by \eqref{eq: composition det} and \cref{lem: theta P}.
We have the following theorem.

\begin{theorem}\label{thm: main}
	Let $\pi\colon S\rightarrow X^I$ be an observed law on $X$ which is right-continuous.
	Then there exists a measurable process $\lambda_\pi\colon S\rightarrow [I,X]$ on $X$,
	such that we have an equality of stochastic morphisms
	\[
		\theta(i\circ\lambda_\pi)=\pi\colon S\rightarrow X^I.
	\]
\end{theorem}

\begin{proof}
	By \cref{prop: modification}, we have a morphism of Borel sheaves 
	$\pr^\pi_D\colon S\times [D,X]\rightarrow [I,X]$
	such that $i\circ\pr^\pi_D=\pi(X^I\mid X^D)\colon S\times X^D\rightarrow X^I$
	is a deterministic conditional law of $X^I$ given $X^D$ for $\pi$.  
	By \eqref{eq: conditional I}, we have
	\begin{equation}\label{eq: main}
		\pi=(i\circ\pr^\pi_D)\circ(\id_S, \pi_D).
	\end{equation}
	The composition of the stochastic morphism 
	$(\id_S,\pi_D)\colon S\rightarrow S\times [D,X]$
	with the deterministic morphism
	$\pr^\pi_D\colon S\times [D,X] \rightarrow [I,X]$ 
	gives a left stochastic morphism
	\[
		\lambda_\pi\coloneqq\pr^\pi_D\circ(\id_S,\pi_D)\colon S\rightarrow [I,X],
	\]
	which by \eqref{eq: composition det} corresponds to the section
	\[
		\lambda_\pi=[(\id_S,\pi_D),(S\times X^D,\pr^\pi_D)]\in \sL([I,X])(S).
	\]
	Since $i\circ\lambda_\pi=[(\id_S,\pi_D),(S\times X^D,i\circ\pr^\pi_D)]$ in $\sL(X^I)(S)$ by \eqref{eq: composition det}, we have by \cref{lem: theta P}
	\[
		\theta(i\circ\lambda_\pi)=(i\circ\pr^\pi_D)\circ(\id_S,\pi_D)\colon S\rightarrow X^I.
	\]
	Hence $\theta(i\circ\lambda_\pi)=\pi$ by \eqref{eq: main}, as desired.
\end{proof}

%
%
%
\section{Processes on Spaces of Paths}\label{sec: path spaces}
%
%
%

Let $X$ be a standard Borel space with a fixed Polish topology and a complete metric $d_X\leq 1$ as in \S\ref{subsec: 5-2}.
In this section, we give a criterion for a right-continuous observed law to be generated
by a process whose paths lie in a prescribed space of right-continuous paths,
such as the space of continuous paths.
The criterion is given by a condition on the law $\pi_D$ on a countable dense subset $D\subset I$.
The criterion itself and the uniqueness of the stochastic process with paths in a given space of paths are classical.
The purpose of this section is to show that the measurable process $\lambda_\pi$ of \cref{thm: main}
coincides with the stochastic process with paths in the space of paths whenever such a process exists.
In this section, we assume for simplicity that the parameter space $S$ is a standard Borel space.

%
\subsection{Path Spaces and the Regularity Theorem}\label{subsec: 5-4}
%

We first define a notion of a path space.

\begin{definition}\label{def: path space}
	We define a \emph{path space} on $X$ to be a pair
	$(V,\alpha)$ consisting of a standard Borel space $V$ 
	and a morphism of Borel sheaves $\alpha\colon V\rightarrow[I,X]$, such that the measurable map
	\[
		i_V\coloneqq i\circ \alpha\colon V\rightarrow X^I
	\]
	satisfies the following conditions.
	\begin{enumerate}
		\item The map $i_V$ is injective.
		\item For any $v\in V$, the corresponding path $\gamma_v\coloneqq i_V(v)\colon I\rightarrow X$ is right-continuous.
	\end{enumerate}
\end{definition}

Let $(V,\alpha)$ be a path space on $X$ and let $D\subset I$ be a dense and countable subset.
Let $\res_D\colon V\rightarrow X^D$ be the composition of $i_V$ with the projection $\pr_D\colon X^I\rightarrow X^D$.  Then $\res_D$ is a measurable map, since it corresponds to a morphism of Borel sheaves between standard Borel spaces (\cref{prop: sheaf} (2)).
We let
\[
	V_D\coloneqq \res_D(V)\subset X^D.
\]

\begin{lemma}\label{lem: ZD}
	The map $\res_D$ is injective, the subset $V_D\subset X^D$ is measurable, and $\res_D\colon V\rightarrow V_D$
	is an isomorphism of measurable spaces.
\end{lemma}

\begin{proof}
	If $\res_D(v)=\res_D(v')$, then the right-continuous paths $\gamma_v$ and $\gamma_{v'}$ coincide on the dense subset $D$.
	For any $t\in I$, taking $r_n\in D$ such that $r_n\downarrow t$, we have $\gamma_v(t)=\lim_n \gamma_v(r_n)=\lim_n \gamma_{v'}(r_n)=\gamma_{v'}(t)$.
	Hence $v=v'$ by the injectivity of $i_V$ given in \cref{def: path space} (1).
	Since $\res_D$ is an injective measurable map between standard Borel spaces, its image is measurable and
	$\res_D$ is an isomorphism onto its image \cite[Theorem~4.5.4]{Sri98}.
\end{proof}

Recall that for a right-continuous observed law $\pi$, we have by \cref{thm: main}
a measurable process $\lambda_\pi\colon S\rightarrow[I,X]$ such that $\theta(i\circ\lambda_\pi)=\pi$.
For a path space $(V,\alpha)$, the morphism $\theta$ is not necessary to describe the law of a process.
Indeed, for a stochastic morphism $\lambda_V\colon S\rightarrow V$, the composition 
$\alpha\circ\lambda_V\colon S\rightarrow[I,X]$ is a measurable process on $X$,
and $i\circ(\alpha\circ\lambda_V)\colon S\rightarrow X^I$ corresponds to the section 
$[\lambda_V,(V,i_V)]\in\sL(X^I)(S)$ by \eqref{eq: composition det}.  Hence by \cref{lem: theta P}, we have
\begin{equation}\label{eq: law}
	\theta(i\circ(\alpha\circ\lambda_V))=i_V\circ\lambda_V\colon S\rightarrow X^I,
\end{equation}
where the right-hand side is the composition of $\lambda_V$ with the measurable map 
$i_V\colon V\rightarrow X^I$.
In other words, the law of the measurable process $\alpha\circ\lambda_V$ is the image of $\lambda_V$
with respect to the inclusion $i_V$ of $V$ into $X^I$.
The following is the main result of this subsection.

\begin{theorem}\label{thm: regularity}
	Let $\pi\colon S\rightarrow X^I$ be a right-continuous observed law on $X$, let $(V,\alpha)$ be a path space on $X$,
	and let $D\subset I$ be countable and dense.  Then the following conditions are equivalent.
	\begin{enumerate}
		\item $\pi_D(s)(V_D)=1$ for any $s\in S$.
		\item There exists a stochastic morphism $\lambda_V\colon S\rightarrow V$ such that 
		$i_V\circ\lambda_V=\pi$.
	\end{enumerate}
	If these conditions hold, then $\lambda_V$ is unique, and we have an equality
	\[
		\lambda_\pi=\alpha \circ\lambda_V\colon S\rightarrow [I,X]
	\]
	of left stochastic morphisms,
	where $\lambda_\pi$ is the measurable process constructed using $D$.
	In particular, condition \emph{(1)} is independent of the choice of $D$.
\end{theorem}

\begin{proof}
	Let $\res^{-1}_D\colon V_D\rightarrow V$ denote the inverse of $\res_D$, 
	which is measurable by \cref{lem: ZD}.
	We first prove $\emph{(2)}\Rightarrow\emph{(1)}$. 
	Let $\lambda_V\colon S\rightarrow V$ be a stochastic morphism such that $i_V\circ\lambda_V=\pi$.
	We have 
	\[
		\pi_D=\pr_D\circ\pi=\res_D\circ\lambda_V,
	\] 
	hence $\pi_D(s)(V_D)=\lambda_V(s)(V)=1$.
	Moreover, $\lambda_V=\res^{-1}_D\circ \res_D\circ\lambda_V=\res^{-1}_D\circ\pi_D$, which proves the uniqueness of $\lambda_V$.
	We next prove $\emph{(1)}\Rightarrow\emph{(2)}$.  By \emph{(1)}, the stochastic morphism 
	$\pi_D$ factors through $V_D\subset X^D$, and we let
	\[
		\lambda_V\coloneqq \res^{-1}_D\circ\pi_D\colon S\rightarrow V.
	\]
	By \eqref{eq: main}, we have $\pi=(i\circ\pr^\pi_D)\circ(\id_S,\pi_D)$, hence for any $s\in S$,
	the measure $\pi(s)$ is the image of $\pi_D(s)$ with respect to the measurable map
	\[
		(i\circ\pr^\pi_D)(s,-)\colon X^D\rightarrow X^I.
	\]
	For $\bsx\in V_D$, let $v\coloneqq\res^{-1}_D(\bsx)$.  
	Then $\bsx=\res_D(v)=\pr_D(\gamma_v)$ for the right-continuous path $\gamma_v$,
	hence $(i\circ\pr^\pi_D)(s,\bsx)=\gamma_v=i_V(v)$ by \eqref{eq: extension} of \cref{rem: extension}.
	In other words, the above map coincides with $i_V\circ \res_D^{-1}$ on $V_D$.
	Since $\pi_D(s)(V_D)=1$, we see that $\pi(s)$ is the image of $\pi_D(s)$ with respect to $i_V\circ \res^{-1}_D$,
	that is, $\pi=i_V\circ \res^{-1}_D\circ\pi_D=i_V\circ\lambda_V$.
	This proves the equivalence of \emph{(1)} and \emph{(2)}.
	The uniqueness of $\lambda_V$ was shown above.
	
	It remains to prove that $\lambda_\pi=\alpha\circ\lambda_V$.
	By \eqref{eq: extension}, we have $(i\circ\pr^\pi_D)(s,\res_D(v))=\gamma_v=i_V(v)$ 
	for any $(s,v)\in S\times V$, hence
	\[
		i\circ\pr^\pi_D\circ(\id_S\times\res_D)=i_V\circ\pr_V=i\circ \alpha\circ\pr_V\colon S\times V\rightarrow X^I.
	\]
	Since the morphism $i\colon[I,X]\rightarrow X^I$ of \eqref{eq: inclusion} is injective on sections, we have
	\[
		\pr^\pi_D\circ(\id_S\times\res_D)=\alpha\circ\pr_V\colon S\times V\rightarrow[I,X]
	\]
	as morphisms of Borel sheaves.
	Moreover, since $\pi_D=\res_D\circ\lambda_V$, we have
	$(\id_S,\pi_D)=(\id_S\times\res_D)\circ(\id_S,\lambda_V)$.
	By definition, $\lambda_\pi=\pr^\pi_D\circ(\id_S,\pi_D)$.
	We have
	\[
		\lambda_\pi=\pr^\pi_D\circ(\id_S\times \res_D)\circ(\id_S,\lambda_V)
		=\alpha\circ\pr_V\circ(\id_S,\lambda_V)=\alpha\circ\lambda_V
	\]
	as desired.
\end{proof}

Condition \emph{(1)} of \cref{thm: regularity} concerns only the law $\pi_D$ on the standard Borel space $X^D$.
Thus whether the observed law $\pi$ is generated by a process with paths in $V$ is decided by $\pi$ itself,
and if it is, such a process is unique, i.e.\ the stochastic morphism $\lambda_V\colon S\rightarrow V$
such that $i_V\circ\lambda_V=\pi$ is determined uniquely.

\begin{corollary}\label{cor: mono}
	Let $(V,\alpha)$ be a path space on $X$.  Then for any standard Borel space $S$, the map
	\[
		\Meas_\sP(S,V)\rightarrow\Meas_\sP(S,X^I),\qquad \lambda_V\mapsto i_V\circ\lambda_V
	\]
	is injective.
	In particular, the map $\lambda_V\mapsto \alpha\circ\lambda_V$ from stochastic morphisms $S\rightarrow V$ 
	to measurable processes on $X$ is injective, and for any observed law $\pi\colon S\rightarrow X^I$, 
	there exists at most one stochastic morphism $\lambda_V\colon S\rightarrow V$
	such that the measurable process $\alpha\circ\lambda_V$ has law $\pi$.
\end{corollary}

\begin{proof}
	Let $D\subset I$ be countable and dense.
	If $i_V\circ\lambda_V=i_V\circ\lambda'_V$, then $\res_D\circ\lambda_V=\res_D\circ\lambda'_V$ since $\res_D=\pr_D\circ i_V$,
	hence $\lambda_V=\lambda'_V$ since $\res_D$ has a measurable inverse on its image by \cref{lem: ZD}.
	The second assertion follows from \eqref{eq: law}.
\end{proof}

%
\subsection{Continuous and C\`adl\`ag Paths}\label{subsec: 5-5}
%

We apply \cref{thm: regularity} to continuous paths.
Let $\cC(I,X)$ be the set of continuous maps $\gamma\colon I\rightarrow X$, 
and let $D\subset I$ be a countable and dense subset.
For $\bsx\in X^D$, an integer $n\geq1$ and $\delta>0$, we define the oscillation of $\bsx$ by
\[
	w_n(\bsx,\delta)\coloneqq\sup\{d_X(\bsx_t,\bsx_u)\mid t,u\in D\cap[0,n],\ \abs{t-u}<\delta\},
\]
and we let
\[
	\cC_D\coloneqq\Bigl\{\bsx\in X^D\Bigm|\lim_{\delta\downarrow0}w_n(\bsx,\delta)=0\text{ for any }n\geq1\Bigr\}.
\]
In other words, $\cC_D$ is the set of paths in $X^D$ which are uniformly continuous on $D\cap[0,n]$ for any $n\geq 1$.

\begin{lemma}\label{lem: C}
	The subset $\cC_D\subset X^D$ is measurable, and the restriction $\gamma\mapsto\pr_D(\gamma)$ gives a bijection $\cC(I,X)\cong\cC_D$.
	We view $\cC(I,X)$ as a standard Borel space through this bijection.
	Then the $\sigma$-algebra of $\cC(I,X)$ is generated by the evaluations $\gamma\mapsto\gamma(t)$ for $t\in I$,
	hence is independent of $D$ and $d_X$, and the map
	\[
		\alpha\colon\cC(I,X)\times I\rightarrow X,\qquad \alpha(\gamma,t)\coloneqq\gamma(t)
	\]
	is measurable.  In particular, $(\cC(I,X),\alpha)$ is a path space on $X$ with $\cC(I,X)_D=\cC_D$.
	We denote by $i_\cC\colon\cC(I,X)\rightarrow X^I$ the corresponding inclusion.
\end{lemma}

\begin{proof}
	Since $D$ is countable, $\bsx\mapsto w_n(\bsx,\delta)$ is a supremum of countably many measurable functions, hence is measurable.
	Since $w_n(\bsx,\delta)$ is non-decreasing in $\delta$, we have
	\[
		\cC_D=\bigcap_{n\geq1}\bigcap_{m\geq1}\bigcup_{l\geq1}\{\bsx\in X^D\mid w_n(\bsx,1/l)\leq1/m\},
	\]
	which is measurable.
	If $\gamma$ is continuous, then $\gamma$ is uniformly continuous on each $[0,n]$, hence $\pr_D(\gamma)\in\cC_D$,
	and $\gamma$ is determined by $\pr_D(\gamma)$ since $D$ is dense.
	Conversely, if $\bsx\in\cC_D$, then $\bsx$ is uniformly continuous on $D\cap[0,n]$ for any $n\geq 1$.
	Since $D\cap[0,n]$ is dense in $[0,n]$ and $d_X$ is complete,
	$\bsx$ extends uniquely to a continuous map on $[0,n]$, and these extensions are compatible.
	Hence $\bsx=\pr_D(\gamma)$ for a unique $\gamma\in\cC(I,X)$.

	By definition, the $\sigma$-algebra of $\cC(I,X)$ is generated by the evaluations at $r\in D$.
	For any $t\in I$, taking $r_n\in D$ with $r_n\rightarrow t$, the evaluation at $t$ is the pointwise limit of
	the evaluations at $r_n$, hence is measurable.
	For the measurability of $\alpha$, let $b_N(t)\coloneqq\lceil Nt\rceil/N$ as in the proof of \cref{lem: PD}.
	The map $(\gamma,t)\mapsto\gamma(b_N(t))$ is measurable, since it is the evaluation at $k/N$ on each
	$\cC(I,X)\times((k-1)/N,k/N]$, and $\alpha(\gamma,t)=\displaystyle\lim_{N\rightarrow\infty}\gamma(b_N(t))$ by continuity of $\gamma$.
	The conditions of \cref{def: path space} are immediate from the definition.
\end{proof}

By \cref{lem: C}, \cref{thm: regularity} for the path space $(\cC(I,X),\alpha)$ gives the following.

\begin{corollary}\label{cor: continuous}
	Let $\pi\colon S\rightarrow X^I$ be a right-continuous observed law on $X$.
	Then there exists a stochastic morphism 
	\[
		\lambda_\cC\colon S\rightarrow\cC(I,X)
	\] 
	such that $i_\cC\circ\lambda_\cC=\pi$
	if and only if $\pi_D(s)(\cC_D)=1$ for any $s\in S$, for some $($equivalently, for any$)$ countable dense $D\subset I$.
	Such $\lambda_\cC$ is unique, and the measurable process $\lambda_\pi$ is equal to $\alpha\circ\lambda_\cC$.
\end{corollary}

\cref{thm: regularity} applies equally to other spaces of right-continuous paths.
We next consider the paths with left limits.
Let $\cD(I,X)$ be the set of maps $\gamma\colon I\rightarrow X$ which are right-continuous and have left limits at any $t>0$,
which we equip with the $\sigma$-algebra generated by the evaluations $\gamma\mapsto\gamma(t)$ for $t\in I$.

\begin{lemma}\label{lem: D}
	The measurable space $\cD(I,X)$ is a standard Borel space, and the map
	\[
		\alpha\colon\cD(I,X)\times I\rightarrow X,\qquad \alpha(\gamma,t)\coloneqq\gamma(t)
	\]
	is measurable.  In particular, $(\cD(I,X),\alpha)$ is a path space on $X$.
	We denote by $i_\cD\colon\cD(I,X)\rightarrow X^I$ the corresponding inclusion.
\end{lemma}

\begin{proof}
	The Skorokhod topology on $\cD(I,X)$ is Polish \cite[Chapter~3, Theorem~5.6]{EK86},
	and its Borel $\sigma$-algebra is generated by the evaluations \cite[Chapter~3, Proposition~7.1]{EK86}.
	Hence $\cD(I,X)$ is a standard Borel space.
	For the measurability of $\alpha$, let $b_N(t)\coloneqq\lceil Nt\rceil/N$ as in the proof of \cref{lem: PD}.
	The map $(\gamma,t)\mapsto\gamma(b_N(t))$ is measurable, since it is the evaluation at $k/N$ on each
	$\cD(I,X)\times((k-1)/N,k/N]$.  Since $b_N(t)\geq t$ and $b_N(t)\rightarrow t$ as $N\rightarrow\infty$,
	we have $\alpha(\gamma,t)=\displaystyle\lim_{N\rightarrow\infty}\gamma(b_N(t))$ by the right-continuity of $\gamma$.
	Hence $\alpha$ is measurable.
	The conditions of \cref{def: path space} are immediate from the definition.
\end{proof}

For a countable dense $D\subset I$, we let $\cD_D\coloneqq\cD(I,X)_D\subset X^D$ be the set of restrictions to $D$ 
of the paths in $\cD(I,X)$, which is a measurable subset of $X^D$ by \cref{lem: ZD}.
By \cref{lem: D}, \cref{thm: regularity} for the path space $(\cD(I,X),\alpha)$ gives the following.

\begin{corollary}\label{cor: cadlag}
	Let $\pi\colon S\rightarrow X^I$ be a right-continuous observed law on $X$.
	Then there exists a stochastic morphism 
	\[
		\lambda_\cD\colon S\rightarrow\cD(I,X)
	\] 
	such that $i_\cD\circ\lambda_\cD=\pi$
	if and only if $\pi_D(s)(\cD_D)=1$ for any $s\in S$, for some $($equivalently, for any$)$ 
	countable dense $D\subset I$.
	Such $\lambda_\cD$ is unique, and the measurable process $\lambda_\pi$ is equal to $\alpha\circ\lambda_\cD$.
\end{corollary}

%
\subsection{The Wiener and Poisson Processes}\label{subsec: 6-3}
%

Analysis enters in order to prove the condition $\pi_D(s)(\cC_D)=1$.
We give the classical sufficient condition in terms of moments due to Kolmogorov and Chentsov
(see for example \cite[Theorem~3.23]{Kal02}).

\begin{proposition}\label{prop: KC}
	Let $\pi\colon S\rightarrow X^I$ be an observed law on $X$.
	Assume that for any $s\in S$ and $n\geq1$, there exist constants $a,b,C>0$ such that
	\begin{equation}\label{eq: moment}
		\int_{X\times X}d_X(x,y)^a\,((\pr_t,\pr_u)\circ\pi)(s)(dx,dy)\leq C\abs{t-u}^{1+b}
	\end{equation}
	for any $t,u\in[0,n]$.
	Then $\pi$ is right-continuous, and $\pi_D(s)(\cC_D)=1$ for any $s\in S$, where $D\coloneqq I\cap\bigcup_{m\geq 1}2^{-m}\Z$ is the set of dyadic rationals in $I$.
	In particular, there exists a unique stochastic morphism
	\[
		\lambda_\cC\colon S\rightarrow\cC(I,X)
	\]
	such that $i_\cC\circ\lambda_\cC=\pi$.
\end{proposition}

\begin{proof}
	Fix $s\in S$ and $n\geq1$, and let $a,b,C$ be as in \eqref{eq: moment}.
	By Markov's inequality, for any $\varepsilon>0$ and $t,u\in[0,n]$, we have
	\begin{equation}\label{eq: Markov}
		\pi(s)\bigl(\{\bsx\in X^I\mid d_X(\pr_t(\bsx),\pr_u(\bsx))\geq\varepsilon\}\bigr)\leq C\varepsilon^{-a}\abs{t-u}^{1+b}.
	\end{equation}
	Since $d_X\leq1$, this gives $d_\pi(t+h,t)(s)\leq\varepsilon+C\varepsilon^{-a}h^{1+b}$ for any $\varepsilon>0$,
	hence 
	\[
		\lim_{h\downarrow0}d_\pi(t+h,t)(s)=0,
	\] 
	thus $\pi$ is right-continuous by \cref{lem: RC}.
	By \eqref{eq: Markov}, the measure $\pi(s)$ on $X^I$ satisfies the assumption of \cref{prop: app KC},
	hence $\pi_D(s)(\cC_D)=\pi(s)(\pr_D^{-1}(\cC_D))=1$.
	The existence of $\lambda_\cC$ follows from \cref{cor: continuous}.
\end{proof}

\begin{example}[The Wiener process]\label{ex: Wiener}
	Let $d\geq1$ be an integer, and let $X=\R^d$ with the metric $d_X(x,y)=\min\{\abs{x-y},1\}$,
	where $\abs{\,\cdot\,}$ denotes the Euclidean norm.
	For $t>0$ and $x\in\R^d$, we let
	\[
		P(t)(x)\coloneqq\sN_d(x,t)
	\] 
	be the Gaussian measure on $\R^d$ with mean $x$ and covariance matrix $t$ times the identity matrix,
	and we let $P(0)\coloneqq\id_{\R^d}$.
	Then $P$ is a semi-group on $\R^d$.  
	Indeed, each $P(t)$ is a stochastic morphism since the density of $\sN_d(x,t)$ is jointly continuous 
	in $x$ and the variable of integration, and we have $P(t+h)=P(t)\circ P(h)$ for any $t,h\geq0$,
	since the convolution of $\sN_d(0,t)$ and $\sN_d(0,h)$ is $\sN_d(0,t+h)$.
	Let $\mu\colon S\rightarrow\R^d$ be a prior, and let $\pi\colon S\rightarrow(\R^d)^I$ 
	be the observed law generated by $P$ defined in \eqref{eq: observed law}.
	For $u>t$, we have $(\pr_u,\pr_t)\circ\pi=(P(u-t),\id_{\R^d})\circ P(t)\circ\mu$, hence
	\begin{align*}
		\int_{\R^d\times\R^d}\abs{x-y}^4\,&((\pr_u,\pr_t)\circ\pi)(s)(dx,dy)\\
		&=\int_{\R^d}\int_{\R^d}\abs{x-y}^4\,P(u-t)(y)(dx)\,(P(t)\circ\mu)(s)(dy)\\
		&=d(d+2)(u-t)^2,
	\end{align*}
	since for the centered Gaussian measure on $\R^d$ whose covariance matrix is $\sigma^2$ times the identity matrix,
	the integral of $\abs{z}^4$ is $d(d+2)\sigma^4$.
	Since $d_X(x,y)\leq\abs{x-y}$, we see that \eqref{eq: moment} holds with $a=4$, $b=1$ and $C=d(d+2)$, 
	and by \cref{prop: KC}, there exists a unique stochastic morphism
	\[
		\lambda_\cC\colon S\rightarrow\cC(I,\R^d)
	\]
	such that $i_\cC\circ\lambda_\cC=\pi$.
	For $S=\R^d$ and $\mu=\id_{\R^d}$, this gives the Wiener process $\lambda_\cC$ on $\cC(I,\R^d)$, 
	such that $\la_\cC(x)$ gives the process starting at $x\in\R^d$.
	By \cref{thm: regularity} and \cref{cor: mono}, the measurable process 
	$\alpha\circ\lambda_\cC=\lambda_\pi$ is the unique point of the fibre of the map
	\[
		\SBorel^\bssim_\sL(\R^d,[I,\R^d])\rightarrow\Meas_\sP(\R^d,(\R^d)^I),\qquad
		\lambda'\mapsto\theta(i\circ\lambda')
	\]
	over $\pi$ which comes from $\Meas_\sP(\R^d,\cC(I,\R^d))$.
\end{example}

\begin{example}[The Poisson process]\label{ex: Poisson}
	Let $X=\N$ with the discrete topology and the metric $d_X(m,n)=1$ for $m\neq n$, and let $c>0$.
	Let $P$ be the semi-group on $\N$ such that $P(t)(n)$ is the Poisson distribution
	with mean $ct$ shifted by $n$, that is, 
	\[
		P(t)(n)(\{k\})=
		\begin{cases} 
			\displaystyle e^{-ct}\frac{(ct)^{k-n}}{(k-n)!} & k \geq n,\\
			0 &\text{otherwise}
		\end{cases}
	\]
	for any $t\geq0$ and $n,k\in\N$.
	Let $\mu\colon S\rightarrow\N$ be a prior, and let $\pi\colon S\rightarrow\N^I$ be the observed law generated by $P$ defined in \eqref{eq: observed law}.
	For $u>t$, we have 
	\[
		(\pr_u,\pr_t)\circ\pi=(P(u-t),\id_\bbN)\circ P(t)\circ\mu,
	\] 
	hence 
	\[
		d_\pi(u,t)(s)=1-e^{-c(u-t)},
	\]
	and $\pi$ is right-continuous by \cref{lem: RC}.
	Let $D\subset I$ be countable and dense, and let $A\subset\N^D$ be the set of $\bsx\in\N^D$ which are non-decreasing and
	such that for any $r\in D$, there exists $r'\in D$ with $r'>r$ and $\bsx_{r'}=\bsx_r$.
	Then $A$ is measurable.
	For $\bsx\in A$, the path 
	\[
		\gamma(t)\coloneqq\min\{\bsx_r\mid r\in D,\ r>t\}
	\] 
	is non-decreasing and right-continuous,
	hence has left limits and is in $\cD(I,\N)$, and satisfies $\gamma(r)=\bsx_r$ for any $r\in D$.  Thus $A\subset\cD_D$.
	For $r<r'$ in $D$, the law $((\pr_r,\pr_{r'})\circ\pi)(s)$ is supported on the pairs $(m,n)$ with $m\leq n$,
	and the probability of $\bsx_{r'}=\bsx_r$ is $e^{-c(r'-r)}$, which tends to $1$ as $r'\downarrow r$.
	Since $D$ is countable, we have $\pi_D(s)(A)=1$ for any $s\in S$, and by \cref{cor: cadlag}, there exists a unique stochastic morphism
	\[
		\lambda_\cD\colon S\rightarrow\cD(I,\N)
	\]
	such that $i_\cD\circ\lambda_\cD=\pi$.
\end{example}

\appendix
%
%
%
\section{The Kolmogorov Extension Theorem}\label{app: Kolmogorov}
%
%
%

In this section, we prove the Kolmogorov extension theorem for the right Giry monad.

\begin{theorem}\label{thm: Kolmogorov2}
	Let $X$ be a nonempty standard Borel space, and let $I$ be a set such that $\abs{I}\leq\aleph_1$.
	Then the projections $X^I\rightarrow X^F$ for finite $F\subset I$
	induce an isomorphism of Borel sheaves
	\[
		\sR(X^I)\cong\lim_{\text{$F\subset I$: finite}} \sP(X^F),
	\]
	where $\sR$ is the right Giry monad.
\end{theorem}

\cref{thm: Kolmogorov2} is a corollary of \cref{thm: A2}, which asserts that a morphism of 
Borel sheaves from an uncountable product $\prod_{t\in I}\ul X$
to a standard Borel space depends on only countably many coordinates, provided $|I|\leq\aleph_1$.
The proof of \cref{thm: Kolmogorov2} is then given in \cref{app: Kolmogorov proof}.

\subsection{Morphisms out of Uncountable Products}\label{app: factorization}

Assume that $I$ is an index set and $X$ is a nonempty standard Borel space.
As in \cref{sec: Borel topos}, we write $X^I=\prod_{t\in I}X$ for the set of paths $\gamma\colon I\rightarrow X$,
with the $\sigma$-algebra generated by the coordinates $\pr_t$.
Here, $I$ is simply a set and no measurability is assumed for $\gamma$.
By the definition of the product $\sigma$-algebra,
a map $\alpha\colon S\rightarrow X^I$ is measurable if and only if $\pr_t\circ\alpha$ is measurable for every $t\in I$.
For $J\subset I$ we write $\pr_J\colon X^I\rightarrow X^J$, $\gamma\mapsto \gamma|_J$ for the restriction of the path to $J$.

By \cref{lem: probe}, a morphism of Borel sheaves $\ul{X^I}\rightarrow\ul W$ for $W\in\SBorel$ is the same as
a quasi-measurable map $f\colon X^I\rightarrow W$ in the sense of \cref{lem: probe}, i.e.\ a map such that
$f\circ\alpha\colon S\rightarrow W$ is measurable for every $S\in\SBorel$ and every measurable $\alpha\colon S\rightarrow X^I$.
The goal of this appendix is to prove the following theorem.

\begin{theorem}\label{thm: A2}
	Assume $|I|\leq\aleph_1$, let $W$ be a standard Borel space, and let $f\colon X^I\rightarrow W$ be quasi-measurable.
	Then there exist a countable subset $J\subset I$ and a measurable map $g\colon X^J\rightarrow W$
	such that $f=g\circ\pr_J$.
\end{theorem}

\cref{thm: A2} has the following corollary.

\begin{corollary}\label{cor: app Hom}
	Assume $|I|\leq\aleph_1$. For any $W\in\SBorel$, we have natural bijections
	\[
		\colim_{J\subset I\text{: countable}}\SBorel(X^J,W)\cong\Meas(X^I,W)
		\cong\SBorel^\bssim(\ul{X^I},\ul W).
	\]
\end{corollary}

\begin{proof}
	The maps are $g\mapsto g\circ\pr_J$ and $f\mapsto\ul f$.
	The composite is surjective by \cref{thm: A2}.
	It is injective since each $\pr_J$ is surjective, and the second map is injective since $M\mapsto\ul M$ is faithful.
\end{proof}

\begin{remark}
	Since $|[0,\infty)|=2^{\aleph_0}=\frc$, \cref{thm: A2} applies to $I=[0,\infty)$ under the continuum hypothesis.
	Without the continuum hypothesis, we do not know whether this holds for $|I|=\frc$.
\end{remark}

\subsection{The Key Proposition}

 The proof of \cref{thm: A2} rests on the following key proposition.

\begin{proposition}[Key Proposition]\label{prop: app key}
	Let $I$ be any set, and let $f\colon X^I\rightarrow W$ be a quasi-measurable map.
	Let $S$ be a standard Borel space, $\alpha'\colon S\rightarrow X^I$, $s\mapsto\gamma_s$, a measurable map,
	and $A\subset S\times X^I$ a subset satisfying the following condition.
	\begin{equation}\tag{a}\label{eq: app a}
		\text{For any $t\in I$, the set $\{(s,\gamma)\in A\mid \gamma(t)\neq\gamma_s(t)\}$ is countable.}
	\end{equation}
	Then the set $\{(s,\gamma)\in A\mid f(\gamma)\neq f(\gamma_s)\}$ is countable.
\end{proposition}

\begin{remark}
	In \cref{prop: app key} above, we have a path $\gamma_s\in X^I$ for any $s\in S$.
	We interpret the subset $A\subset S\times X^I$ to express a set of paths modifying 
	$\gamma_s$ for each $s\in S$, i.e.\ $(s,\gamma)\in A$ signifies that we 
	are regarding $\gamma$ as a modification of $\gamma_s$.
	Then condition (a) implies that for any $t\in I$,
	the total number of modifications such that $\gamma(t)\neq\gamma_s(t)$ is countable.
	Under this condition, \cref{prop: app key} states that for any quasi-measurable function 
	$f\colon X^I\rightarrow W$, the number of pairs 
	consisting of a path $\gamma_s$ and a modification $\gamma$
	such that $f(\gamma_s)\neq f(\gamma)$ is countable.
	The terminology \emph{modification}
	is borrowed from stochastic processes.
	Condition \eqref{eq: app a} is the counterpart,
	with countable sets in place of null sets, of the requirement that two processes agree
	almost surely at each fixed time.
\end{remark}

We will prove \cref{prop: app key} at the end of this subsection.
We first prove \cref{lem: app aux}, concerning analytic subsets of
standard Borel spaces.
Recall that a subset of a standard Borel space is called \emph{analytic}
if it is the image of a measurable subset of a standard Borel space under a measurable map,
or equivalently, the projection of a measurable subset of a product with $\R$
(see \cite[\S4.1]{Sri98}).
Every measurable set is analytic, but not conversely.
We use analytic sets only through the following two facts:
the projection of a measurable subset of $S\times\R$ to $\R$ is analytic,
and every uncountable analytic subset of a standard Borel space contains a Borel copy of the 
Cantor set, and in particular has the cardinality of the continuum $\frc=2^{\aleph_0}$ \cite[Theorem~4.3.5]{Sri98}.

\begin{lemma}\label{lem: app aux}
	\begin{enumerate}[label=\textup{(\arabic*)}]
		\item\label{item: app K}
		There exists a subset $K\subset\R$ with $|K|=\aleph_1$ that is not analytic.
		\item\label{item: app modify}
		Let $R$ be a standard Borel space and $\alpha,\alpha'\colon R\rightarrow X^I$ maps with $\alpha'$ measurable.
		If, for every $t\in I$, the set 
		$N_t\coloneqq\{r\in R\mid \alpha(r)(t)\neq\alpha'(r)(t)\}$ is countable,
		then $\alpha$ is measurable.
		\item\label{item: app diag}
		If $v,w\colon S\rightarrow W$ are measurable maps from a measurable space $S$ to a standard Borel space $W$,
		then $\{s\in S\mid v(s)\neq w(s)\}$ is measurable.
	\end{enumerate}
\end{lemma}

\begin{proof}
	(1)
	An uncountable analytic set has cardinality $\frc$.
	So if $\frc>\aleph_1$, every $K$ with $|K|=\aleph_1$ works.
	If $\frc=\aleph_1$, we count.
	The Borel $\sigma$-algebra of $\R^2$ is obtained from the countably many open rectangles with rational vertices
	by iterating countable unions and complements $\omega_1$ times, so there are at most $\frc$ Borel subsets of $\R^2$.
	Since every analytic subset of $\R$ is the projection of a Borel subset of $\R^2$,
	there are at most $\frc$ analytic subsets of $\R$.
	On the other hand, for every subset $A\subset(-\infty,0)$, the set $A\cup[0,\infty)$ has cardinality $\frc=\aleph_1$,
	so there are $2^{\frc}>\frc$ subsets of $\R$ of cardinality $\aleph_1$.
	Hence one of them is not analytic.
	(2)
	Fix $t$.
	For a Borel set $B\subset X$, the sets 
	$(\pr_t\circ\alpha)^{-1}(B)$ and $(\pr_t\circ\alpha')^{-1}(B)$ differ by a subset of $N_t$.
	Since $R$ is standard Borel, points of $R$ are measurable, so countable subsets of $R$ are measurable.
	Hence $(\pr_t\circ\alpha)^{-1}(B)$, which is obtained from the measurable set $(\pr_t\circ\alpha')^{-1}(B)$
	by adding and deleting countably many points, is measurable in $R$ as desired.
	(3)
	Since $W$ is a standard Borel space, it is countably separated.  Hence
	there exists a countable system of measurable subsets which separates
	any two points.  This shows that
	the diagonal is a measurable subset of $W\times W$, and the set is the 
	preimage of its complement under $(v,w)$.
\end{proof}

\begin{proof}[Proof of \cref{prop: app key}]
	We prove by contradiction.
	Suppose the set $\{(s,\gamma)\in A\mid f(\gamma)\neq f(\gamma_s)\}$ is uncountable. 
	Choose a subset $A'$ of this set such that $|A'|=\aleph_1$.
	By \cref{lem: app aux}~\ref{item: app K}, there exists $K\subset\bbR$
	such that $|K|=\aleph_1$ and $K$ is not analytic.
	Because they have the same cardinality,
	we fix a bijection $A'\rightarrow K$, $(s,\gamma)\mapsto r_{(s,\gamma)}$.
	The points $(s,r_{(s,\gamma)})\in S\times\R$ for $(s,\gamma)\in A'$ are distinct, so we may define $\alpha\colon S\times\R\rightarrow X^I$ by
	\[
		\alpha(s,r)\coloneqq
		\begin{cases}
			\gamma & r=r_{(s,\gamma)}\text{ for some }(s,\gamma)\in A',\\
			\gamma_s & \text{otherwise}.
		\end{cases}
	\]
	For each $t$, the set of $(s,r)$ with $\alpha(s,r)(t)\neq\gamma_s(t)$ is contained in
	$\{(s,r_{(s,\gamma)})\mid (s,\gamma)\in A',\ \gamma(t)\neq\gamma_s(t)\}$, which is countable by \eqref{eq: app a}.
	So $\alpha$ is measurable by \cref{lem: app aux}~\ref{item: app modify}, applied to 
	$R=S\times\bbR$, 
	$\alpha$ and $\alpha'\circ\pr_S$.

	Since $f$ is quasi-measurable, the maps $f\circ\alpha$ and $f\circ\alpha'\circ\pr_S$ are measurable on $S\times\R$.
	So by \cref{lem: app aux}~\ref{item: app diag}, the set
	\[
		H\coloneqq\{(s,r)\in S\times\R\mid f(\alpha(s,r))\neq f(\gamma_s)\}
	\]
	is a measurable subset of $S\times\R$.
	Since $\alpha=\alpha'\circ\pr_S$ away from the points $(s,r_{(s,\gamma)})$, and by the choice of $A'$,
	we have $H=\{(s,r_{(s,\gamma)})\mid (s,\gamma)\in A'\}$.
	Hence $K=\pr_\R(H)$ is the image of a measurable set under a Borel map, so it is analytic.
	This contradicts the choice of $K$.
\end{proof}

\subsection{Proof of \cref{thm: A2}}

We next prove \cref{thm: A2}.
For paths $\gamma,\gamma'\in X^I$, we let
\[
	\Delta(\gamma,\gamma')\coloneqq\{t\in I\mid\gamma(t)\neq\gamma'(t)\}
\]
be the set of times at which they differ.
For a fixed base path $\gamma_0\in X^I$, we let $D\subset X^I$ be the set of paths $\gamma$ 
such that $\Delta(\gamma,\gamma_0)$ is countable,
i.e.\ the paths which differ from $\gamma_0$ at only countably many times.
We first show that $D$ can be parameterized by a standard Borel space $S$.

\begin{lemma}[Parameterization of $D$]\label{lem: app sigma}
	Assume $|I|\leq\frc$.
	Then there exist a standard Borel space $S$ and a measurable map 
	$\alpha'\colon S\rightarrow X^I$ with $\alpha'(S)=D$.
\end{lemma}

\begin{proof}
	Fix an arbitrary injection $I\hookrightarrow\R\setminus\{0\}$
	and regard $I$ as a subset of $\R\setminus\{0\}$.
	It does not have to be measurable in any sense.
	Let $S\coloneqq(\R\times X)^\N$.
	For any $s=(t_n(s),\gamma_n(s))_{n\in\N}\in S$,
	we view $s$ as a sequence of instructions to modify the path at $t=t_n(s)$
	for the smallest such $n$
	from $\gamma_0(t)$ to $\gamma_n(s)\in X$.
	In other words, we define the modified path $\gamma_s$ by
	\[
		\gamma_s(t)\coloneqq
		\begin{cases}
			\gamma_{n_t(s)}(s) & n_t(s)<\infty,\\
			\gamma_0(t) & n_t(s)=\infty
		\end{cases}
	\]
	for any $t\in I$, where $n_t(s)\coloneqq\min\{n\mid t_n(s)=t\}\in\N\cup\{\infty\}$.
	We define the map $\alpha'$ by
	\[
		\alpha'\colon S\rightarrow X^I,\qquad s\mapsto \gamma_s.
	\]
	By construction, the path $\gamma_s$ differs from $\gamma_0$ only at times $t$ with $t\in\{t_n(s)\}_{n\in\bbN}$, so $\alpha'(S)\subset D$.
	Conversely, for $\gamma\in D$, enumerate $\Delta(\gamma,\gamma_0)=\{t_0,t_1,\dots\}$ and  
	consider $s\coloneqq(t_n,\gamma(t_n))_{n\in\bbN}\in S$.
	If $\Delta(\gamma,\gamma_0)$ is finite, pad with entries $(0,c)$ for some $c\in X$. 
	Then by construction, $\alpha'(s)=\gamma$.
	Thus we see that $\alpha'(S)=D$.

	For the measurability of $\alpha'$, fix $t\in I$. The sets 
	$B_n\coloneqq\{s\in S\mid n_t(s)=n\}$ for $n\in\N\cup\{\infty\}$ form a countable Borel partition $S=\coprod_{n\in\bbN\cup\{\infty\}}B_n$.
	Indeed, 
	\[
		B_n=\bigl\{ s=(t_k(s),\gamma_k(s))_{k\in\bbN} \mid t_n(s)=t\bigr\}\cap\bigcap_{m<n}\bigl\{
		s=(t_k(s),\gamma_k(s))_{k\in\bbN} \mid t_m(s)\neq t\bigr\},
	\] 
	hence we see that it is measurable for $n\in\N$, and $B_\infty$ is also measurable, 
	being the complement of their union.
	For $n\in\bbN$,  the composition $\pr_t\circ \alpha'$ on $B_n$ is the projection $s\mapsto \gamma_n(s)$, 
	and on $B_\infty$, it is the constant $\gamma_0(t)$, which are both measurable.
	This shows that $\pr_t\circ \alpha'$ is a measurable map for any $t\in I$.  
	Thus by definition, $\alpha'$ itself is also a measurable map.
\end{proof}

If $I$ is countable, then $X^I$ is standard Borel, and \cref{thm: A2} holds with $J=I$ and $g=f$,
which is measurable since $f$ is a quasi-measurable map between standard Borel spaces.
Hence from now on, we assume that $I$ is uncountable.
Since $|I|\leq\aleph_1$, we may assume that $I=\omega_1$ is the first uncountable ordinal
(see \cite[\S 1.8]{Sri98} for the definition of $\omega_1$).
We note that $\omega_1$ is a well-ordered set, meaning that it is totally ordered 
and that any nonempty subset has a least element.
Although $\omega_1$ is bijective with a subset of $\bbR$, the order on $\omega_1$ has nothing to do with the order on $\bbR$.
Moreover, $\omega_1$ is uncountable, and since $\omega_1$ is the first uncountable ordinal,
 for every $\eta\in\omega_1$, the set 
$\{\xi\in\omega_1\mid\xi<\eta\}$ is countable. In particular, if $B\subset\omega_1$ is countable, then it is bounded in $\omega_1$. This can be seen from the fact that the set $C\coloneqq\bigcup_{\zeta\in B}\{\eta\in\omega_1\mid\eta\le\zeta\}$ is a countable union of countable sets, hence is countable. 
Thus there exists $\xi\in\omega_1\setminus C$, which satisfies $\zeta<\xi$ for any $\zeta\in B$.

In what follows, we write $t$ for an element of $\omega_1$ regarded as a coordinate of a path,
and $\xi,\zeta$ for elements regarded as points at which a path is truncated.
Both range over the same set $\omega_1$.
For any $\gamma\in X^{\omega_1}$ and $\xi\in\omega_1$, let $\gamma^\xi$ be the path 
\[
	\gamma^\xi(t)\coloneqq
	\begin{cases}
		\gamma(t) & t<\xi,\\
		\gamma_0(t) & t\geq\xi,
	\end{cases}
	\qquad t\in\omega_1
\]
that follows $\gamma$ before time $\xi$ and $\gamma_0$ afterwards.
Since $\Delta(\gamma^\xi,\gamma_0)\subset\{t\in\omega_1\mid t<\xi\}$ is countable, $\gamma^\xi\in D$.
Moreover, $(\gamma^\zeta)^{\xi}=\gamma^{\xi}$ for any $\xi\leq\zeta$.
As $\xi\rightarrow\omega_1$, the paths $\gamma^\xi$ converge to $\gamma$ coordinatewise.
In other words, for each time $t$, we have $\gamma^\xi(t)=\gamma(t)$ for $\xi>t$.

\begin{proposition}\label{prop: app trunc}
	Let $f\colon X^{\omega_1}\rightarrow W$ be quasi-measurable, and let
	$\alpha'\colon S\rightarrow X^{\omega_1}$, $s\mapsto\gamma_s$, be a measurable map from a standard Borel
	space $S$. Then the set
	\[
		B\coloneqq\{\zeta\in\omega_1\mid f(\gamma_s^\zeta)\neq f(\gamma_s)\text{ for some }s\in S\}
	\]
	is countable.
	In particular, there exists $\xi\in\omega_1$ such that $f(\gamma_s^\xi)=f(\gamma_s)$ for every $s\in S$.
	Moreover,
	for any fixed $\gamma\in X^{\omega_1}$, the set
	$\{\xi\in\omega_1\mid f(\gamma^\xi)\neq f(\gamma)\}$ is countable.
\end{proposition}

\begin{proof}
	For each $\zeta\in B$, take $s_\zeta\in S$ such that $f(\gamma^\zeta_{s_\zeta})\neq f(\gamma_{s_\zeta})$.
	Let 
	\[
		A\coloneqq\{(s_\zeta,\gamma^\zeta_{s_\zeta})\mid\zeta\in B\}\subset S\times X^{\omega_1}.
	\]
	By definition, we have a surjective map $\Phi\colon B\rightarrow A$ given by $\Phi(\zeta)\coloneqq(s_\zeta,\gamma^\zeta_{s_\zeta})$.	
	By definition of $\gamma^\zeta$, if $(s,\gamma)=(s_\zeta,\gamma^\zeta_{s_\zeta})$ and $\gamma(t)\neq\gamma_s(t)$,
	then $\zeta\leq t$.
	Hence for any fixed $t\in\omega_1$, the set $\{(s,\gamma)\in A\mid\gamma(t)\neq\gamma_s(t)\}$ is 
	countable, since it is the image of
	a subset of the countable set $\{\zeta\in\omega_1\mid\zeta\leq t\}$. This is condition \eqref{eq: app a}
	of \cref{prop: app key} for $\alpha'$ and $A$.
	Thus by \cref{prop: app key}, the set $\{(s,\gamma)\in A\mid f(\gamma)\neq f(\gamma_s)\}$ is countable.
	By the choice of $s_\zeta$, every element $(s_\zeta,\gamma^\zeta_{s_\zeta})$ of $A$ belongs to this set,
	hence $A$ itself is countable.
	
	Moreover, if we fix $(s,\gamma)\in A$, then the set
	 $\Delta(\gamma,\gamma_s)$ is nonempty since $f(\gamma)\neq f(\gamma_s)$.
	 Take $t\in\Delta(\gamma,\gamma_s)$.
	Then for any $\zeta\in B$ such that $\Phi(\zeta)=(s_\zeta,\gamma^\zeta_{s_\zeta})=(s,\gamma)$, 
	we have  $\zeta\leq t$.  Thus $\Phi^{-1}((s,\gamma))\subset\{\zeta\in B\mid \zeta\leq t\}$ is countable.
	Since $B=\bigcup_{(s,\gamma)\in A}\Phi^{-1}((s,\gamma))$ is a countable union of countable sets,
	we see that $B$ is countable.
	Since $\omega_1$ is uncountable, there exists $\xi\in\omega_1\setminus B$, 
	which satisfies $f(\gamma_s^\xi)=f(\gamma_s)$ for every $s\in S$ by the definition of $B$.
	The statement for a fixed $\gamma\in X^{\omega_1}$
	is the case for $S=\bsone$ and $\alpha'$ the constant map with value $\gamma$.	
\end{proof}

Now we give the proof of \cref{thm: A2}.

\begin{proof}[Proof of \cref{thm: A2}]
	We may assume $I=\omega_1$.
	Let $\alpha'\colon S\rightarrow X^{\omega_1}$, $s\mapsto\gamma_s$, be the measurable parameterization of
	\cref{lem: app sigma} with $\alpha'(S)=D$.
	By \cref{prop: app trunc}, there exists $\xi\in\omega_1$ such that $f(\gamma_s^\xi)=f(\gamma_s)$ for every $s\in S$.
	Since $\alpha'(S)=D$, this implies that $f(\gamma^\xi)=f(\gamma)$ for every $\gamma\in D$.
	Now consider a general $\gamma\in X^{\omega_1}$.
	Since the exceptional set 
	$\{\eta\in\omega_1\mid f(\gamma^\eta)\neq f(\gamma)\}$ 
	in \cref{prop: app trunc} is countable, it is bounded in $\omega_1$.
	We can thus choose $\zeta\in\omega_1$ with $\zeta\geq\xi$ and $f(\gamma^\zeta)=f(\gamma)$.
	Since $\gamma^\zeta\in D$ and $(\gamma^\zeta)^{\xi}=\gamma^{\xi}$, the choice of $\xi$ gives
	\[
		f(\gamma)=f(\gamma^\zeta)=f(\gamma^{\xi}).
	\]
	Let $J\coloneqq\{t\in\omega_1\mid t<\xi\}$, which is countable,
	and let $i_{\gamma_0}\colon X^J\rightarrow X^{\omega_1}$ extend a path on $J$ by $\gamma_0$ outside $J$.
	The map $i_{\gamma_0}$ is measurable, since each coordinate is a projection or a constant.
	Since $X^J$ is standard Borel and $f$ is quasi-measurable, $g\coloneqq f\circ i_{\gamma_0}$ is measurable (see \cref{lem: probe}).
	Since $\gamma^{\xi}=i_{\gamma_0}(\gamma|_J)$, we have $f(\gamma)=g(\gamma|_J)$.
	Hence $f=g\circ\pr_J$ as desired.
\end{proof}

\subsection{Proof of the Kolmogorov Extension Theorem}\label{app: Kolmogorov proof}

For $J\subset I$, we write $X^J\coloneqq\prod_{t\in J}X$ and $\pr_J\colon X^I\rightarrow X^J$ as in \cref{app: factorization},
and for $J\subset J'$ we write $\pr^{J'}_J\colon X^{J'}\rightarrow X^J$ for the projection.
We regard $\sP(X^J)$ as a Borel sheaf through $\iota$.
Limits of Borel sheaves are computed sectionwise.

\begin{proof}[Proof of \cref{thm: Kolmogorov2}]
	Let $\cJ$ be the set of countable subsets of $I$, ordered by inclusion.
	By \cref{thm: Kan},
	\[
		\sR(X^I)=\lim_{(W,\beta)\in(X^I\downarrow\iota)}\sP(W).
	\]
	The assignment $J\mapsto(X^J,\pr_J)$, with $\pr^{J'}_J$ as the morphism for $J\subset J'$,
	defines a functor $\varphi\colon\cJ^{\mathrm{op}}\rightarrow(X^I\downarrow\iota)$.

	We claim that $\varphi$ is initial, i.e.\ that for every object $(W,\beta)$, the category of pairs $(J,g)$
	with $J\in\cJ$ and $g\colon X^J\rightarrow W$ satisfying $g\circ\pr_J=\beta$ is nonempty and connected.
	By \cref{lem: probe}, $\beta$ corresponds to a quasi-measurable map $X^I\rightarrow W$.
	So such a pair exists by \cref{thm: A2}.
	Let $(J,g)$ and $(J',g')$ be two such pairs, and put $K\coloneqq J\cup J'\in\cJ$.
	Then $g\circ\pr^K_J\circ\pr_K=\beta=g'\circ\pr^K_{J'}\circ\pr_K$.
	Since $X$ is nonempty, $\pr_K$ is surjective, so $g\circ\pr^K_J=g'\circ\pr^K_{J'}$.
	Hence $(K,g\circ\pr^K_J)$ maps to both $(J,g)$ and $(J',g')$.

	Since limits are preserved under restriction along an initial functor (dual to \cite[\S IX.3]{M98}), the limit projections give an isomorphism
	\[
		\sR(X^I)\cong\lim_{J\in\cJ}\sP(X^J).
	\]

	It remains to identify the right-hand side with $\lim_F\sP(X^F)$ over finite $F\subset I$.
	Since finite sets are countable, restriction gives a map $\lim_{J\in\cJ}\sP(X^J)\rightarrow\lim_F\sP(X^F)$.
	It is an isomorphism, which we check on sections over each $S\in\SBorel$.
	Given a compatible family $(\kappa_F)_F$, \cref{thm: KES} applied to the index set $J$ gives, for each $J\in\cJ$,
	a unique $\kappa_J$ whose image in $\sP(X^F)$ is $\kappa_F$ for all finite $F\subset J$.
	By uniqueness, $\pr^{J'}_J\circ\kappa_{J'}=\kappa_J$ for $J\subset J'$.
	This defines the inverse map.
\end{proof}

\begin{proof}[Proof of \cref{thm: Kolmogorov}]
	The isomorphism $\sR(X^I)\cong\lim_F\sP(X^F)$ of \cref{thm: Kolmogorov2} constructed above is given by 
	the limit projections at the indices $(X^F,\pr_F)$ for finite $F\subset I$.
	By \cref{def: epsilon}, the morphism $\varepsilon_{X^I}$ is the composition of this isomorphism
	with the inverse of the isomorphism of \cref{thm: KES},
	hence is an isomorphism.
\end{proof}

%
\section{The Kolmogorov--Chentsov Continuity Criterion}\label{app: KC}
%

In this appendix, we give for the convenience of the reader a proof of the assertion 
$\pi_D(s)(\cC_D)=1$ of \cref{prop: KC}.
This is the classical chaining argument of Kolmogorov and Chentsov 
(see for example \cite[Theorem~3.23]{Kal02}), written for a probability measure on the product $X^I$.

Let $X$ be a standard Borel space with a complete metric $d_X\leq1$ as in \S\ref{subsec: 5-2}, and let $I=[0,\infty)$.
We let $D\coloneqq I\cap\bigcup_{m\geq 1}2^{-m}\Z$ be the set of dyadic rationals in $I$, 
and we let the oscillation $w_n$ and the subset $\cC_D\subset X^D$ be as in \S\ref{subsec: 5-5}.

\begin{proposition}\label{prop: app KC}
	Let $\nu$ be a probability measure on $X^I$.
	Assume that for any $n\geq1$, there exist constants $a,b,C>0$ such that
	\begin{equation}\label{eq: app Markov}
		\nu\bigl(\{\bsx\in X^I\mid d_X(\pr_t(\bsx),\pr_u(\bsx))\geq\varepsilon\}\bigr)\leq C\varepsilon^{-a}\abs{t-u}^{1+b}
	\end{equation}
	for any $\varepsilon>0$ and $t,u\in[0,n]$.
	Then we have $\nu(\pr_D^{-1}(\cC_D))=1$.
\end{proposition}

\begin{proof}
	Fix $n\geq1$, and let $a,b,C$ be as in \eqref{eq: app Markov}.
	Fix $c$ such that $0<c<b/a$.  For $m\geq1$, let
	\[
		A_m\coloneqq\bigl\{\bsx\in X^I\bigm| d_X(\bsx_{k2^{-m}},\bsx_{(k+1)2^{-m}})\geq2^{-cm}\text{ for some integer }0\leq k<n2^m\bigr\}.
	\]
	By \eqref{eq: app Markov}, we have
	\[
		\nu(A_m)\leq n2^m\cdot C\,2^{acm}\,2^{-m(1+b)}=nC\,2^{-m(b-ac)}.
	\]
	Since $b-ac>0$, the Borel--Cantelli lemma shows that for $\nu$-almost every $\bsx\in X^I$,
	there exists $M\geq1$ such that $\bsx\not\in A_m$ for any $m\geq M$.
	Fix such $\bsx$ and $M$, and let $m\geq M$.
	For $t\in D\cap[0,n]$ and $l\geq 0$, let $t_l\coloneqq\lfloor2^lt\rfloor2^{-l}$.
	Then $t_l=t$ for $l$ sufficiently large, and $t_{l+1}-t_l\in\{0,2^{-(l+1)}\}$, hence
	\[
		d_X(\bsx_{t_m},\bsx_t)\leq\sum_{l>m}2^{-cl}=\kappa\,2^{-cm},\qquad\kappa\coloneqq(2^c-1)^{-1}.
	\]
	If $t,u\in D\cap[0,n]$ satisfy $\abs{t-u}<2^{-m}$, then $t_m$ and $u_m$ are equal or adjacent in $2^{-m}\Z$,
	hence $d_X(\bsx_{t_m},\bsx_{u_m})<2^{-cm}$.  This shows that
	\[
		w_n(\pr_D(\bsx),2^{-m})\leq(1+2\kappa)2^{-cm}
	\]
	for any $m\geq M$, hence $\lim_{\delta\downarrow0}w_n(\pr_D(\bsx),\delta)=0$.
	Since this holds for any $n\geq1$, we have $\pr_D(\bsx)\in\cC_D$ for $\nu$-almost every $\bsx$, that is, $\nu(\pr_D^{-1}(\cC_D))=1$.
\end{proof}

\subsection*{AI use}
The authors wrote the paper and take full responsibility for its contents.
The idea of interpreting the left and right Kan extensions as the generative and observational
measures is due to the authors.  Claude Opus 5.5 and Fable 5.2 were 
used to assist in the preparation of the article, including suggesting and checking mathematical arguments,
as well as proofreading of the exposition.  GPT-6 Astra was used to find the argument
of Theorem A.1.

\subsection*{Acknowledgment}

The first author would like to thank Emtiyaz Khan for 
inspiration and discussion through the Bayes-Duality Project.
He also thanks Shuta Nakajima for discussion and encouragement.
The authors thank
the members of the Bayes Study Group at Keio University/RIKEN AIP
for discussion.

\end{document}